\documentclass[12pt, reqno]{amsart}
\allowdisplaybreaks
\usepackage{amssymb,amsthm,amsmath}
\usepackage[numbers,sort&compress]{natbib}
\usepackage{color}

\title[Helical flows with vacuum]{Global well-posedness and decay estimates for the inhomogeneous incompressible Navier--Stokes equations with helical symmetry}
\author{Jitao Liu,\,Min Liu$^*$}
\address[Jitao Liu]{Department of Mathematics, School of Mathematics, Statistics and Mechanics, Beijing University of Technology, Beijing, 100124, P. R. China.}
\email{jtliu@bjut.edu.cn,\,\,\,jtliumath@qq.com}
\address[Min Liu]{College of Mathematics and Information Science, Zhengzhou University of Light Industry, Zhengzhou, Henan, 450002,  P. R. China}
\email{mliu@zzuli.edu.cn,\,\,\,liumin4521@163.com}
\thanks{Corresponding author: Min Liu.}

\theoremstyle{plain}
\newtheorem{corollary}{Corollary}[section]
\newtheorem{theorem}{Theorem}[section]
\newtheorem*{theorem*}{Theorem}
\newtheorem{lemma}{Lemma}[section]

\theoremstyle{definition}
\newtheorem{definition}{Definition}[section]

\newtheorem{remark}{Remark}[section]

\newcommand{\bga}{\begin{array}}
\newcommand{\eda}{\end{array}}

\newcommand{\beq}{\begin{equation}}
\newcommand{\eeq}{\end{equation}}
\newcommand{\ben}{\begin{eqnarray}}
\newcommand{\een}{\end{eqnarray}}
\newcommand{\beno}{\begin{eqnarray*}}
\newcommand{\eeno}{\end{eqnarray*}}
\numberwithin{equation}{section}

\begin{document}
\raggedbottom


\begingroup
\linespread{1}\selectfont
\begin{abstract}
In the seminal monograph, P. L. Lions~\cite{c-Lions} established
the global existence of finite-energy weak solutions to the
inhomogeneous incompressible Navier--Stokes equations,
allowing the initial density to vanish. In page 31, at the beginning of Section 2.2, he also raised a question: {\it First of all, the uniqueness of weak solutions is completely open in all dimensions. Of course, we expect this to be the case if $N\geq 3$.} Here, $N$ is the spatial dimension.

In this paper, we provide a partial answer to this question for $N=3$, even in the presence of vacuum. For the flows with {\it helical symmetry}, we prove the global existence and uniqueness of strong solutions both on the bounded periodic
cylinder $B_1\times\mathbb{T}$ with a no-slip lateral boundary, where
$B_1\subset\mathbb{R}^2$ is the unit disk, and the unbounded periodic cylinder $\mathbb{R}^2\times\mathbb{T}$. On $B_1\times\mathbb{T}$, the initial density is
only assumed to be bounded and nonnegative, so that the density patches with
arbitrarily large jumps are allowed, and we prove that the velocity field decays exponentially. On $\mathbb{R}^2\times\mathbb{T}$, where the Poincar\'e inequality fails,
we consider the bounded nonnegative initial densities that differ from a positive
constant by a function in $W^{1,\gamma}$, $1<\gamma<\infty$ and prove that
\[
\|\nabla u(t)\|_{L^2}\le C(1+t)^{-\frac12},\qquad
\|u(t)\|_{L^r}\le C_r(1+t)^{-\frac12+\frac1r},\quad 2<r<\infty,
\]
where the decay exponents are verified to be optimal.
\end{abstract}
\endgroup
\maketitle
\begingroup
\enlargethispage{10pt}
\linespread{1}\footnotesize
\vspace{-1\baselineskip}
\tableofcontents
\endgroup

\vskip .3in

\section{Introduction and main results}
\subsection{Background and problem formulation}
In this paper, we consider the three-dimensional inhomogeneous incompressible Navier--Stokes equations
\begin{equation}\label{1-1}
\left\{
\begin{aligned}
 &\rho_t+u\cdot\nabla\rho=0,\\
 &\rho(u_t+u\cdot\nabla u)-\mu\Delta u+\nabla p=0,\\
 &\operatorname{div}u=0,
\end{aligned}
\right.
\end{equation}
where $\rho$, $u=(u^1,u^2,u^3)$ and $p$ denote the density, the velocity and the pressure of the fluid,
respectively, and $\mu>0$ is the constant viscosity.
Since $\operatorname{div}u=0$, the term $u\cdot\nabla\rho$ as
$\operatorname{div}(\rho u)$  is understood when $\rho$ is merely bounded in the sense of
distributions.
We supplement \eqref{1-1} with the initial
conditions 
\begin{equation}\label{1-2}
 (\rho,\rho u)|_{t=0}=(\rho_0,\rho_0u_0)\qquad\text{in }\mathcal D .
\end{equation}
The spatial domain is either $\mathcal D=\mathcal D_1=B_1\times\mathbb T$ or
$\mathcal D=\mathcal D_\infty=\mathbb R^2\times\mathbb T$, where
$B_1=\{x'\in\mathbb R^2:|x'|<1\}$ and
$\mathbb T=\mathbb R/(2\pi\mathbb Z)$; in
particular, all fields are periodic in $x_3$.
We write $H^k=W^{k,2}$ and abbreviate $\|f\|_{L^q(\mathcal D)}$ to
$\|f\|_q$ whenever the spatial domain is clear from
the context. The subscripts $0$ and
$\sigma$ indicate zero lateral trace and the divergence-free constraint,
respectively.
On $\mathcal D_1$, the velocity vanishes on $\partial B\times\mathbb T$, and we set
\[
V(\mathcal D_1)=H^1_{0,\sigma}
=\{v\in H^1(\mathcal D_1)^3:\operatorname{div}v=0,\;
v|_{\partial B\times\mathbb T}=0\}.
\]
On $\mathcal D_\infty$, there is no lateral boundary, and we set
\[
V(\mathcal D_\infty)=V_\infty=H^1_\sigma(\mathcal D_\infty)
=\{v\in H^1(\mathcal D_\infty)^3:\operatorname{div}v=0\}.
\]

The theory of global weak solutions originates in Leray's work on
homogeneous fluids \cite{c3} and was subsequently
extended to fluids of
variable density \cite{c4,c5,c6,c-Lions}. In particular, Simon \cite{Simon1990}
constructed the global finite-energy weak solutions in the presence of vacuum.
For strong solutions, vacuum gives rise to a difficulty already at the initial
time. In their local existence theory in three dimensions, Choe and Kim
\cite{c8} imposed a compatibility condition of the form
\begin{equation}\label{1-7}
 -\mu\Delta u_0+\nabla p_0=\sqrt{\rho_0}\,g,\qquad
 (p_0,g)\in H^1\times L^2,\qquad \operatorname{div}u_0=0 .
\end{equation}
Li \cite{Li2017} removed the condition \eqref{1-7} on smooth bounded domains,
and proved local existence and uniqueness for nonnegative
$\rho_0\in H^1\cap L^\infty$ and $u_0\in H^1_{0,\sigma}$.
For the Cauchy problem in $\mathbb R^2$ with  weighted assumptions on the initial density, L\"u, Shi and Zhong
\cite{c9} proved global existence of strong solutions.
When the viscosity depends on the density, the spatial variation of the viscosity also
affects the regularity of solutions. On bounded planar domains, Huang and Wang
\cite{HW2014} derived a continuation criterion in terms of the viscosity
gradient. In three dimensions, Huang and Wang \cite{c10} and Zhang
\cite{c11} obtained global strong solutions on bounded domains for
sufficiently small initial velocities. The case of unbounded domains was treated by He, Li and L\"u \cite{c13}. In \cite{GWX-2021}, Guo, Wang and Xie proved the global existence and uniqueness of axisymmetric solutions in the exterior of a cylinder.

A parallel line of research concerns the well-posedness in critical spaces
for densities bounded away from zero. For small perturbations of
a positive constant density, Danchin \cite{Danchin2003,Danchin2004}
developed a local and global theory in critical Besov and Sobolev spaces.
Abidi \cite{Abidi2007} extended the local theory to $L^p$-based critical
Besov spaces and to variable viscosity.
Subsequently, Abidi, Gui and Zhang
\cite{AGZ2012,AGZ2013} obtained global well-posedness
in critical spaces while allowing large variations in the initial density.
For densities that are merely bounded from above and away from zero, Paicu, Zhang and Zhang \cite{PZZ2013} proved the global existence and uniqueness
for arbitrary $H^s$ initial velocities with $s>0$ in two dimensions and
for small $H^s$ initial velocities in three dimensions.

If the density is allowed to vanish, the
momentum equation becomes degenerate.
For constant viscosity, Danchin and Mucha \cite{DM2019} considered
bounded nonnegative densities of positive total mass on flat tori
and on bounded $C^2$ domains with no-slip boundary conditions.
In two dimensions, they proved the global existence and uniqueness for arbitrary solenoidal
$H^1$ initial velocities; in three
dimensions, they required  $\|\sqrt{\rho_0}u_0\|_2\|\nabla u_0\|_2$ to be sufficiently
small. Danchin, Mucha and Piasecki \cite{DMP2024} established
exponential decay and stability of these solutions on smooth bounded
domains.

When the density is piecewise constant, a further question is whether the regularity of the interface is
preserved by the flow. In the plane, Gancedo
and Garc\'ia-Ju\'arez \cite{GGJ2018} proved the persistence of $C^{1,\alpha}$
interfaces between two fluids of positive
density and
under stronger hypotheses, obtained
curvature bounds and
 $C^{2,\alpha}$ regularity.
In three dimensions, Liao and Liu \cite{LL2019} proved the propagation of higher-order
Sobolev regularity of the interface for a small density jump and a small
initial velocity with suitable conormal regularity.
In the whole space, Prange and Tan \cite{PrangeTan} studied a single
vacuum bubble in a homogeneous fluid and a single fluid patch in
vacuum. For a bounded, simply connected initial bubble or patch, they
proved the global persistence of $C^{1,\alpha}$ interfaces for $0<\alpha<1$
in two dimensions and $0<\alpha<1/2$ in three dimensions. Their
two-dimensional result with vacuum at infinity requires an initial
compatibility condition, while their global result in three
dimensions
requires a smallness condition on the velocity.
For planar patches with nonnegative phase densities, Hao, Shao, Wei
and Zhang \cite{HSWZpatch} established the weak--strong uniqueness and
showed that the evolving interface retains its $C^{1,\alpha}$ regularity.

Despite the considerable progress outlined above, the theory of strong
solutions for general three-dimensional inhomogeneous flows
with vacuum is still largely confined to local well-posedness
for large data and global well-posedness for small data.
Among three-dimensional flows, however, there are important
classes of flows with special geometric structures, such as
{\it helical flows}, which retain all three velocity components while admitting
a two-dimensional spatial description.

\textbf{Helical flows.} Helical symmetry combines a rotation about the $x_3$-axis with a translation along this axis, and arises, for
instance, in models of rotor wakes \cite{c1}. We use the clockwise rotation
\begin{equation}\label{1-5}
	Q_\theta=\begin{pmatrix}
		\cos\theta&\sin\theta\\
		-\sin\theta&\cos\theta
	\end{pmatrix},\qquad R_\theta=\operatorname{diag}(Q_\theta,1).
\end{equation}
The helical group $G^k$ consists of the transformations
\begin{equation}\label{1-6}
	S_\theta(x',x_3)=(Q_\theta x',x_3+k\theta),\qquad\theta\in\mathbb R.
\end{equation}
Throughout, we take $k=1$ and  interpret $x_3+\theta$ modulo $2\pi$.
Since $|Q_\theta x'|=|x'|$ and translation maps $\mathbb T$ onto itself,
$S_\theta$ maps both $\mathcal D_1$ and $\mathcal D_\infty$ onto themselves and
preserves the lateral wall of $\mathcal D_1$. On either cylinder, a scalar
function $f$ and a vector field $v$ are called \emph{helical} if they satisfy, respectively,
\[
f(S_\theta x)=f(x),\qquad v(S_\theta x)=R_\theta v(x)
\]
for every $\theta\in\mathbb R$ and almost every $x$. A solution
$(\rho,u,p)$ of \eqref{1-1} is called a \emph{helical flow} if, for almost every $t$, the
density and pressure are helical scalar functions and the velocity is a
helical vector field. In a smooth helical flow, the density and pressure
are constant along each orbit, while the velocity rotates with the point.
The tangent vector to the orbit at $x$ is
$\xi(x)=\left.\partial_\theta S_\theta x\right|_{\theta=0}=(x_2,-x_1,1)^\top$.
For smooth $f$ and $v$, the respective symmetry conditions are equivalent to
\[
(\xi\cdot\nabla)f=0,\qquad (\xi\cdot\nabla)v=(v_2,-v_1,0)^\top
\]
(see \cite[Claim~2.5]{Ett-titi} for the vector identity).
Indeed, these equations state precisely that $f(S_\theta x)$
and $R_\theta^\top v(S_\theta x)$ have zero $\theta$-derivative along every orbit.
We refer to $u\cdot\xi$ as the \emph{helical swirl}.

For homogeneous helical flows, Mahalov, Titi and Leibovich \cite{c20}
proved the global regularity, and Liu and Niu \cite{LN2017} obtained
the global regularity in the case of purely horizontal viscosity. In an axially
periodic circular pipe, Bardos et al.~\cite{BLNNT2013} compared a
homogeneous helical solution with an arbitrary three-dimensional
Leray--Hopf solution. They showed that the $L^2$ distance between
the two solutions is bounded by the
initial distance multiplied by a constant
depending on the viscosity and the helical initial velocity.
For the steady equations in a helical $C^2$ domain, Korobkov, Lyu
and Weng \cite{c25} constructed a helical weak solution for a helical
body force and a helical boundary velocity with zero total flux.

For the Euler equations, the global results recalled here all assume that the
helical swirl vanishes, in which case the vorticity stretching term disappears.
Under this assumption, Dutrifoy \cite{c22} proved the global existence and
uniqueness of smooth solutions in bounded helical domains. For less regular data,
the global existence and uniqueness are known in several settings. Ettinger and Titi
\cite{Ett-titi} treated weak solutions with bounded initial vorticity in bounded
helical domains. In the whole
space, Abidi and Sakrani \cite{AS2016} considered initial data in critical spaces of
Besov type, and Guo and Zhao \cite{GZ2025}  considered weak solutions whose initial
vorticity belongs to weighted $L^1\cap L^\infty$ spaces. When the initial vorticity
is no longer assumed to be bounded but lies in $L^1\cap L^p$ for some $p>1$, Jiu,
Li and Niu \cite{JLN2017} proved the global existence of weak solutions in the whole
space. This extended an earlier existence result of Bronzi, Lopes Filho and Nussenzveig Lopes \cite{your-key} for compactly supported vorticity in $L^p$ with $p>4/3$. The Navier--Stokes and Euler theories are connected by the vanishing-viscosity
limit. For helical initial data satisfying $u_0^\nu\to u_0$ in $H^1(D_\infty)$,
$u_0\cdot\xi=0$ and $\|u_0^\nu\cdot\xi\|_{L^2(D_\infty)}\le C\nu$, Jiu et al.\
\cite{c24} proved that a subsequence of the viscous solutions converges to a weak
solution of the Euler equations with zero helical swirl.

\textbf{Motivation.}
In the viscous problem considered here, the helical swirl may be
nonzero. The speed is nevertheless determined by its profile on a single
cross-section, so that planar interpolation inequalities remain available.
For instance, every helical $u\in H^1_0(\mathcal D_1)^3$ satisfies
the two-dimensional Ladyzhenskaya inequality
(Lemma~\ref{lem2.6})
\begin{equation}\label{1-8}
	\|u\|_{L^4(\mathcal D_1)}
	\le C\|u\|_{L^2(\mathcal D_1)}^{\frac{1}{2}}
	\|\nabla_h u\|_{L^2(\mathcal D_1)}^{\frac{1}{2}}.
\end{equation}
Here $\nabla_h=(\partial_{x_1},\partial_{x_2})$ denotes the horizontal gradient. However, the global regularity of homogeneous helical flows \cite{c20}
and the two-dimensional large-data theory for inhomogeneous
flows with vacuum \cite{DM2019} raise a natural question:

{\it Can helical symmetry ensure global well-posedness for
	three-dimensional inhomogeneous flows with arbitrarily large
	initial velocities, even in the presence of vacuum and nonzero
	helical swirl?}
	
The difficulty is already apparent at the level of the basic
energy estimates. For a homogeneous fluid, \eqref{1-8} and the
energy inequality yield
\[
\int_0^T\|u(t)\|_4^4\,dt
\le C\sup_{0\le t\le T}\|u(t)\|_2^2
\int_0^T\|\nabla_h u(t)\|_2^2\,dt
\le \frac{C}{\mu}\|u_0\|_2^4
\]
at unit density, uniformly in $T$. This estimate plays a central
role in controlling convection for arbitrarily large initial
velocities. When the density may vanish, the kinetic energy controls
only $\|\sqrt\rho\,u\|_2$, and a direct application of \eqref{1-8}
to $\sqrt\rho\,u$ would require spatial regularity of the density
that is unavailable even for a density patch with a smooth
interface. The essential question is therefore whether the
available energy and viscous dissipation suffice to control
convection without a positive lower bound on the density or
a smallness condition on the initial velocity.

Vacuum also raises a fundamental issue concerning uniqueness.
Since the initial momentum carries no information about the
velocity on $\{\rho_0=0\}$, it is natural to ask whether the
initial density and momentum alone determine the subsequent
evolution. This question is particularly relevant for discontinuous
densities, for which even a small displacement of an interface
may produce a density difference of order one in $L^\infty$.
Moreover, a uniqueness theory for helical initial data should
ideally exclude the possibility of symmetry breaking within
the full class of three-dimensional strong solutions.

A further motivation comes from the influence of the geometry
on the large-time behavior of the flow. The distinction between
$\mathcal D_1$ and $\mathcal D_\infty$ is already visible in
the elementary class of constant-density helical flows of the form
\[
u(t,x)=(0,0,w(t,|x'|)).
\]
For such flows, the momentum equation reduces to the planar heat
equation on the unit disk with homogeneous Dirichlet boundary
conditions or on the whole plane, respectively. The former
admits a spectral gap, whereas the latter accommodates arbitrarily
slowly dissipating low-frequency modes. This observation leads
to the question of whether the decay rates dictated by these
simple flows persist for the full nonlinear system with variable
density and vacuum, and whether the resulting algebraic decay
exponents are optimal.

In this paper, we address these questions under the density
assumptions specified below. We establish the global well-posedness
for helical initial velocities of arbitrary size in $H^1$ without
imposing an initial compatibility condition, and prove the uniqueness
among all strong solutions in the prescribed class. We further
establish the exponential decay on $\mathcal D_1$ and sharp uniform
algebraic decay estimates for the velocity and its gradient on
$\mathcal D_\infty$.	

\subsection{Main results}

\begin{definition}[Strong solution]\label{def:strong}
Let $T>0$. A triple $(\rho,u,p)$ is  called a {\it strong solution} on $[0,T]$
if it satisfies \eqref{1-1}, attains initial density and momentum prescribed
in
\eqref{1-2}, and has the regularity specified below.
On $(0,T)\times\mathcal D$ the transport equation is required to hold in
the sense of distributions and the
remaining equations almost everywhere.
On either cylinder, we require that
\begin{equation}\label{1-7.1}
\left\{
\begin{aligned}
 &0\le\rho\in L^\infty((0,T)\times\mathcal D),\qquad
 \rho u\in C([0,T];L^2),\\
 &u\in L^\infty(0,T;V(\mathcal D))\cap L^2(0,T;H^2),\\
 &\nabla p\in L^2(0,T;L^2),\qquad \sqrt\rho\,u_t\in L^2(0,T;L^2),\\
 &\sqrt t\,u_t\in L^2(0,T;V(\mathcal D)),\qquad
 \sqrt t\,u\in L^\infty(0,T;H^2).
\end{aligned}
\right.
\end{equation}
In both cases, we normalize the pressure by requiring
\[
\int_{\mathcal D_1} p(t,x)\,dx=0
\qquad\text{for a.e. } t\in(0,T),
\]
where $\mathcal D_1$ serves as a fixed reference subdomain
in the unbounded case. The remaining conditions depend on the domain.

\smallskip\noindent
\textup{(i)} On $\mathcal D_1$, we require that
\[
 \rho\in C([0,T];L^q)\quad(1\le q<\infty),\qquad
 \nabla u\in L^1(0,T;L^\infty) .
\]
The normalization and Poincar\'e's inequality give $p\in L^2(0,T;H^1)$.

\smallskip\noindent
\textup{(ii)} On $\mathcal D_\infty$, for fixed $\rho_*>0$ and $1<\gamma<\infty$,
we require that
\[
 \rho-\rho_*\in C([0,T];W^{1,\gamma}),\quad
 \rho_t\in L^4(0,T;L^\gamma),\quad
 \sqrt{t\rho}\,u_t\in L^\infty(0,T;L^2) .
\]
Here the initial trace of the density is understood in terms of $\rho-\rho_*$.

A {\it global strong solution} is a triple that
satisfies these conditions on every finite
interval $[0,T]$. The definition imposes neither helical symmetry
nor any uniform-in-time bound or decay as $t\to\infty$.
\end{definition}

Throughout the paper, we set $\zeta(t)=\min\{1,t\}$. On $\mathcal D_1$ we write $W^{-1,q}=(W^{1,q'}_0)^*$
for $1<q<\infty$, where $q'=q/(q-1)$ and the subscript refers to zero
trace on the lateral wall.
\begin{theorem}\label{Th1.2}
Let the helical initial data $(\rho_0,u_0)$ satisfy
\begin{equation}\label{1-10}
 0\le\rho_0\in L^\infty(\mathcal D_1),\qquad u_0\in H^1_{0,\sigma}(\mathcal D_1),
\end{equation}
then the system \eqref{1-1}--\eqref{1-2} admits a unique global strong solution $(\rho,u,p)$ on $\mathcal D_1$. This solution
is helical and satisfies $(\rho,\rho u)(0)=(\rho_0,\rho_0u_0)$.

Moreover, there exists $\lambda>0$, depending only on $\mu$, $\|\rho_0\|_\infty$
and the Poincar\'e constant $C_p$, such that for $0<\tau<T<\infty$,
$1\le q<\infty$ and $2\le r<\infty$,
\begin{equation}\label{1-11}
\left\{
\begin{aligned}
 &0\le\rho\le\|\rho_0\|_\infty,\quad
 \rho\in C([0,\infty);L^q),\quad \rho u\in C([0,\infty);L^2),\\
 &\rho_t\in L^\infty(0,\infty;W^{-1,r}),\quad
 \sqrt\rho\,u,\ \sqrt{t\rho}\,u_t\in L^\infty(0,\infty;L^2),\\
 &u\in C([\tau,T];H^2\times H^1)\cap L^1(0,\infty;W^{2,r})\cap L^\infty(0,\infty;H^1_{0,\sigma})\cap L^2(0,\infty;H^2),\\
 &\nabla u\in C([\tau,T];H^1\cap L^r)\cap L^1(0,\infty;L^\infty),\quad
 \nabla u_t\in L^2(\tau,\infty;L^2),\\
 &p\in C([\tau,T];H^2\times H^1)\cap  L^1(0,\infty;W^{1,r}),\\
 &e^{\lambda t/2}\nabla u\in L^\infty(0,\infty;L^2)\cap L^2(0,\infty;H^1),\\
 &e^{\lambda t/2}\sqrt\rho\,u_t\in L^2(0,\infty;L^2)\cap L^\infty(\tau,\infty;L^2),\\
 &\sqrt{\zeta}\,e^{\lambda t/2}\nabla u_t\in L^2(0,\infty;L^2),\quad
 \sqrt{\zeta}\,e^{\lambda t/2}(u,p)\in L^2(0,\infty;W^{2,r}\times W^{1,r}).
\end{aligned}
\right.
\end{equation}
For $1<q<2$, we also have $\rho_t\in L^\infty(0,\infty;W^{-1,q})$.
Furthermore, for every $t\ge1$,
\begin{align}
 \|\sqrt\rho\,u(t)\|_2&\le Ce^{-\lambda t},\label{1-12}\\
 \|\nabla u(t)\|_{H^1}+\|p(t)\|_{H^1}&\le Ce^{-\lambda t/2},\label{decay:H1}\\
 \|\nabla u(t)\|_r+\|p(t)\|_r&\le C_r e^{-\lambda t/2}.\label{decay:Lr}
\end{align}
On the fixed domain $\mathcal D_1$, the constant $C$ depends only on $\mu$,
$\|\rho_0\|_\infty$ and $\|\nabla u_0\|_2$, while $C_r$ may also depend on $r$.
\end{theorem}

\begin{remark}[Helical density patches]\label{rem:patches}
Theorem~\ref{Th1.2} applies to two fluids of different densities with
the same constant viscosity and without surface tension. Let $D_0$ be an
open subset of $\mathcal D_1$ that is
invariant under every $S_\theta$, and set
\[
 \rho_0=\rho_+\mathbf{1}_{D_0}
       +\rho_-\mathbf{1}_{\mathcal D_1\setminus D_0},
 \qquad 0\le\rho_-<\rho_+<\infty .
\]
The density jump may be arbitrarily large. If $\rho_-=0$, the
exterior of the patch is a vacuum region in which the viscous term
in \eqref{1-1} is still active.
Let $X(t,\cdot)$ denote the flow of $u$ with $X(0,y)=y$. Incompressibility
and helical symmetry imply that $X(t,\cdot)$ preserves volume and
commutes with $S_\theta$. Hence $D_t=X(t,D_0)$ remains helical,
$|D_t|=|D_0|$, and the transport equation gives
\[
 \rho(t)=\rho_+\mathbf{1}_{D_t}
        +\rho_-\mathbf{1}_{\mathcal D_1\setminus D_t}
 \qquad \text{for all }t\ge0 .
\]
If $\partial D_0$ is of class $C^{1,\alpha}$ for some $0<\alpha<1$,
then $\partial D_t$ retains this regularity for all time. Indeed, choosing $r>3/(1-\alpha)$ in \eqref{1-11} and applying Morrey's inequality, we obtain $u\in L^1(0,\infty;C^{1,\alpha})$. The flow is therefore a
$C^{1,\alpha}$ diffeomorphism that maps $\partial D_0$ onto $\partial D_t$.
The planar counterpart of the case $\rho_-=0$ is contained in the result of Hao, Shao, Wei and Zhang \cite{HSWZpatch}, who proved
the persistence of $C^{1,\alpha}$ boundaries for densities
$a+b\mathbf 1_D$ in $\mathbb R^2$, where $D$ is a bounded
$C^{1,\alpha}$ domain, $a\ge0$, $a+b\ge0$ and $(a,b)\ne(0,0)$.
In their setting, either phase may thus be
vacuum.
\end{remark}

\begin{corollary}[Propagation of density regularity]\label{cor:density}
Under the hypotheses of Theorem~\ref{Th1.2}, assume in addition that
$\rho_0\in W^{1,p}(\mathcal D_1)$ for some $1\le p<\infty$.
Then $\rho\in C([0,\infty);W^{1,p})$, and for every $2\le s<\infty$,
\begin{equation}\label{cor:density-est}
 \sup_{t\ge0}\|\nabla\rho(t)\|_p
 +\|\rho_t\|_{L^s(0,\infty;L^p)}
 \le C_{p,s}\|\nabla\rho_0\|_p.
\end{equation}
The constant $C_{p,s}$ depends only on $p,s$ and the parameters that determine $C$ in Theorem~\ref{Th1.2}.
\end{corollary}
\begin{remark}
The initial trace in \eqref{1-2} prescribes the density and momentum.
In particular, the values of $u_0$ on $\{\rho_0=0\}$ do not enter
the trace. Uniqueness holds in the class of Definition~\ref{def:strong}\textup{(i)}
and no helical symmetry is imposed on the
competing solution.
For homogeneous flow in a periodic pipe, the stability estimate of
Bardos et al.~\cite{BLNNT2013} implies uniqueness among all Leray--Hopf
solutions with the same helical initial velocity. For \eqref{1-1} one must also
compare the densities transported by the two velocities.  Estimate
\eqref{4.99} controls their difference even for the discontinuous
densities in Remark~\ref{rem:patches}.
\end{remark}
\begin{remark}
The estimate for $u_t$ in Lemma~\ref{lem3.3} involves the weight
$\zeta(t)e^{\lambda t}$. Near $t=0$, the factor $t$ removes the need
to control $\sqrt\rho\,u_t$ at the initial time. For $t\ge1$, the
exponential weight yields the decay
estimates \eqref{1-12}--\eqref{decay:Lr}.
\end{remark}

We next turn to $\mathcal D_\infty$. In the absence of a lateral wall, we
control the velocity in regions of low density by measuring the deviation of
the density from a positive constant $\rho_*$.

\begin{theorem}\label{thm:unbounded}
Let $\rho_*>0$ and $1<\gamma<\infty$. Suppose that the initial data
are helical and satisfy
\begin{equation}\label{inf:initial}
 0\le\rho_0\in L^\infty(\mathcal D_\infty),\qquad
 \rho_0-\rho_*\in W^{1,\gamma}(\mathcal D_\infty),\qquad
 u_0\in H^1_\sigma(\mathcal D_\infty),
\end{equation}
then the initial value problem \eqref{1-1}--\eqref{1-2} has a unique
global strong solution $(\rho,u,p)$ on $\mathcal D_\infty$. This solution is
helical and satisfies $(\rho-\rho_*,\rho u)(0)=(\rho_0-\rho_*,\rho_0u_0)$.
For all $0<\tau<T<\infty$, $1\le q<\infty$,
and $2\le r<\infty$, we have
\begin{equation}\label{inf:regularity}
\left\{
\begin{aligned}
 &0\le\rho\le\|\rho_0\|_\infty,\quad
  \rho-\rho_*\in C([0,T];W^{1,\gamma}),\quad \rho_t\in L^q(0,T;L^\gamma),\\
 &\rho u\in C([0,T];L^2),\quad u\in L^\infty(0,\infty;V_\infty)\cap C([\tau,T];H^2)\cap L^1(0,T;W^{2,r}),\\
 &\nabla u\in L^2(0,\infty;H^1)\cap C([\tau,T];H^1\cap L^r),\quad\sqrt\rho\,u_t\in C([\tau,T];L^2),\\
 &\nabla p\in C([\tau,T];L^2)\cap L^1(0,T;L^r),\\
 &\sqrt t\,u\in L^2(0,T;W^{2,r}),\quad \sqrt t\,\nabla p\in L^2(0,T;L^r).
\end{aligned}
\right.
\end{equation}
Furthermore, there exists a constant $C$ independent of the terminal time such that
\begin{align}
 &\sup_{t>0}\|u(t)\|_{H^1}^2
 +\int_0^\infty
 \bigl(\|\nabla u\|_{H^1}^2+\|\sqrt\rho\,u_t\|_2^2
                   +\|\nabla p\|_2^2\bigr)\,dt\le C,\label{inf:global}\\
 &\sup_{t>0}\zeta(t)
 \bigl(\|\sqrt\rho\,u_t(t)\|_2^2+\|\nabla^2u(t)\|_2^2
                   +\|\nabla p(t)\|_2^2\bigr)
 +\int_0^\infty\zeta(t)\|u_t\|_{H^1}^2\,dt\le C.\label{inf:global-w}
\end{align}
For every $t\ge0$, the density perturbation satisfies
$\|\rho(t)-\rho_*\|_\gamma=\|\rho_0-\rho_*\|_\gamma$.
For $2<r<\infty$, we write $W^{-1,r}=(W^{1,r'}(\mathcal D_\infty))^*$ with
$r'=r/(r-1)$. Then, for all $t>0$, we have
\begin{equation}\label{inf:weakdecay}
 \begin{aligned}
 \|\nabla u(t)\|_2 &\le C(1+t)^{-1/2},\\
 \|u(t)\|_r+\|\rho_t(t)\|_{W^{-1,r}}
     &\le C_r(1+t)^{-1/2+1/r}.
 \end{aligned}
\end{equation}
For each fixed solution, the following stronger asymptotic estimates
hold
\[
 \lim_{t\to\infty} t^{1/2}\|\nabla u(t)\|_2=0,\qquad
 \lim_{t\to\infty} t^{1/2-1/r}
 \bigl(\|u(t)\|_r+\|\rho_t(t)\|_{W^{-1,r}}\bigr)=0 .
\]
The constants $C$ in \eqref{inf:global}--\eqref{inf:weakdecay}
depend on $\mu,\rho_*,\allowbreak\|\rho_0\|_\infty,\allowbreak\gamma,\allowbreak
\|\rho_0-\rho_*\|_\gamma$, and $\|u_0\|_{H^1}$, but not on a
positive lower bound for the density. The constant $C_r$  depends, in addition,
on $r$. The finite-time density regularity and higher space-time norms
may additionally depend on
$T,\|\nabla\rho_0\|_\gamma$ and the corresponding exponents.
Uniqueness holds in the class of Definition~\ref{def:strong} \textup{(ii)}, which
includes competing solutions without helical symmetry.
\end{theorem}

\begin{remark} \label{rem:inf-density}
	On $\mathcal D_1$, the no-slip condition forces any nonzero velocity
	to vary between the interior and the wall. Viscous dissipation thus
	controls the $L^2$ norm of the velocity even in the presence of vacuum.
	On $\mathcal D_\infty$,  by contrast, suppose for instance that the density vanishes outside
	a fixed cylinder. By spreading a smooth radial profile of axial velocity
	over increasingly wide annuli in the vacuum region, one obtains helical test
	fields of unit $L^2$ norm with zero kinetic energy and arbitrarily
	small dissipation.

	The assumption $\rho_0-\rho_*\in L^\gamma(\mathcal D_\infty)$ with $\rho_*>0$
	ensures that the set $\{\rho_0<\rho_*/2\}$ has finite volume. Incompressibility
	preserves this volume, and the proof of Lemma~\ref{inf:coercivity}
	uses only its finiteness to recover the $L^2$ bound for the velocity.
	For example, the density $\rho_0(x)=\rho_*[1-(1+|x'|^2)^{-1/\gamma}]$ has a
	bounded low-density region, although $\rho_0-\rho_*\notin L^\gamma$
	since $(1+|x'|^2)^{-1}$ is not integrable on $\mathbb R^2$.

	The density itself is transported without diffusion, and composing
	$\rho(t)-\rho_*$ with the volume-preserving bi-Lipschitz flow
	recovers $\rho_0-\rho_*$. Thus the full $W^{1,\gamma}$ assumption
	is therefore necessary for the density regularity in \eqref{inf:regularity},
	even if that regularity is required at only one positive time.
	On $\mathcal D_1$, the analogous assumption enters only in
	Corollary~\ref{cor:density}.
\end{remark}

\begin{remark}[Absence of exponential decay on the unbounded periodic cylinder]
\label{rem:inf-decay}
Even in the absence of vacuum, the choice $\rho_0=\rho_*>0$ and
$u_0(x)=(0,0,e^{-|x'|^2})$ gives the exact solution
\[
 \rho=\rho_*,\qquad p=0,\qquad
 u(t,x)=(0,0,w(t,|x'|)),
\]
\[
 w(t,r)=\frac{1}{1+4\mu t/\rho_*}
       \exp\left(-\frac{r^2}{1+4\mu t/\rho_*}\right).
\]
The velocity is helical and divergence-free. Since $u\cdot\nabla u=0$,
the momentum equation reduces to the planar heat equation for the
axial component. In particular,
$\|u(t)\|_2\simeq(1+t)^{-1/2}$,
$\|\nabla u(t)\|_2\simeq(1+t)^{-1}$ and
$\|u(t)\|_\infty\simeq(1+t)^{-1}$.
Thus a uniform exponential decay
result analogous to that of Theorem~\ref{Th1.2}
fails on $\mathcal D_\infty$. This solution also satisfies
$u\notin L^2(0,\infty;H^2)$ and
$u\notin L^1(0,\infty;W^{1,\infty})$.
\end{remark}

\begin{remark}[Sharpness of the uniform velocity decay rates]
\label{rem:inf-sharp}
The exponents in \eqref{inf:weakdecay} for $\nabla u$ and $u$ are sharp
uniformly over bounded sets of $H^1$ initial velocities, even for constant
density. To see this, we take the axial flow $u$ from
Remark~\ref{rem:inf-decay} and rescale its horizontal profile by setting
\[
 u_R(t,x)=R^{-1}u(t/R^2,x'/R,x_3),\qquad R\ge1 .
\]
Since $u$ is independent of $x_3$ and solves the planar heat equation,
$u_R$ is again an exact helical solution with $\rho=\rho_*$ and $p=0$.
Its initial $L^2$ norm is independent of $R$ and its initial gradient
norm is $R^{-1}\|\nabla u(0)\|_2$. At time $t=R^2$,
\[
 \|\nabla u_R(R^2)\|_2=R^{-1}\|\nabla u(1)\|_2,\qquad
 \|u_R(R^2)\|_r=R^{2/r-1}\|u(1)\|_r
 \quad (2\le r<\infty).
\]
Hence, at $t=R^2$, both $t^{1/2}\|\nabla u_R(t)\|_2$ and
$t^{1/2-1/r}\|u_R(t)\|_r$ are positive constants independent of $R$.
Consequently, neither exponent in \eqref{inf:weakdecay} can be improved
uniformly over this family, and the two limits following
\eqref{inf:weakdecay} are not uniform. For $r=2$, the
same example rules out any uniform decay rate for $\|u(t)\|_2$.
An individual solution may decay faster, as in Remark~\ref{rem:inf-decay}.
Since $\rho_t\equiv0$ for this family, the argument yields no sharpness
result for $\|\rho_t(t)\|_{W^{-1,r}}$ alone.
\end{remark}

\subsection{Main difficulties and proof strategy} \label{sec:strategy}

Helical symmetry must be incorporated
into the construction of a solution before
uniqueness is available. Invariance of the equations ensures that each helical
transform of a solution is again a solution with the same initial data,
but this alone does not imply that the two solutions coincide.
We therefore choose Stokes projections on $\mathcal D_1$ and Fourier
cutoffs on $\mathcal D_\infty$ that commute with the helical action,
so that each approximate solution inherits
the symmetry of the data.
Once a helical solution has been
constructed, we use its regularity
to compare it with an arbitrary strong solution.

Vacuum complicates the estimate of the convection term in the
$H^1$ energy inequality. The kinetic energy controls
$\|\sqrt\rho\,u\|_2$, whereas viscous dissipation involves
$\|\nabla u\|_2$. Applying \eqref{1-8} directly to $\sqrt\rho\,u$
would require differentiating a possibly discontinuous density.
Even when the helical swirl is nonzero, $|u|$ and $|\nabla u|$
are determined by their profiles on a single cross-section.
We adapt the logarithmic interpolation argument of
Desjardins~\cite{Des1997} to these profiles, taking derivatives
only of the velocity. On $\mathcal D_1$, for helical $\rho$ and $u$
with $0\le\rho\le\bar\rho$ and $u\in H^1_0(\mathcal D_1)^3$,
we obtain
\begin{equation}\label{intro:log}
	\|\sqrt\rho\,u\|_4^2
	\le C(\bar\rho,B)(1+\|\sqrt\rho\,u\|_2)
	\|\nabla u\|_2\sqrt{\log(2+\|\nabla u\|_2^2)} .
\end{equation}
On $\mathcal D_\infty$, we use the $L^2$ control of $u$ provided
by the positive background density to derive \eqref{inf:log},
the analogue of \eqref{intro:log}. On both cylinders, setting
$Y=\log(2+\|\nabla u\|_2^2)$ reduces the resulting differential
inequality to $Y'\le C\|\nabla u\|_2^2Y$. Since the total viscous
dissipation is finite, Gr\"onwall's inequality gives a global
$H^1$ bound for arbitrarily large initial velocities.

To compare two solutions, we need $\|\nabla u\|_\infty$ to be
integrable in time even though $u_t$ may be singular at $t=0$.
On $\mathcal D_1$, the solution of the periodic Stokes system
\eqref{2.8-1} with zero velocity on the lateral wall and
mean-zero pressure satisfies
\begin{equation}\label{intro:stokes}
	\|u\|_{W^{2,q}}+\|p\|_{W^{1,q}}
	\le C(\mathcal D_1,\mu,q)\|f\|_q,
	\qquad 1<q<\infty .
\end{equation}
We apply \eqref{intro:stokes} with $f=-\rho(u_t+u\cdot\nabla u)$.
Near $t=0$, we interpolate between the unweighted $H^2$ estimate
and the time-weighted $W^{2,8}$ estimate to obtain
$u\in L^1(0,1;W^{2,4})$. Sobolev embedding and the exponential
decay estimates then give $\nabla u\in L^1(0,\infty;L^\infty)$.
On $\mathcal D_\infty$, the same interpolation argument based
on the homogeneous Stokes estimate \eqref{inf:stokes} yields
$\nabla u\in L^1(0,T;L^\infty)$ for every $0<T<\infty$.

For a density patch, an arbitrarily small displacement of the
interface can change the density at a point by the full size
of the jump. We therefore compare the densities in $W^{-1,3}$.
Following \cite{DW,CSV}, we transport test functions backward
along the helical flow and bound the density difference by the
time integral of the $L^3$ norm of the velocity difference.
The factor $\sqrt t$ gained by the Cauchy--Schwarz inequality
matches the time weight in the $H^1$ estimate for the material
derivative of the competing solution. Thus the same weight that
removes the need for an initial compatibility condition also
yields uniqueness without differentiating the density or
imposing symmetry on the competing solution.

The distinction between the two cylinders persists even for constant
density. On $\mathcal D_1$, the wall forces at least a fixed fraction
of the kinetic energy to be dissipated in each unit of time. On
$\mathcal D_\infty$, axial flows can vary on arbitrarily large
horizontal scales and hence dissipate energy arbitrarily
slowly. The positive
background density restores control of the velocity but cannot ensure
exponential decay. The key observation is that the dissipation
can increase by at most a fixed factor between any two positive
times. Indeed, helical interpolation bounds its growth rate
relative to its current value by a multiple of the dissipation
itself, whose time integral is finite. The dissipation at time
$t$ is therefore controlled by its average over $[t/2,t]$.
Since the energy lost on this interval tends to zero, we obtain
the rates in \eqref{inf:weakdecay}.

The paper is organized as follows. Section~2 collects the helical embeddings and the Stokes
estimates for both domains. Sections 3 and 4 treat the bounded and the
unbounded periodic cylinder, respectively,
and each begins with a priori estimates.
On the bounded cylinder, we extend the local solution by a uniform
restart argument and then prove Corollary~\ref{cor:density}.
On the unbounded cylinder, we construct solutions on arbitrary
finite intervals and use uniqueness to identify them on their
common intervals of existence.

\ifdim\dimexpr\pagegoal-\pagetotal\relax<9\baselineskip
  \newpage
\fi
\section{Preliminaries}
\subsection{Properties of helical flows}\leavevmode\par

\begin{lemma}[Helical invariance of the Navier--Stokes equations]\label{lem:invariance}
Let $(\rho,u,p)$ solve \eqref{1-1} on either $\mathcal D_1$ or $\mathcal D_\infty$.
For each $\theta\in\mathbb R$, the triple
\[
 \rho_\theta=\rho\circ S_\theta,\qquad
 u_\theta=R_\theta^\top(u\circ S_\theta),\qquad
 p_\theta=p\circ S_\theta
\]
also solves \eqref{1-1} on the same cylinder with the same boundary conditions.
Here $S_\theta$ acts only on the spatial variables. If the initial data in
\eqref{1-2} are helical and the solution is unique in a class invariant under
these transformations, then the solution is helical.
\end{lemma}
\begin{proof}
Since $DS_\theta=R_\theta$ is constant and orthogonal,
$\operatorname{div}u_\theta=(\operatorname{div}u)\circ S_\theta=0$.
The volume-preserving change of variables $x\mapsto S_\theta x$ gives
\[
 \partial_t\rho_\theta+\operatorname{div}(\rho_\theta u_\theta)
 =\bigl(\partial_t\rho+\operatorname{div}(\rho u)\bigr)\circ S_\theta=0
\]
in distributions. By the chain rule,
\[
\begin{aligned}
 \partial_tu_\theta+u_\theta\cdot\nabla u_\theta
 &=R_\theta^\top\bigl((u_t+u\cdot\nabla u)\circ S_\theta\bigr),\\
 -\mu\Delta u_\theta+\nabla p_\theta
 &=R_\theta^\top\bigl((-\mu\Delta u+\nabla p)\circ S_\theta\bigr).
\end{aligned}
\]
Multiplying the first identity by $\rho_\theta$ and adding the second proves
the momentum equation in \eqref{1-1}. The action preserves axial periodicity,
the no-slip condition on $\mathcal D_1$ and the pressure normalization over
$B_1\times\mathbb T$. For helical data,
\[
 \rho_0\circ S_\theta=\rho_0,\qquad
 R_\theta^\top\bigl((\rho_0u_0)\circ S_\theta\bigr)=\rho_0u_0 .
\]
Thus \eqref{1-2} is unchanged. For each fixed $\theta$, uniqueness
gives $(\rho_\theta,u_\theta,p_\theta)=(\rho,u,p)$ for almost every time.
Taking a countable dense set of angles, we may discard a single null
set of times. At each remaining time the spatial actions depend
continuously on $\theta$ in the distribution topology, as one sees
by testing against smooth compactly supported functions. The identities
therefore hold for all angles simultaneously.
\end{proof}

\begin{lemma}[Helical profiles on the two periodic cylinders]\label{lem2.2}
Let $\Omega=B$ or $\mathbb R^2$ and set $\mathcal D=\Omega\times\mathbb T$.
A locally integrable vector field $u$ and a locally integrable scalar
field $\rho$ on $\mathcal D$ are helical if and only if there are planar
profiles $w$ and $\tilde\rho$ on $\Omega$ such that, almost everywhere,
\begin{equation}\label{2.4-1}
 u(x)=R_{x_3}w(y(x)),\qquad \rho(x)=\tilde\rho(y(x)),
\end{equation}
where
\begin{equation}\label{2.4-2}
 y(x)=Q_{-x_3}x'=
 \begin{pmatrix}\cos x_3&-\sin x_3\\ \sin x_3&\cos x_3\end{pmatrix}
 \begin{pmatrix}x_1\\x_2\end{pmatrix}.
\end{equation}
The profiles are unique up to null sets. Write
$\nabla_h=(\partial_{x_1},\partial_{x_2})$ and set $1/\infty=0$.
For either pair $(v,V)=(u,w)$ or $(\rho,\tilde\rho)$ and every
$1\le s\le\infty$, the following identities hold whenever the
indicated norms and weak derivatives exist.
\begin{equation}\label{inf:profile-norm}
 \|v\|_{L^s(\mathcal D)}=(2\pi)^{1/s}\|V\|_{L^s(\Omega)},\qquad
 \|\nabla_h v\|_{L^s(\mathcal D)}=(2\pi)^{1/s}\|\nabla_y V\|_{L^s(\Omega)} .
\end{equation}
On $\mathcal D_1$, if the field has zero lateral trace in the Sobolev
sense, then its profile has zero trace on $\partial B$.
\end{lemma}
\begin{proof}
For smooth fields the profiles are $w(y)=u(y,0)$ and
$\tilde\rho(y)=\rho(y,0)$, as in \cite[Proposition~2.1]{Lop-Maz-Niu}.
For locally integrable fields, we instead introduce the change of
variables $\Phi(y,s)=(Q_sy,s)$.
Since $S_\theta\Phi(y,s)=\Phi(y,s+\theta)$ and $\det D\Phi=1$,
the functions $R_s^\top u(\Phi(y,s))$ and $\rho(\Phi(y,s))$ are
invariant under each fixed translation in $s$ whenever the fields
are helical. Their distributional $s$-derivatives vanish, so they
equal their axial averages almost everywhere. These averages give
the unique profiles in \eqref{2.4-1}. Conversely, the representation
implies the two helical identities for every fixed $\theta$.

On each bounded horizontal disk centered at the origin, $\Phi$ is
smooth and bi-Lipschitz. The horizontal weak chain rule gives
\begin{equation}\label{inf:profile}
 \nabla_h u(x)=R_{x_3}(\nabla_y w)(y)Q_{-x_3},\qquad
 \nabla_h\rho(x)=Q_{-x_3}^{\top}\nabla_y\tilde\rho(y).
\end{equation}
Rotations preserve Euclidean and Frobenius norms as well as horizontal
area. For finite $s$, we integrate over one period to obtain
\eqref{inf:profile-norm}, using exhaustion if $\Omega=\mathbb R^2$.
For $s=\infty$ we take essential suprema. On the disk, the change
of variables preserves the lateral wall and commutes with taking
Sobolev traces.
\end{proof}

\begin{lemma}[Sobolev inequalities for helical functions]\label{lem2.6}
Let $F$ be a helical scalar function or vector field on $\mathcal D_1$.

\smallskip\noindent
\textup{(i)} If $F\in H^1$, then
\begin{equation}\label{l2.4-1}
 \|F\|_4^2\le C\|F\|_2
       \bigl(\|F\|_2+\|\nabla_h F\|_2\bigr).
\end{equation}
If in addition $F$ has zero lateral trace, then
\begin{equation}\label{l2.4-2}
 \|F\|_4^2\le C\|F\|_2\|\nabla_h F\|_2.
\end{equation}

\noindent
\textup{(ii)} For $F\in H^1$ with arbitrary lateral trace,
\begin{equation}\label{hel:general}
 \|F\|_q\le C_q(\|F\|_2+\|\nabla_h F\|_2),
 \qquad 2\le q<\infty .
\end{equation}

\noindent
\textup{(iii)} If $F\in W^{1,p}$, $1\le p<\infty$, has zero lateral trace, then
\begin{equation}\label{l2.5-1}
 \|F\|_q\le C_{p,q}\|\nabla_h F\|_p,\qquad
 \begin{cases}
  1\le q\le 2p/(2-p) &\text{if }1\le p<2,\\
  1\le q<\infty &\text{if }p=2,\\
  1\le q\le\infty &\text{if }2<p<\infty.
 \end{cases}
\end{equation}
\end{lemma}
\begin{proof}
Let $w$ be the planar profile of $F$ from Lemma~\ref{lem2.2}.
By \eqref{inf:profile-norm} it suffices to prove the inequalities
on $B$ with $F$ and $\nabla_h F$ replaced by $w$ and $\nabla_y w$.
For vector fields we may apply the scalar inequalities to $|w|$
since $|\nabla_y|w||\le|\nabla_y w|$ almost everywhere.

The planar Gagliardo--Nirenberg inequality gives
\[
 \|w\|_{L^4(B)}^2\le C\|w\|_{L^2(B)}
  \bigl(\|w\|_{L^2(B)}+\|\nabla_y w\|_{L^2(B)}\bigr).
\]
For zero lateral trace, $w$ vanishes on $\partial B$ in the trace
sense, so Poincar\'e's inequality removes the lower-order term
in parentheses. This proves \textup{(i)} (see also \cite{LN2017}).
The embedding $H^1(B)\hookrightarrow L^q(B)$ for every finite $q\ge2$
gives \textup{(ii)}. For \textup{(iii)}, Poincar\'e's inequality
controls the $W^{1,p}(B)$ norm by $\|\nabla_y w\|_{L^p(B)}$.
We then use the planar Sobolev embedding into $L^{2p/(2-p)}(B)$ if
$1\le p<2$, the embedding into every finite $L^q(B)$ if $p=2$, and
Morrey's inequality if $p>2$. H\"older's inequality on the disk
covers the smaller exponents.
\end{proof}

\begin{corollary}[Helical gradients]\label{cor:grad}
If $u\in H^2(\mathcal D_1)^3$ is helical, then $|\nabla u|$ is a helical
$H^1$ scalar and
\begin{equation}\label{hel:grad}
 \|\nabla u\|_q\le C_q
   (\|\nabla u\|_2+\|\nabla^2u\|_2),\qquad 2\le q<\infty .
\end{equation}
\end{corollary}
\begin{proof}
With $(\nabla u)_{ij}=\partial_j u_i$, the weak chain rule gives
$\nabla u(S_\theta x)=R_\theta\nabla u(x)R_\theta^\top$.
The Frobenius norm is invariant under these rotations. Applying the
chain rule to $(|\nabla u|^2+\varepsilon^2)^{1/2}$ bounds its gradient
by $|\nabla^2u|$. Letting $\varepsilon\downarrow0$ and using dominated
convergence, we obtain $|\nabla|\nabla u||\le|\nabla^2u|$ almost
everywhere, with the derivative zero on $\{\nabla u=0\}$. We use
\eqref{hel:general} because the lateral trace of $|\nabla u|$ may be
nonzero even when $u$ vanishes on the wall.
\end{proof}
\begin{lemma}[A comparison inequality, cf.\ \protect{\cite[Lemma~2.5]{Li2017}}]\label{lem2.10}
Let $T>0$, let $f,g\ge0$ be absolutely continuous on $[0,T]$, and let
$G,\alpha,\beta\ge0$ be measurable with $G,\alpha,t\beta\in L^1(0,T)$.
Suppose $f(0)=0$ and, for some $A>0$,
\begin{equation}\label{2.6-1}
 f'(t)\le A\sqrt{G(t)},\qquad
 g'(t)+G(t)\le\alpha(t)g(t)+\beta(t)f(t)^2
 \quad\text{a.e.\ on }(0,T).
\end{equation}
Then for every $t\in[0,T]$,
\begin{align*}
 f(t)&\le A\sqrt{tg(0)}
     \exp\!\left(\frac{1}{2}\int_0^t(\alpha(s)+A^2s\beta(s))\,ds\right),\\
 g(t)+\int_0^tG(s)\,ds&\le g(0)
     \exp\!\left(\int_0^t(\alpha(s)+A^2s\beta(s))\,ds\right).
\end{align*}
In particular, $g(0)=0$ implies $f=g=0$ on $[0,T]$ and $G=0$ almost everywhere.
\end{lemma}
\begin{proof}
Integration and Cauchy--Schwarz give $f(t)^2\le A^2t\int_0^tG(s)\,ds$.
Thus \eqref{2.6-1} yields
\[
 \frac{d}{dt}\left(g(t)+\int_0^tG(s)\,ds\right)
 \le (\alpha(t)+A^2t\beta(t))\left(g(t)+\int_0^tG(s)\,ds\right).
\]
Gr\"onwall's inequality gives the second bound and hence the first by the estimate for $f(t)^2$.
\end{proof}

\subsection{Estimates on the bounded periodic cylinder}\label{sec:sup-lemmas}\leavevmode\par

The next inequality controls the weighted velocity without differentiating
the density. We adapt the logarithmic interpolation argument of
Desjardins \cite{Des1997} to the disk.
\begin{lemma}[Logarithmic interpolation inequality]\label{lem2.3}
Let $\rho$ be a helical scalar function on $\mathcal D_1$ with
$0\le\rho\le\bar\rho$ almost everywhere. Let $u\in H^1(\mathcal D_1)$
be a helical vector field with zero lateral trace. Then
\begin{equation}\label{2.5-1}
\begin{aligned}
\|\sqrt{\rho}u\|^2_{L^4(\mathcal D_1)}
&\le C\bigl(1+\|\sqrt{\rho}u\|_{L^2(\mathcal D_1)}\bigr)\|\nabla u\|_{L^2(\mathcal D_1)}
  \sqrt{\log\bigl(2+\|\nabla u\|^2_{L^2(\mathcal D_1)}\bigr)} ,
\end{aligned}
\end{equation}
where the constant $C$ depends only on $\bar\rho$ and $B$. The same estimate holds for a helical scalar function $u$ with the same trace.
\end{lemma}
\begin{proof}
Let $w$ and $\tilde\rho$ be the profiles of $u$ and $\rho$ from
Lemma~\ref{lem2.2}. Then $w\in H^1_0(B)$ and
$0\le\tilde\rho\le\bar\rho$ almost everywhere on $B$.
By \eqref{2.4-1} and the orthogonality of $R_{x_3}$,
\begin{equation}\label{2.5-2}
\rho(x)|u(x)|^2=\tilde\rho(y(x))|w(y(x))|^2 .
\end{equation}
The change of variables $x'\mapsto y$ maps $B$ onto itself with unit Jacobian. Thus
\begin{equation}\label{2.5-3}
\|\sqrt{\rho}u\|^2_{L^2(\mathcal D_1)}
 =\int_0^{2\pi}\!\int_B\rho|u|^2\,dx'\,dx_3
 =2\pi\|\sqrt{\tilde\rho}w\|^2_{L^2(B)} .
\end{equation}

Following \cite[Lemma~1]{Des1997}, we first keep the upper
interpolation exponent $p$ free. For $p\ge4$, the two-dimensional
Trudinger inequality applied to $|w|\in H^1_0(B)$ yields
$\|w\|_{L^p(B)}\le C(B)\sqrt p\,\|\nabla w\|_{L^2(B)}$,
with $C(B)$ independent of $p$.
Interpolating $\sqrt{\tilde\rho}w$ between $L^2(B)$ and $L^p(B)$
and using $\tilde\rho\le\bar\rho$, we obtain
\[
 \|\sqrt{\tilde\rho}w\|_{L^4(B)}^2
 \le \|\sqrt{\tilde\rho}w\|_{L^2(B)}^{1-\frac{2}{p-2}}
      \bigl(C(B)\sqrt{p\bar\rho}\,\|\nabla w\|_{L^2(B)}\bigr)^{1+\frac{2}{p-2}} .
\]
To control the extra power of $\|\nabla w\|_{L^2(B)}$, we choose
$p=4+2\log(2+\|\nabla w\|_{L^2(B)}^2)$. Then
$\|\nabla w\|_{L^2(B)}^{\frac{2}{p-2}}\le e^{\frac{1}{2}}$ and
$p^{\frac{1}{p-2}}\le 2$. Also, $\sqrt p\le C\sqrt{\log(2+\|\nabla w\|_{L^2(B)}^2)}$.
Since $0<1-\frac{2}{p-2}<1$, the first factor is bounded by
$1+\|\sqrt{\tilde\rho}w\|_{L^2(B)}$.
Applying the same change of variables as in \eqref{2.5-3} now gives
\begin{equation}\label{2.5-4}
\begin{aligned}
\|\sqrt{\rho}u\|^2_{L^4(\mathcal D_1)}
 &=\sqrt{2\pi}\,\|\sqrt{\tilde\rho}w\|^2_{L^4(B)}\\
 &\le C(\bar\rho,B)\bigl(1+\|\sqrt{\tilde\rho}w\|_{L^2(B)}\bigr)
         \|\nabla w\|_{L^2(B)}
         \sqrt{\log\bigl(2+\|\nabla w\|^2_{L^2(B)}\bigr)} .
\end{aligned}
\end{equation}

By \eqref{inf:profile-norm} and \eqref{2.5-3},
\begin{align*}
 \|\nabla w\|_{L^2(B)}
 &= (2\pi)^{-1/2}\|\nabla_h u\|_{L^2(\mathcal D_1)}
 \le (2\pi)^{-1/2}\|\nabla u\|_{L^2(\mathcal D_1)},\\
 \|\sqrt{\tilde\rho}w\|_{L^2(B)}
 &= (2\pi)^{-1/2}\|\sqrt\rho u\|_{L^2(\mathcal D_1)} .
\end{align*}
Substitution into \eqref{2.5-4} proves \eqref{2.5-1}.
The same identities apply to a helical scalar $u$.
\end{proof}

To handle axial periodicity and the no-slip condition simultaneously,
we follow the localization argument of \cite{c26}. A cutoff in the
axial variable reduces the Stokes estimates to those for the Dirichlet
problem on a smooth bounded domain.
\begin{lemma}[Stokes estimates on the bounded periodic cylinder]\label{lem2.8}
Let $1<q<\infty$ and $\mu>0$. For every $f\in L^q(\mathcal D_1)^3$ there is a unique pair
$u\in W^{2,q}_{\rm per}(\mathcal D_1)^3$, $p\in W^{1,q}_{\rm per}(\mathcal D_1)$ satisfying
\begin{align}\label{2.8-1}
-\mu\triangle u+\nabla p=f,\quad \mathrm{div}\,u=0,\quad u|_{\partial B\times\mathbb T}=0,\quad \int_{\mathcal D_1}p\,dx=0.
\end{align}
Moreover,
\begin{align}\label{2.8-2}
\|u\|_{W^{2, q}(\mathcal{D}_1)}+\|p\|_{W^{1, q}(\mathcal{D}_1)}\leq C\|f\|_{L^q(\mathcal{D}_1)},
\end{align}
where $C$ depends only on $\mathcal D_1$, $q$ and $\mu$.
\end{lemma}
\begin{proof}
\textit{Step 1. Localization and a preliminary estimate.}
Let $E$ denote periodic extension in $x_3$ and set
$\mathcal D_0=B\times(-\pi,3\pi)$. For $m=1,2$, the traces of a
periodic $W^{m,q}$ function and its derivatives through order $m-1$
agree on the two axial faces. Thus extension across these faces
introduces no boundary terms in the weak derivatives. Since
$\mathcal D_0$ covers two periods, for $m=0,1,2$ we have
\[
 \|Ez\|_{W^{m,q}(\mathcal D_0)}
 =2^{1/q}\|z\|_{W^{m,q}(\mathcal D_1)}
 \qquad (z\in W^{m,q}_{\rm per}(\mathcal D_1)).
\]
Choose $\chi=\chi(x_3)\in C_c^\infty(-\pi,3\pi)$ equal to one near
$[0,2\pi]$, and a smooth bounded domain $\mathcal D'$ that coincides
with the cylinder in the strip $-\pi<x_3<3\pi$.

Suppose $(u,p)$ solves \eqref{2.8-1} in the stated spaces. Extend
$(v,P)=(\chi Eu,\chi Ep)$ by zero to the rest of $\mathcal D'$.
The lateral boundary condition and the support of $\chi$ give
$v|_{\partial\mathcal D'}=0$. By the product rule,
\[
 \begin{aligned}
 -\mu\Delta v+\nabla P
  &=\chi Ef-2\mu\chi'\partial_3(Eu)-\mu\chi''Eu
                   +\chi'(Ep)e_3=:F,\\
 \operatorname{div}v&=\chi'(Eu)_3=:g .
 \end{aligned}
\]
In particular, $F\in L^q(\mathcal D')$ and $g\in W^{1,q}(\mathcal D')$, with
\[
 \nabla g=\chi''(Eu)_3e_3+\chi'\nabla(Eu)_3,\qquad
 \int_{\mathcal D'}g\,dx=\int_{\mathcal D'}\operatorname{div}v\,dx=0.
\]
Subtracting the mean of $P$ on $\mathcal D'$, we apply the Dirichlet
Stokes estimate \cite[Theorem~IV.6.1]{c30} and the extension identity to get
\begin{align*}
 \|v\|_{W^{2,q}(\mathcal D')}+\|\nabla P\|_{L^q(\mathcal D')}
 &\le C\bigl(\|F\|_{L^q(\mathcal D')}+\|g\|_{W^{1,q}(\mathcal D')}\bigr)\\
 &\le C\bigl(\|f\|_q+\|u\|_{W^{1,q}}+\|p\|_q\bigr).
\end{align*}
On the central cell $\chi=1$, and the original pressure $p$ has
zero mean there. Hence Poincar\'e's inequality gives
\begin{equation}\label{2.8-7}
 \|u\|_{W^{2,q}}+\|p\|_{W^{1,q}}
 \le C\bigl(\|f\|_q+\|u\|_{W^{1,q}}+\|p\|_q\bigr).
\end{equation}

\par\textit{Step 2. Weak solutions and regularity for smooth data.}
Let $f\in L^2(\mathcal D_1)^3$. Denote by $X$ the space of periodic
$H^1$ vector fields with zero lateral trace. Poincar\'e's inequality
on each horizontal disk gives $\|z\|_2\le C\|\nabla z\|_2$ on $X$.
The Lax--Milgram theorem therefore yields a unique
$u\in H^1_{0,\sigma}$ such that
\[
 \mu\int_{\mathcal D_1}\nabla u:\nabla z\,dx
 =\int_{\mathcal D_1}f\cdot z\,dx
 \qquad (z\in H^1_{0,\sigma}).
\]
To recover the pressure, take any mean-zero $b\in L^2(\mathcal D_1)$.
The Bogovski\u{\i} operator on the bounded Lipschitz domain
$B\times(0,2\pi)$ gives $z\in H^1_0(B\times(0,2\pi))^3$ with
\[
 \operatorname{div}z=b,\qquad \|\nabla z\|_2\le C\|b\|_2.
\]
Both axial traces vanish, so $z$ belongs to $X$ after identification
of the two faces. This bounded right inverse of the divergence gives
the inf-sup condition on $X$. Hence there is a unique mean-zero
$p\in L^2$ satisfying
\[
 \mu\int_{\mathcal D_1}\nabla u:\nabla z\,dx
 -\int_{\mathcal D_1}p\,\operatorname{div}z\,dx
 =\int_{\mathcal D_1}f\cdot z\,dx
 \qquad (z\in X).
\]

To verify the equations for the periodic extensions, we sum the
axial translates of a smooth compactly supported test field on
$B\times\mathbb R$ over $2\pi k$, $k\in\mathbb Z$. We insert the
resulting periodic field into the weak formulation and unfold the
integrals to obtain the extended equations in distributions.
Thus $(v,P)\in H^1_0(\mathcal D')^3\times L^2(\mathcal D')$ solves
the localized system of Step~1 with $F\in L^2$ and mean-zero $g\in H^1$.
Dirichlet regularity yields $v\in H^2$ and $P\in H^1$ on $\mathcal D'$.
Since $\chi=1$ near the closed central cell, this gives
$u\in H^2_{\rm per}$ and $p\in H^1_{\rm per}$.

If $f$ is smooth up to the lateral wall and periodic, the embeddings
$H^2\hookrightarrow W^{1,6}$ and $H^1\hookrightarrow L^6$ give
$F\in L^6$ and $g\in W^{1,6}$ on $\mathcal D'$. Reapplying Dirichlet
regularity yields $u\in W^{2,6}_{\rm per}$ and $p\in W^{1,6}_{\rm per}$.
Now $u,\nabla u,p$ are bounded. The formulas in Step~1 therefore give
$F\in L^q$ and $g\in W^{1,q}$ for every $1<q<\infty$, whence
\[
 u\in W^{2,q}_{\rm per}(\mathcal D_1)^3,\qquad
 p\in W^{1,q}_{\rm per}(\mathcal D_1).
\]

\par\textit{Step 3. Uniqueness by duality.}
Let $(u,p)$ solve \eqref{2.8-1} with $f=0$ and fix $q'=q/(q-1)$.
For any smooth periodic field $h$, Step~2 gives a solution
$(w,\pi)\in W^{2,q'}_{\rm per}\times W^{1,q'}_{\rm per}$ of
\[
 -\mu\Delta w+\nabla\pi=h,\qquad \operatorname{div}w=0,\qquad
 w|_{\partial B\times\mathbb T}=0.
\]
The conjugate exponents justify both integrations by parts.
The lateral boundary terms vanish by the zero traces, and the
axial terms cancel by periodicity. Using both divergence constraints,
we obtain
\begin{align*}
 \int_{\mathcal D_1}u\cdot h\,dx
 &=\mu\int_{\mathcal D_1}\nabla u:\nabla w\,dx
       -\int_{\mathcal D_1}\pi\,\operatorname{div}u\,dx\\
 &=\int_{\mathcal D_1}(-\mu\Delta u+\nabla p)\cdot w\,dx
       +\int_{\mathcal D_1}p\,\operatorname{div}w\,dx=0 .
\end{align*}
Since $h$ is arbitrary, $u=0$. Then $\nabla p=0$, and the zero-mean
condition gives $p=0$.

\par\textit{Step 4. Removal of the lower-order terms and existence for general data.}
If \eqref{2.8-2} failed for some $q$, normalization would give
solutions $(u_j,p_j)$ of \eqref{2.8-1} with data $f_j$ such that
\[
 \|u_j\|_{W^{2,q}}+\|p_j\|_{W^{1,q}}=1,\qquad
 \|f_j\|_q\longrightarrow0.
\]
By weak compactness and the compact embeddings on the bounded cell,
a subsequence converges weakly in $W^{2,q}\times W^{1,q}$ and strongly
in $W^{1,q}\times L^q$. The weak limit solves the homogeneous system
and retains the periodicity, lateral trace and pressure normalization.
By Step~3 the limit is zero. Along this subsequence, the localized
estimate \eqref{2.8-7} now leads to the contradiction
\[
 1\le C\bigl(\|f_j\|_q+\|u_j\|_{W^{1,q}}+\|p_j\|_q\bigr)
 \longrightarrow0.
\]
Finally, choose smooth periodic $f_j\to f$ in $L^q$ and let
$(u_j,p_j)$ be the solutions from Step~2. Applying \eqref{2.8-2}
to their differences gives
\[
 \|u_j-u_k\|_{W^{2,q}}+\|p_j-p_k\|_{W^{1,q}}
 \le C\|f_j-f_k\|_q\longrightarrow0 .
\]
The strong limit in $W^{2,q}_{\rm per}\times W^{1,q}_{\rm per}$
satisfies \eqref{2.8-1} and \eqref{2.8-2}. Step~3 gives uniqueness.
\end{proof}

\subsection{Estimates on the unbounded periodic cylinder}\label{sec:inf-lemmas}

\begin{lemma}[Helical interpolation]
\label{inf:profile-lemma}
For any helical field $v\in H^1(\mathcal D_\infty)$,
\begin{equation}\label{inf:GN}
 \|v\|_s\le C_s\|v\|_2^{2/s}\|\nabla_hv\|_2^{1-2/s},
 \qquad 2\le s<\infty.
\end{equation}
\begin{equation}\label{inf:largep}
 \|v\|_\ell\le C\sqrt{\ell}\,\|v\|_{H^1},
 \qquad 4\le\ell<\infty .
\end{equation}

Here $C_s$ may depend on $s$, whereas $C$ in \eqref{inf:largep}
is independent of $\ell$. Both inequalities hold for helical scalars
as well. If in addition $v\in H^2(\mathcal D_\infty)$, then

\begin{equation}\label{inf:grad}
 \begin{aligned}
 \|\nabla v\|_s
 &\le C_s\|\nabla v\|_2^{2/s}
            \|\nabla_h\nabla v\|_2^{1-2/s}
 \le C_s(\|\nabla v\|_2+\|\nabla^2v\|_2),\\
 \|\nabla v\|_4^2
 &\le C\|\nabla v\|_2\|\nabla^2v\|_2,\qquad 2\le s<\infty .
 \end{aligned}
\end{equation}

\end{lemma}

\begin{proof}
\textit{Step 1. Planar Gagliardo--Nirenberg interpolation.}
Let $W$ be the profile of $v$ given by Lemma~\ref{lem2.2}
with $\Omega=\mathbb R^2$. By \eqref{inf:profile-norm},
$W\in H^1(\mathbb R^2)$.
The two-dimensional Gagliardo--Nirenberg inequality \cite{n19} gives
\[
 \|W\|_{L^s(\mathbb R^2)}
 \le C_s\|W\|_{L^2(\mathbb R^2)}^{2/s}
         \|\nabla W\|_{L^2(\mathbb R^2)}^{1-2/s},
 \qquad 2\le s<\infty .
\]
For a vector profile we apply the scalar inequality to its magnitude.
Returning to the cylinder via \eqref{inf:profile-norm}, we obtain
\eqref{inf:GN} in both cases.

\textit{Step 2. Dependence of the constants on the integrability exponent.}
Set $\ell'=\ell/(\ell-1)$. Hausdorff--Young and H\"older's
inequalities on the planar profile, with $1/\ell'=1/2+1/m$, give

\[
 \|W\|_{L^\ell(\mathbb R^2)}
 \le C\|\widehat W\|_{L^{\ell'}(\mathbb R^2)}
 \le C\|(1+|\xi|^2)^{1/2}\widehat W\|_2
              \|(1+|\xi|^2)^{-1/2}\|_m,
 \quad m=\frac{2\ell}{\ell-2}.
\]
\[
 \int_{\mathbb R^2}(1+|\xi|^2)^{-m/2}\,d\xi
 =2\pi\int_0^\infty (1+r^2)^{-m/2}r\,dr
 =\frac{2\pi}{m-2}.
\]
\[
 \|(1+|\xi|^2)^{-1/2}\|_m
 =\left(\frac{\pi(\ell-2)}2\right)^{1/m}
 \le C\sqrt{\ell}.
\]

The Fourier normalization and Hausdorff--Young constants are
uniformly bounded, by interpolation between the $L^1\to L^\infty$
estimate and Plancherel's identity. Plancherel and the control of
the planar norm by the three-dimensional $H^1$ norm imply
$\|W\|_\ell\le C\sqrt\ell\,\|W\|_{H^1(\mathbb R^2)}$.
Using \eqref{inf:profile-norm}, with its uniformly bounded
conversion factors for $\ell\ge4$, proves \eqref{inf:largep}.

\textit{Step 3. Helical interpolation for gradients.}
Weak differentiation of the helical identity gives
\[
 (\nabla v)(S_\theta x)=
 \begin{cases}
 R_\theta(\nabla v)(x)R_\theta^\top &\text{for a vector field},\\
 R_\theta(\nabla v)(x) &\text{for a scalar function}.
 \end{cases}
\]
Here scalar gradients are column vectors. Orthogonality of $R_\theta$
makes $|\nabla v|$ a helical scalar in both cases. Set
$g_\varepsilon=(|\nabla v|^2+\varepsilon^2)^{1/2}-\varepsilon$.
Then $0\le g_\varepsilon\le|\nabla v|$ and
$g_\varepsilon\to|\nabla v|$ in $L^2$. Weak differentiation and
Cauchy--Schwarz give $|\partial_jg_\varepsilon|
\le|\partial_j\nabla v|$. Letting $\varepsilon\downarrow0$ and
applying dominated convergence and the weak chain rule, we obtain
\[
 |\partial_j|\nabla v||\le|\partial_j\nabla v|
 \quad\text{a.e.},\qquad
 |\nabla_h|\nabla v||\le|\nabla_h\nabla v|.
\]
Thus $|\nabla v|\in H^1$, and \eqref{inf:grad} follows from
\eqref{inf:GN} applied to this scalar function. The case $s=4$
is the Ladyzhenskaya inequality for gradients.
\end{proof}

\begin{remark}
In contrast to the bounded case, the lower-order norm in
\eqref{inf:GN} cannot simply be replaced by the gradient norm.
For instance, $v_R(x)=(0,0,\psi(x'/R))$, with a nonzero smooth
compactly supported radial $\psi$, is solenoidal and helical,
with $\|v_R\|_s\simeq R^{2/s}$ while $\|\nabla v_R\|_2$
is independent of $R$.
\end{remark}

\begin{lemma}[Homogeneous Stokes estimates]
\label{inf:stokes-lemma}
Let $\mu>0$, $1<r<\infty$, and
$f\in L^2(\mathcal D_\infty;\mathbb R^3)\cap L^r(\mathcal D_\infty;\mathbb R^3)$.
Suppose that an axially periodic field $v\in H^2$ and a periodic
distribution $p$ with $\nabla p\in L^2$ satisfy
\[
 -\mu\Delta v+\nabla p=f,\qquad \operatorname{div}v=0 .
\]
Then

\begin{equation}\label{inf:stokes}
 \mu\|\nabla^2v\|_r+\|\nabla p\|_r
 \le C_r\|f\|_r,\qquad 1<r<\infty .
\end{equation}

The constant $C_r$ depends only on $r$ and the fixed periodic
domain. Helical symmetry is not required.
Moreover, if $v\in H^2_\sigma$ satisfies
$-\mu\Delta v=\mathbb P f$, where $\mathbb P$ is the Leray projection
on $\mathcal D_\infty$ defined by the mixed Fourier transform, then there is an
axially periodic pressure $p\in H^1_{\rm loc}$ satisfying the original
Stokes equation.
This pressure is unique modulo constants and obeys the same estimate.
\end{lemma}

\begin{proof}
\textit{Step 1. The mixed Fourier transform.}
We take the Fourier transform in the horizontal variables and expand
in a Fourier series in $x_3$. Since the axial period is $2\pi$, the
frequency vector and the symbol of the Leray projection are
\[
 \kappa=(\xi_1,\xi_2,k)\in\mathbb R^2\times\mathbb Z,\qquad
 \Pi(\kappa)=I-\frac{\kappa\otimes\kappa}{|\kappa|^2}
 \quad(\kappa\ne0).
\]
The matrix $\Pi(\kappa)$ projects orthogonally onto $\kappa^\perp$.
The divergence constraint implies $\kappa\cdot\widehat v=0$, while
the vanishing curl of $\nabla p$ implies that $\widehat{\nabla p}$ is
parallel to $\kappa$. Applying $\Pi$ and $I-\Pi$ to the transformed
Stokes equation, we obtain
\[
 \mu|\kappa|^2\widehat v=\Pi(\kappa)\widehat f,\qquad
 \widehat{\nabla p}=(I-\Pi(\kappa))\widehat f.
\]
The value at the origin is immaterial because that point has
zero mixed frequency measure. In particular,
\[
 \mu\widehat{\partial_i\partial_jv_\ell}
 =-\sum_{m=1}^3
    \frac{\kappa_i\kappa_j}{|\kappa|^2}
             \Pi_{\ell m}(\kappa)\widehat f_m,\qquad
 \widehat{\partial_ip}
   =\sum_{m=1}^3\frac{\kappa_i\kappa_m}{|\kappa|^2}\widehat f_m.
\]
For $r=2$, Plancherel's identity and these bounded symbols
immediately imply \eqref{inf:stokes}. We also have
$\|\nabla^2v\|_2=\|\Delta v\|_2$, using the Frobenius norm.

\textit{Step 2. Multiplier estimates in general $L^r$ spaces.}
Regard each scalar symbol above as a function $m$ on
$\mathbb R^3\setminus\{0\}$. Such symbols are linear combinations of
constants and products of two or four Euclidean Riesz transform
symbols. Hence $T_m$ is bounded on $L^r(\mathbb R^3)$ for
$1<r<\infty$, by the classical $L^r$ boundedness of the Riesz transforms.
To apply de Leeuw's restriction theorem rigorously, first remove
the discontinuity at the origin. Set
\[
 m_\varepsilon(\xi)=
 (1-e^{-|\xi|^2/\varepsilon^2})m(\xi),\quad \xi\ne0,
 \qquad m_\varepsilon(0)=0.
\]
Since $m$ is bounded and smooth away from the origin,
$m_\varepsilon$ is continuous on all of $\mathbb R^3$.
The Gaussian multiplier $e^{-|\xi|^2/\varepsilon^2}$ is convolution
with a heat kernel of $L^1$ norm one. Thus, for each $\varepsilon>0$,
\[
 \|T_{m_\varepsilon}\|_{L^r(\mathbb R^3)\to L^r(\mathbb R^3)}
 \le 2\|T_m\|_{L^r(\mathbb R^3)\to L^r(\mathbb R^3)}
 \le C_r .
\]
The classical de Leeuw restriction theorem \cite{deleeuw}
restricts the continuous Euclidean multiplier symbol to the closed
subgroup $\mathbb R^2\times\mathbb Z\subset\mathbb R^3$,
whose dual group is $\mathbb R^2\times\mathbb T$. Hence
\[
 \|T_{m_\varepsilon|_{\mathbb R^2\times\mathbb Z}} f\|_{L^r(\mathcal D_\infty)}
 \le C_r\|f\|_{L^r(\mathcal D_\infty)}.
\]
With consistent normalizations of the Haar measures, this bound is
independent of $\varepsilon$. The cutoff allows us to apply the
restriction theorem without evaluating the original symbol at its
discontinuity.
Since $f\in L^2\cap L^r$, Plancherel's identity and dominated
convergence give strong convergence in $L^2$ to the multiplier
with symbol $m|_{\mathbb R^2\times\mathbb Z}$.
We select a subsequence converging almost everywhere and apply
Fatou's lemma to recover the $L^r$ bound for the limiting multiplier.
Summing over the second derivatives of the velocity and the
components of the pressure gradient proves \eqref{inf:stokes}.

\textit{Step 3. Recovery of a periodic pressure from the projected equation.}
If only $-\mu\Delta v=\mathbb P f$ is initially known,
one must show that $(I-\mathbb P)f$ is the gradient of a
periodic scalar. For $\delta>0$ define
\[
 \widehat{p_\delta}(\kappa)
 =-i\,\mathbf 1_{\{|\kappa|\ge\delta\}}
                   \frac{\kappa\cdot\widehat f(\kappa)}{|\kappa|^2}.
\]
Then $p_\delta\in H^1(\mathcal D_\infty)$, and Plancherel's identity
and dominated convergence give
\[
 \nabla p_\delta\longrightarrow (I-\mathbb P)f
       \quad\text{in }L^2(\mathcal D_\infty).
\]
Subtract the mean of each $p_\delta$ over $B_1\times\mathbb T$.
On each $B_R\times\mathbb T$ with $R\ge1$, the local Poincar\'e
inequality, together with the zero mean on this fixed subdomain,
shows that the normalized functions form a Cauchy family
in $H^1(B_R\times\mathbb T)$.
Their limit defines an axially periodic $p\in H^1_{\rm loc}$ with
$\nabla p=(I-\mathbb P)f$. Therefore
$-\mu\Delta v+\nabla p=f$. Two such pressures have identical
gradients and differ only by a constant on the connected domain.
The estimate of Step 2 applies to the recovered pressure gradient.
\end{proof}

\begin{remark}
The homogeneous estimate \eqref{inf:stokes} controls the second
derivatives of the velocity and the pressure gradient. It gives
no direct bound on the full $L^r(\mathcal D_\infty)$ norms of $v$ and $p$.
In Section~\ref{sec:inf-estimates} we combine Lemma~\ref{inf:coercivity}
with the energy identity to obtain the lower-order velocity
estimate \eqref{inf:low}.
We normalize the pressure on a fixed local subdomain.
At the approximation stage we use only the Fourier identity for
$r=2$ and the $L^2$ contractivity of $P_N$. We apply the general
$L^r$ estimates to the limiting Stokes equation, so we need no
uniform $L^r$ bound for the sharp frequency cutoff $P_N$.
\end{remark}

\section{The bounded periodic cylinder}\label{sec:bounded}

\subsection{A priori estimates}\label{sec:apriori}
We derive estimates for smooth helical solutions of \eqref{1-1}--\eqref{1-2}
on $\mathcal D_1\times[0,T]$ with strictly positive density. The constants
are independent of $T$, the positive lower bound of the density and
the derivatives of the initial density. In Section~\ref{sec:global-proof}
we apply the velocity estimates of Lemmas~\ref{lem3.1}--\ref{lem3.3}
to the Galerkin approximations. We recover the pressure and apply
Lemma~\ref{lem3.4} after passage to the limit. All norms below are on $\mathcal D_1$ unless otherwise indicated.
\begin{lemma}[Basic energy estimates and exponential decay]\label{lem3.1}
There exists $\lambda>0$ depending only on $\mu$, $\|\rho_0\|_\infty$ and the Poincar\'e constant of $\mathcal D_1$ such that
\begin{equation}\label{3.1-1}
0\le\rho(x,t)\le\|\rho_0\|_\infty\quad\text{for almost every }(x,t)\in\mathcal D_1\times(0,T),
\end{equation}
\begin{equation}\label{3.1-2}
 \sup_{0\le t\le T}\|\sqrt\rho u\|_2^2+\int_0^T\|\nabla u\|_2^2\,dt
 \le C\|\sqrt{\rho_0}u_0\|_2^2,
\end{equation}
and
\begin{equation}\label{3.1-3}
 \sup_{0\le t\le T}e^{2\lambda t}\|\sqrt\rho u\|_2^2
 +\int_0^Te^{\lambda t}\|\nabla u\|_2^2\,dt
 \le C\|\sqrt{\rho_0}u_0\|_2^2.
\end{equation}
Here $C$ may be chosen to depend only on $\mu$.
\end{lemma}
\begin{proof}
The transport equation preserves the pointwise bounds on the density,
which proves \eqref{3.1-1}. We test the momentum equation with $u$.
By $\rho_t=-\operatorname{div}(\rho u)$ and the boundary conditions,
the convection term combines with the time derivative to yield
\begin{align}\label{3.1-4}
 \frac{d}{dt}\|\sqrt\rho u\|_2^2+2\mu\|\nabla u\|_2^2=0 .
\end{align}
Integrating in time proves \eqref{3.1-2}. To deduce exponential decay,
we compare the kinetic energy with the dissipation. Let $w$ be the
profile of $u$ from Lemma~\ref{lem2.2}. By \eqref{inf:profile-norm}
and Poincar\'e's inequality on $B$,
\begin{align}\label{3.1-5}
 \|u\|_2^2&=2\pi\|w\|_{L^2(B)}^2
 \le 2\pi C_p\|\nabla_y w\|_{L^2(B)}^2
 = C_p\|\nabla_h u\|_2^2\le C_p\|\nabla u\|_2^2,\nonumber\\
 \|\sqrt\rho u\|_2^2&\le C_p\|\rho_0\|_\infty\|\nabla u\|_2^2 .
\end{align}
Choose $\lambda=\frac{\mu}{C_p(1+\|\rho_0\|_\infty)}$. Then \eqref{3.1-4} and \eqref{3.1-5} yield
\begin{align}\label{3.1-energy-decay}
 \frac{d}{dt}\|\sqrt\rho u\|_2^2+2\lambda\|\sqrt\rho u\|_2^2\le0 .
\end{align}
We integrate this differential inequality to obtain
\begin{align}\label{3.1-7}
 \sup_{0\le t\le T} e^{2\lambda t}\|\sqrt\rho u\|_2^2\le\|\sqrt{\rho_0}u_0\|_2^2 .
\end{align}
To retain control of the dissipation, we multiply \eqref{3.1-4} by
$e^{\lambda t}$ and use \eqref{3.1-5} to obtain
\begin{align}\label{3.1-8}
 \frac{d}{dt}\bigl(e^{\lambda t}\|\sqrt\rho u\|_2^2\bigr)
 +2\mu e^{\lambda t}\|\nabla u\|_2^2
 =\lambda e^{\lambda t}\|\sqrt\rho u\|_2^2
 \le\mu e^{\lambda t}\|\nabla u\|_2^2 .
\end{align}
Integrating in time yields
\begin{align}\label{3.1-9}
 \mu\int_0^T e^{\lambda t}\|\nabla u\|_2^2\,dt\le\|\sqrt{\rho_0}u_0\|_2^2 .
\end{align}
Combining \eqref{3.1-7} and \eqref{3.1-9} proves \eqref{3.1-3}.
\end{proof}

\vskip .1in

Applying \eqref{l2.4-1} to $|\nabla u|$ and using $L^4\hookrightarrow L^3$
and Corollary~\ref{cor:grad}, we obtain
\begin{align}\label{3.2-GN}
\|\nabla u\|_4^2&\le C\|\nabla u\|_2\bigl(\|\nabla^2u\|_2+\|\nabla u\|_2\bigr),\nonumber\\
\|\nabla u\|_3^2&\le C\|\nabla u\|_2\bigl(\|\nabla^2u\|_2+\|\nabla u\|_2\bigr),\nonumber\\
\|\nabla u\|_q&\le C_q\bigl(\|\nabla^2u\|_2+\|\nabla u\|_2\bigr),\qquad 2\le q<\infty.
\end{align}
The lateral Poincar\'e inequality gives
$\|\sqrt{\rho_0}u_0\|_2\le C\|\rho_0\|_\infty^{\frac{1}{2}}\|\nabla u_0\|_2$.
\vskip .1in

\begin{lemma}[Global $H^1$ estimates]\label{lem3.2}
On the fixed domain $\mathcal D_1$, there exists a constant $C$ depending only on $\mu$, $\|\rho_0\|_\infty$ and $\|\nabla u_0\|_2$ such that
\begin{equation}\label{3.2-1}
\sup_{0<t\le T}t^i\|\nabla u(t)\|_2^2
+\int_0^T t^i\|\sqrt{\rho}u_t\|_2^2\,dt\le C,\qquad i=0,1,
\end{equation}
and, with $\lambda$ as in Lemma~\ref{lem3.1},
\begin{equation}\label{3.2-2}
\begin{aligned}
&\sup_{0<t\le T}e^{\lambda t}\|\nabla u(t)\|_2^2\\
&\quad+\int_0^T e^{\lambda t}\bigl(\|\sqrt{\rho}u_t\|_2^2
       +\|u\|_{H^2}^2+\|p\|_{H^1}^2\bigr)\,dt\le C.
\end{aligned}
\end{equation}
\end{lemma}
\begin{proof}
The main difficulty is to bound convection in terms of the available
dissipation. We first use the Stokes estimate to eliminate the second
derivatives of $u$ and then apply logarithmic interpolation to the
weighted velocity.

Testing the momentum equation with the divergence-free field $u_t$
and using \eqref{3.2-GN}, we obtain
\begin{align}\label{3.2-3}
\frac{\mu}{2}\frac{d}{dt}\|\nabla u\|_2^2+\|\sqrt{\rho}u_t\|_2^2
 &=-\int_{\mathcal D_1}\rho(u\cdot\nabla u)\cdot u_t\,dx\nonumber\\
 &\le \|\sqrt{\rho}u\|_4\|\nabla u\|_4\|\sqrt{\rho}u_t\|_2\nonumber\\
 &\le \frac{1}{4}\|\sqrt{\rho}u_t\|_2^2+
 C\|\sqrt{\rho}u\|_4^2\|\nabla u\|_2
     \bigl(\|\nabla^2u\|_2+\|\nabla u\|_2\bigr).
\end{align}
The Stokes estimate \eqref{2.8-2}, together with \eqref{3.1-1} and \eqref{3.2-GN}, yields
\begin{align}\label{3.2-4}
\|u\|_{H^2}+\|p\|_{H^1}
 &\le C\bigl(\|\sqrt{\rho}u_t\|_2+\|\sqrt{\rho}u\|_4\|\nabla u\|_4\bigr)\nonumber\\
 &\le C\|\sqrt{\rho}u_t\|_2+C\|\sqrt{\rho}u\|_4\|\nabla u\|_2^{\frac{1}{2}}
       \bigl(\|\nabla^2u\|_2+\|\nabla u\|_2\bigr)^{\frac{1}{2}}.
\end{align}
By Young's inequality, we can absorb $\frac12\|u\|_{H^2}$ into
the left-hand side and conclude that
\begin{align}\label{3.2-5}
\|u\|_{H^2}+\|p\|_{H^1}
 \le C\|\sqrt{\rho}u_t\|_2+C\bigl(\|\sqrt{\rho}u\|_4^2
                       +\|\sqrt{\rho}u\|_4\bigr)\|\nabla u\|_2 .
\end{align}
We insert the Stokes bound \eqref{3.2-5} into the energy inequality
\eqref{3.2-3} and use Young's inequality to absorb the term involving
$\|\sqrt\rho\,u_t\|_2$. For the fourth power of
$\|\sqrt\rho\,u\|_4$ we use Lemma~\ref{lem2.3} and the energy bound
\eqref{3.1-2}. For the second power it suffices to use
$\|\sqrt\rho\,u\|_4\le C\|\nabla u\|_2$ from \eqref{l2.5-1}.
Together these estimates yield
\begin{align}\label{3.2-6}
\mu\frac{d}{dt}\|\nabla u\|_2^2+\|\sqrt{\rho}u_t\|_2^2
 &\le C\bigl(\|\sqrt{\rho}u\|_4^4+\|\sqrt{\rho}u\|_4^2\bigr)\|\nabla u\|_2^2\nonumber\\
 &\le C\|\nabla u\|_2^4\log(2+\|\nabla u\|_2^2).
\end{align}
The logarithm on the right suggests estimating
$\log(2+\|\nabla u\|_2^2)$ directly. Dividing by
$\mu(2+\|\nabla u\|_2^2)$, we obtain
\begin{align}\label{3.2-7}
\frac{d}{dt}\log(2+\|\nabla u\|_2^2)
 \le C\|\nabla u\|_2^2\log(2+\|\nabla u\|_2^2).
\end{align}
The coefficient $\|\nabla u\|_2^2$ is integrable in time by
\eqref{3.1-2}, with a bound independent of $T$. Gr\"onwall's
inequality therefore yields
\begin{align}\label{3.2-8}
\log(2+\|\nabla u(t)\|_2^2)
 &\le \log(2+\|\nabla u_0\|_2^2)
       \exp\!\left(C\int_0^t\|\nabla u(s)\|_2^2\,ds\right),\nonumber\\
\sup_{0<t\le T}\|\nabla u(t)\|_2^2&\le C .
\end{align}
Thus \eqref{3.2-6} becomes
\begin{align}\label{3.2-9}
\mu\frac{d}{dt}\|\nabla u\|_2^2+\|\sqrt{\rho}u_t\|_2^2
 \le C\|\nabla u\|_2^4 .
\end{align}
Integration, \eqref{3.1-2} and \eqref{3.2-8} imply
\begin{align}\label{3.2-10}
\int_0^T\|\sqrt{\rho}u_t\|_2^2\,dt\le C .
\end{align}
Multiplying \eqref{3.2-9} by $t$ and integrating yields
\[
 \mu t\|\nabla u(t)\|_2^2+\int_0^t s\|\sqrt{\rho}u_t\|_2^2\,ds
 \le \mu\int_0^t\|\nabla u\|_2^2\,ds
     +C\int_0^t s\|\nabla u\|_2^4\,ds .
\]
Since $s\le C_\lambda e^{\lambda s}$, the weighted dissipation bound
\eqref{3.1-3} and the gradient bound \eqref{3.2-8} control the
right-hand side. This proves \eqref{3.2-1}. We now use
$\|\sqrt\rho\,u\|_4\le C\|\nabla u\|_2\le C$ in \eqref{3.2-5}
to obtain
\[
 \|u\|_{H^2}^2+\|p\|_{H^1}^2\le
 C\|\sqrt{\rho}u_t\|_2^2+C\|\nabla u\|_2^4 .
\]
Adding a small multiple $C_1>0$ of this bound to \eqref{3.2-9} yields
\begin{align}\label{3.2-11}
\mu\frac{d}{dt}\|\nabla u\|_2^2+\frac{1}{2}\|\sqrt{\rho}u_t\|_2^2
 +C_1\bigl(\|u\|_{H^2}^2+\|p\|_{H^1}^2\bigr)
 \le C\|\nabla u\|_2^4 .
\end{align}
Integration against $e^{\lambda t}$ proves \eqref{3.2-2}, since \eqref{3.1-3} and \eqref{3.2-8} give
\[
 \int_0^T e^{\lambda t}\bigl(\mu\lambda\|\nabla u\|_2^2+C\|\nabla u\|_2^4\bigr)\,dt
 \le C\int_0^T e^{\lambda t}\|\nabla u\|_2^2\,dt\le C.
\]
\end{proof}

\begin{lemma}[Time-weighted estimates]\label{lem3.3}
There is a constant $C$ depending only on
$\mu$, $\|\rho_0\|_\infty$ and $\|\nabla u_0\|_2$ on the fixed domain
$\mathcal D_1$ such that
\begin{equation}\label{3.3-1}
\sup_{0<t<T}t\|\sqrt{\rho}u_t\|_2^2
 +\int_0^T t\|\nabla u_t\|_2^2\,dt\le C,
\end{equation}
\begin{equation}\label{3.3-2}
\sup_{0<t<T}\zeta e^{\lambda t}\|\sqrt{\rho}u_t\|_2^2
 +\int_0^T\zeta e^{\lambda t}\|\nabla u_t\|_2^2\,dt\le C,
\end{equation}
and
\begin{equation}\label{3.3-02}
\sup_{0<t<T}\zeta e^{\lambda t}
 \bigl(\|\nabla u\|_{H^1}^2+\|p\|_{H^1}^2\bigr)\le C .
\end{equation}
\end{lemma}
\begin{proof}
The initial data need not control $\sqrt\rho\,u_t$ at $t=0$.
We derive an energy inequality for $u_t$ and introduce a factor of
$t$ before integrating from the initial time. Differentiating the
momentum equation in time, we obtain
\begin{align}\label{3.3-3}
\rho u_{tt}+\rho u\cdot\nabla u_t-\mu\Delta u_t+\nabla p_t
=-\rho_tu_t-\rho_tu\cdot\nabla u-\rho u_t\cdot\nabla u .
\end{align}
Testing with $u_t$ and using $\operatorname{div}u_t=0$ and the transport equation yields
\begin{align}\label{3.3-4}
\frac{1}{2}\frac{d}{dt}\|\sqrt\rho u_t\|_2^2+\mu\|\nabla u_t\|_2^2
={}&-\int_{\mathcal D_1}\rho_t|u_t|^2\,dx
    -\int_{\mathcal D_1}\rho_t(u\cdot\nabla u)\cdot u_t\,dx\nonumber\\
 &-\int_{\mathcal D_1}\rho(u_t\cdot\nabla u)\cdot u_t\,dx
 =\sum_{i=1}^3 I_i .
\end{align}
By \eqref{l2.5-1} applied to $u_t$ and by \eqref{3.1-1},
\[
 \|\sqrt\rho u_t\|_3\le\|\sqrt\rho u_t\|_2^{\frac{1}{2}}\|\sqrt\rho u_t\|_6^{\frac{1}{2}}
 \le C\|\sqrt\rho u_t\|_2^{\frac{1}{2}}\|\nabla u_t\|_2^{\frac{1}{2}}.
\]
To avoid differentiating the density in space, we replace $\rho_t$
by $-\operatorname{div}(\rho u)$ and integrate by parts. The derivatives
then fall on the velocity factors. Using \eqref{3.2-GN} and Young's
inequality, we find
\begin{align}
 |I_1|&=\left|\int_{\mathcal D_1}\rho u\cdot\nabla |u_t|^2\,dx\right|
 \le C\|u\|_6\|\nabla u_t\|_2\|\sqrt\rho u_t\|_3\nonumber\\
 &\le C\|\nabla u\|_2\|\nabla u_t\|_2^{\frac{3}{2}}\|\sqrt\rho u_t\|_2^{\frac{1}{2}}
 \le \frac{\mu}{6}\|\nabla u_t\|_2^2+C\|\sqrt\rho u_t\|_2^2\|\nabla u\|_2^4,\label{3.3-5}\\
 |I_2|&=\left|\int_{\mathcal D_1}\rho u\cdot\nabla\bigl((u\cdot\nabla u)\cdot u_t\bigr)\,dx\right|\nonumber\\
 &\le C\|u_t\|_6\|u\|_6\|\nabla u\|_3^2
     +C\|u_t\|_6\|u\|_6^2\|\nabla^2u\|_2
     +C\|\nabla u_t\|_2\|u\|_6^2\|\nabla u\|_6\nonumber\\
 &\le C\|\nabla u_t\|_2
       \bigl(\|\nabla u\|_2^2\|\nabla^2u\|_2+\|\nabla u\|_2^3\bigr)\nonumber\\
 &\le \frac{\mu}{6}\|\nabla u_t\|_2^2
      +C\|\nabla u\|_2^4\|\nabla^2u\|_2^2+C\|\nabla u\|_2^6,\label{3.3-6}\\
 |I_3|&\le C\|u_t\|_6\|\nabla u\|_2\|\sqrt\rho u_t\|_3\nonumber\\
 &\le C\|\nabla u\|_2\|\nabla u_t\|_2^{\frac{3}{2}}\|\sqrt\rho u_t\|_2^{\frac{1}{2}}
 \le\frac{\mu}{6}\|\nabla u_t\|_2^2+C\|\sqrt\rho u_t\|_2^2\|\nabla u\|_2^4.\label{3.3-7}
\end{align}
Summing these estimates in \eqref{3.3-4} gives
\begin{align}\label{3.3-8}
 \frac{d}{dt}\|\sqrt\rho u_t\|_2^2+\mu\|\nabla u_t\|_2^2
 &\le C\|\sqrt\rho u_t\|_2^2\|\nabla u\|_2^4\nonumber\\*
 &\quad+C\|\nabla u\|_2^4\|\nabla^2u\|_2^2+C\|\nabla u\|_2^6 .
\end{align}
Multiplying by $t$ and differentiating the weighted energy, we find
\begin{align}\label{3.3-.9}
 \frac{d}{dt}\bigl(t\|\sqrt\rho u_t\|_2^2\bigr)+\mu t\|\nabla u_t\|_2^2
 &\le C\|\nabla u\|_2^4\bigl(t\|\sqrt\rho u_t\|_2^2\bigr)+\|\sqrt\rho u_t\|_2^2\nonumber\\
 &\quad+Ct\|\nabla u\|_2^4\|\nabla^2u\|_2^2+Ct\|\nabla u\|_2^6 .
\end{align}
By \eqref{3.1-2}, \eqref{3.2-1} and \eqref{3.2-2}, the coefficient of the weighted energy and the remaining source terms are integrable uniformly in $T$, since $t\le C_\lambda e^{\lambda t}$.
The weighted energy vanishes at $t=0$. Gr\"onwall's inequality
and integration of \eqref{3.3-.9} give \eqref{3.3-1}.
To capture the decay for large times, we repeat the calculation
with the weight $\zeta e^{\lambda t}$. From \eqref{3.3-8} we obtain
\begin{align}\label{3.3-10}
 &\frac{d}{dt}\bigl(\zeta e^{\lambda t}\|\sqrt\rho u_t\|_2^2\bigr)
   +\mu\zeta e^{\lambda t}\|\nabla u_t\|_2^2\nonumber\\
 &\quad\le C\|\nabla u\|_2^4\bigl(\zeta e^{\lambda t}\|\sqrt\rho u_t\|_2^2\bigr)
   +(\zeta'+\lambda\zeta)e^{\lambda t}\|\sqrt\rho u_t\|_2^2\nonumber\\
 &\qquad+C\zeta e^{\lambda t}\|\nabla u\|_2^4
                 \bigl(\|\nabla^2u\|_2^2+\|\nabla u\|_2^2\bigr).
\end{align}
Since $0\le\zeta\le1$ and $\zeta'=\mathbf 1_{(0,1)}$ a.e., the same argument and \eqref{3.2-2} give
\begin{align}\label{3.3-14}
 &\sup_{0<t<T}\zeta e^{\lambda t}\|\sqrt\rho u_t\|_2^2
   +\int_0^T\zeta e^{\lambda t}\|\nabla u_t\|_2^2\,dt\nonumber\\
 &\quad\le C\exp\!\left(C\int_0^T\|\nabla u\|_2^4\,dt\right)
   \int_0^T e^{\lambda t}\bigl(\|\sqrt\rho u_t\|_2^2+\|u\|_{H^2}^2\bigr)\,dt\le C .
\end{align}
Finally, $\|\sqrt\rho u\|_4\le C\|\nabla u\|_2\le C$ by \eqref{l2.5-1} and \eqref{3.2-1}. Hence \eqref{3.2-5} gives
\[
 \|\nabla u\|_{H^1}^2+\|p\|_{H^1}^2
 \le C\bigl(\|\sqrt\rho u_t\|_2^2+\|\nabla u\|_2^2\bigr).
\]
Multiplication by $\zeta e^{\lambda t}$ and the bounds
\eqref{3.2-2} and \eqref{3.3-2} give \eqref{3.3-02}.
\end{proof}

\begin{lemma}[Higher-order spatial estimates]\label{lem3.4}
For $2\le r<\infty$, write
$X_r=\|u\|_{W^{2,r}}+\|p\|_{W^{1,r}}$.
With $C_r$ as in Theorem~\ref{Th1.2},
\begin{equation}\label{3.4-1}
 \int_0^T\!\left(\|\nabla u\|_\infty+X_r\right)dt
 +\int_0^T\zeta e^{\lambda t}X_r^2\,dt\le C_r .
\end{equation}
\end{lemma}
\begin{proof}
For almost every $t>0$, $u_t$ is helical with zero lateral trace,
as follows by time differentiation in the closed helical subspace.
By \eqref{l2.5-1} and \eqref{hel:grad},
\begin{align*}
 \|\rho u_t\|_r&\le C_r\|\nabla u_t\|_2,\\
 \|\rho u\cdot\nabla u\|_r
 &\le C\|u\|_{2r}\|\nabla u\|_{2r}
 \le C_r\|\nabla u\|_2\|\nabla u\|_{H^1}.
\end{align*}
Apply Lemma~\ref{lem2.8} to the momentum equation at each such time.
Uniqueness at exponent $2$ identifies the resulting pair with $(u,p)$.
Thus
\begin{equation}\label{3.4-2}
 X_r\le C_r\bigl(\|\nabla u_t\|_2
             +\|\nabla u\|_2\|\nabla u\|_{H^1}\bigr).
\end{equation}
By \eqref{3.2-2} and \eqref{3.3-2},
\begin{equation}\label{3.4-3}
 \int_0^T e^{\lambda t} X_2^2\,dt+
 \int_0^T\zeta e^{\lambda t}X_r^2\,dt\le C_r .
\end{equation}
To integrate $X_r$ near $t=0$, we need a time weight whose reciprocal
is locally integrable. We interpolate between the unweighted spatial
estimate at exponent $2$ and the weighted one at exponent $2r$.
Choosing $\theta=(r-2)/(r-1)<1$, we have
$1/r=(1-\theta)/2+\theta/(2r)$. Interpolation for each derivative yields
$X_r\le C_r X_2^{1-\theta}X_{2r}^\theta$.
H\"older's inequality and \eqref{3.4-3} at exponent $2r$ yield
\begin{align*}
 \int_0^T\zeta^\theta e^{\lambda t}X_r^2\,dt
 &\le C_r\left(\int_0^T e^{\lambda t}X_2^2\,dt\right)^{1-\theta}
 \left(\int_0^T\zeta e^{\lambda t}X_{2r}^2\,dt\right)^\theta
 \le C_r .
\end{align*}
The second factor is omitted for $r=2$. Consequently,
\begin{equation}\label{3.4-4}
 \int_0^T X_r\,dt\le C_r
 \left(\int_0^\infty\zeta^{-\theta}e^{-\lambda t}\,dt\right)^{1/2}
 \le C_r .
\end{equation}
Finally, we set $r=4$ and apply the embedding
$W^{1,4}\hookrightarrow L^\infty$ to $\nabla u$.
\end{proof}
\subsection{Global existence and uniqueness of strong solutions}\label{sec:global-proof}

\subsubsection{Proof of Theorem \ref{Th1.2}}\label{sec:main-proof}
\begin{proof}
We adapt the Galerkin construction of \cite{Li2017} to the periodic
cylinder. The key to continuation is a local existence time that
depends only on $\mathcal D_1$, $\mu$, the density bound
$\bar\rho=1+\|\rho_0\|_\infty$ and an upper bound for
$\|\nabla u_0\|_2$.

\medskip\noindent\textbf{Step 1. Construction of approximate solutions.}
To preserve the symmetry at every stage, we project onto complete
Stokes eigenspaces. Let $A$ be the Stokes operator associated with
the form $(\nabla v,\nabla w)$ on $H^1_{0,\sigma}$, and let $P_N$
denote the $L^2$ projection onto the sum of its first $N$ distinct
eigenspaces.
The unitary action $\mathcal T_\theta v=R_\theta^\top(v\circ S_\theta)$
preserves the solenoidal space, the lateral boundary condition and the
Stokes form. Hence it preserves each eigenspace and commutes with $P_N$.
The scalar action $f\mapsto f\circ S_\theta$ likewise preserves the
Neumann form.
For the axially periodic Neumann Laplacian $\Delta_{\rm Neu}$, set
\[
 \rho_{0,N}=\left(1-\frac{1}{N}\right)e^{\frac{\Delta_{\rm Neu}}{N}}\rho_0+
 \frac{\bar\rho}{N},\qquad u_{0,N}=P_Nu_0 .
\]
The heat semigroup preserves order and commutes with the helical action.
By its strong continuity in $L^2$, the uniform density bound and spectral
convergence in the form domain,
\begin{equation}\label{approx:data}
 \frac{\bar\rho}{N}\le\rho_{0,N}\le\bar\rho,\qquad
 (\rho_{0,N},u_{0,N})\to(\rho_0,u_0)
 \quad\text{in }L^q\times H^1_{0,\sigma},\quad 1\le q<\infty.
\end{equation}
For each fixed $N$, elliptic regularity ensures that the fields in
$\operatorname{ran}P_N$ are smooth. In particular, iterating
Lemma~\ref{lem2.8} on eigenfunctions yields $W^{2,6}$ regularity
and hence $C^1$ regularity.

Fix $N$ and $T>0$. For a continuous helical path
$v:[0,T]\to\operatorname{ran}P_N$, let $\rho_v$ be the density obtained
by transporting $\rho_{0,N}$ along the flow of $v$. Uniqueness of
trajectories implies that this flow commutes with $S_\theta$. Thus
$\rho_v$ is helical and retains the bounds in \eqref{approx:data}.
We define $w\in\operatorname{ran}P_N$ by
\[
 P_N[\rho_v(\partial_t w+v\cdot\nabla w)]+\mu Aw=0,\qquad w(0)=u_{0,N}.
\]
In an $L^2$-orthonormal basis the mass matrix dominates
$(\bar\rho/N)I$. The transformed field $\mathcal T_\theta w$ solves
the same linear system with the same initial data. Uniqueness for
the ODE implies $\mathcal T_\theta w=w$. Testing with $w$, we obtain
\[
 \|\sqrt{\rho_v}w(t)\|_2^2+2\mu\int_0^t\|\nabla w\|_2^2\,ds
 =\|\sqrt{\rho_{0,N}}u_{0,N}\|_2^2 .
\]
In particular,
\[
 \sup_{0\le t\le T}\|w(t)\|_2\le
 \sqrt{\frac{N}{\bar\rho}}\,\|\sqrt{\rho_{0,N}}u_{0,N}\|_2.
\]
The map $v\mapsto w$ therefore preserves the closed ball of this
radius in the space of continuous helical paths. Both the flow and
the solution of the ODE depend continuously on $v$. For fixed $N$
and $T$, the ODE bounds $\partial_t w$ uniformly on this ball.
Since the range of $P_N$ is finite-dimensional, the Arzel\`a--Ascoli
theorem implies compactness of the map. At a fixed point supplied
by Schauder's theorem, we have
\begin{equation}\label{4-galerkin}
 \partial_t\rho_N+u_N\cdot\nabla\rho_N=0,\qquad
 \mu Au_N=-P_N[\rho_N(\partial_tu_N+u_N\cdot\nabla u_N)] .
\end{equation}
We verify that the projected equation can be differentiated in
time. At the fixed point the ODE first yields
$u_N\in C^1([0,T];\operatorname{ran}P_N)$. Since $\rho_{0,N}$ is
smooth and $u_N$ is spatially $C^1$, the flow formula shows that
$\partial_t\rho_N=-u_N\cdot\nabla\rho_N$ is continuous.
The mass and convection matrices are therefore $C^1$ in time.
The mass matrix remains invertible, so the ODE implies
$u_N\in C^2([0,T];\operatorname{ran}P_N)$.
We take $T\ge1$ so the common initial interval below lies in $[0,T]$.
By \eqref{2.8-2}, $L^2$ contractivity of $P_N$, and the helical
estimates \eqref{l2.5-1} and \eqref{3.2-GN} applied to $u_N$,
\begin{align*}
 \|u_N\|_{H^2}&\le C\|Au_N\|_2
 \le C\bigl(\|\sqrt{\rho_N}\,\partial_tu_N\|_2+\|u_N\cdot\nabla u_N\|_2\bigr),\\
 \|u_N\cdot\nabla u_N\|_2
 &\le \|u_N\|_6\|\nabla u_N\|_3
 \le C\|\nabla u_N\|_2^{\frac{3}{2}}\|u_N\|_{H^2}^{\frac{1}{2}} .
\end{align*}
Young's inequality bounds $\|u_N\|_{H^2}$ by
$C(\|\sqrt{\rho_N}\,\partial_tu_N\|_2+\|\nabla u_N\|_2^3)$.
Testing \eqref{4-galerkin} with $\partial_tu_N$ and absorbing the convection term gives
\[
 \frac{d}{dt}\|\nabla u_N\|_2^2+
 c\bigl(\|\sqrt{\rho_N}\,\partial_tu_N\|_2^2+\|u_N\|_{H^2}^2\bigr)
 \le C_0\|\nabla u_N\|_2^6,
\]
where $c>0$ and $C_0\ge1$ depend only on $\mathcal D_1,\mu,\bar\rho$. Since
$\|\nabla P_Nu_0\|_2\le\|\nabla u_0\|_2$, integration gives
\[
 \frac{1}{(1+\|\nabla u_N(t)\|_2^2)^2}\ge
 \frac{1}{(1+\|\nabla u_0\|_2^2)^2}-2C_0t.
\]
Hence
\begin{equation}\label{local-lifespan}
 \begin{aligned}
 T_0&=\min\left\{1,\frac{1}{4C_0(1+\|\nabla u_0\|_2^2)^2}\right\},\\
 \sup_{0\le t\le T_0}\bigl(1+\|\nabla u_N(t)\|_2^2\bigr)
 &\le\sqrt{2}\,(1+\|\nabla u_0\|_2^2).
 \end{aligned}
\end{equation}
In particular, a common upper bound for $\|\nabla u_0\|_2$ determines
a common existence time $T_0$. Integration over this interval controls
$\int_0^{T_0}(\|\sqrt{\rho_N}\,\partial_tu_N\|_2^2+\|u_N\|_{H^2}^2)\,dt$.
We differentiate \eqref{4-galerkin} and test with $\partial_tu_N$ to recover
\eqref{3.3-4}--\eqref{3.3-8} for the approximate fields. For each
fixed $N$ the weighted initial term vanishes at $t=0$. The preceding
local bounds control the integrals of the coefficient and source terms
in \eqref{3.3-.9} on $(0,T_0)$. Gr\"onwall's inequality and the projected
Stokes estimate give
\begin{equation}\label{4-galerkin-uniform}
\begin{aligned}
 &\sup_{0<t\le T_0}\bigl[\|\nabla u_N\|_2^2+
 t\bigl(\|\sqrt{\rho_N}\,\partial_tu_N\|_2^2+\|u_N\|_{H^2}^2\bigr)\bigr]\\
 &\quad+\int_0^{T_0}\bigl(\|\sqrt{\rho_N}\,\partial_tu_N\|_2^2+
 \|u_N\|_{H^2}^2+t\|\nabla\partial_tu_N\|_2^2\bigr)\,dt\le C ,
\end{aligned}
\end{equation}
uniformly in $N$ and the lower density bound.

\par\medskip\noindent\textbf{Step 2. Passage to the limit.}
We claim that, along a single diagonal subsequence and for every
$0<\tau<T_0$,
\begin{align}\label{4.-107}
 u_N&\to u\quad\text{in }C([\tau,T_0];H^1)\cap L^2(0,T_0;H^1),\nonumber\\
 \rho_N&\to\rho\quad\text{in }C([0,T_0];L^r),\qquad 1\le r<\infty .
\end{align}
\emph{Compactness of the velocity.}
On $[\tau,T_0]$, estimate \eqref{4-galerkin-uniform} bounds $u_N$ in
$L^\infty_tH^2$ and $\partial_tu_N$ in $L^2_tH^1$. The latter bound
ensures equicontinuity in $H^1$. The compact embedding
$H^2\hookrightarrow H^1$ and the Arzel\`a--Ascoli theorem thus yield
convergence in $C([\tau,T_0];H^1)$ along a subsequence.
The uniform $L^\infty_tH^1$ bound implies
$\|u_N-u\|_{L^2(0,\tau;H^1)}\le C\sqrt{\tau}$, which extends the
$L^2_tH^1$ convergence to the full time interval.

\emph{Strong convergence of the density.}
We use the transport equation to recover strong convergence without
a uniform bound on $\nabla\rho_N$. We extend $u_N$ and $\rho_N$ by
zero in the horizontal variables to a larger periodic box containing
the cylinder. The zero lateral trace of $u_N$ preserves the $H^1$
bound, incompressibility and the distributional transport equation.
The bounds on $\partial_t\rho_N$ in $L^\infty_t H^{-1}$ and on
$\rho_N$ in $L^\infty_{t,x}$ imply equicontinuity against smooth
test functions. By density we obtain, along a subsequence, convergence
in $C([0,T_0];L^2_{\rm weak})$. The strong convergence of $u_N$
allows us to pass to the limit in the transport equation. The limit
$\rho$ has trace $\rho_0$ and satisfies $0\le\rho\le\bar\rho$.

To upgrade this weak convergence, we prove conservation of the
$L^2$ norm of the limit. Let $J_\varepsilon$ denote convolution
with a smooth spatial approximate identity $j_\varepsilon$.
For the extended fields,
\[
 (\partial_t+u\cdot\nabla)J_\varepsilon\rho
 =\int\nabla j_\varepsilon(z)\cdot
       (u(x)-u(x-z))\rho(x-z)\,dz=:R_\varepsilon .
\]
In this integral we may replace $\rho(x-z)$ by $\rho(x-z)-\rho(x)$
because $\operatorname{div}u=0$. Thus
\[
 \|R_\varepsilon(t)\|_1
 \le C\|\nabla u(t)\|_2
   \sup_{|z|\le\varepsilon}\|\rho(t,\cdot-z)-\rho(t)\|_2,
\]
using a kernel supported in the ball of radius $\varepsilon$.
Continuity of translations in $L^2$ and dominated convergence imply
$R_\varepsilon\to0$ in $L^1_{t,x}$. We test the mollified transport
equation with the uniformly bounded function $J_\varepsilon\rho$,
integrate from $0$ to $t$ and let $\varepsilon\downarrow0$. This
proves $\|\rho(t)\|_2=\|\rho_0\|_2$ for every $t$.

Weak continuity and conservation of the norm imply strong continuity
of $\rho$ in $L^2$. Its range is therefore compact in $L^2$.
Approximating that range by a finite net, we obtain
$\sup_t|(\rho_N(t)-\rho(t),\rho(t))_{L^2(\mathcal D_1)}|\to0$.
Conservation of $\|\rho_N(t)\|_2$ and \eqref{approx:data} now imply
uniform strong convergence in $L^2$. The uniform $L^\infty$ bound
and the finite volume of the cylinder extend this convergence to all
the exponents in \eqref{4.-107}. For each fixed $\theta$, the scalar
and vector actions are continuous on $L^2$, so $\rho$ and $u$ are
helical. After passing to a further subsequence, we also have
$\rho_N\to\rho$ almost everywhere.

On $[\tau,T_0]$, $\partial_tu_N\rightharpoonup u_t$ in $L^2_tH^1$.
The density bound and almost everywhere convergence imply that
$\sqrt{\rho_N}\,\partial_tu_N\rightharpoonup\sqrt\rho\,u_t$ in
$L^2_tL^2$. We apply weak lower semicontinuity on $[\tau,T_0]$ and
then let $\tau\downarrow0$ to recover the integral estimates in
\eqref{4-galerkin-uniform}. Weak-star compactness of the weighted
quantities in $L^\infty_tL^2$ (in $L^\infty_tH^2$ for $\sqrt t\,u_N$)
yields the pointwise bounds for almost every $t$.

\emph{Passage to the limit in the momentum equation.}
To retain the initial momentum in the limit, we first write the
equation in conservative form. By transport and incompressibility,
\[
 \rho_N(\partial_tu_N+u_N\cdot\nabla u_N)
 =\partial_t(\rho_Nu_N)+\operatorname{div}(\rho_Nu_N\otimes u_N).
\]
Using this identity, we test \eqref{4-galerkin} with Stokes
eigenfunctions and integrate in time. By \eqref{4.-107}, the momenta
and fluxes converge in distributions. Moreover,
$\rho_{0,N}u_{0,N}\to\rho_0u_0$ in $L^2$ by \eqref{approx:data}
with $q=3$ and the embedding $H^1\hookrightarrow L^6$.
Since finite spectral sums are dense in $V=H^1_{0,\sigma}$, we
obtain for every $b\in V$
\begin{equation}\label{mom:trace}
\begin{aligned}
 \int_{\mathcal D_1}(\rho u)(t)\cdot b\,dx
 &=\int_{\mathcal D_1}\rho_0u_0\cdot b\,dx+\int_0^t\!\int_{\mathcal D_1}
    (\rho u\otimes u-\mu\nabla u):\nabla b\,dx\,ds .
\end{aligned}
\end{equation}
This holds at each $t>0$ by \eqref{4.-107}. On $[\tau,T_0]$ we also
have $\rho_N\partial_tu_N\rightharpoonup\rho u_t$ in $L^2_tL^2$.
Passing to the limit against fixed eigenfunctions and using density,
we recover the momentum equation in \eqref{1-1} on solenoidal tests.

\emph{Pressure recovery and higher-order estimates.}
The force $-\rho(u_t+u\cdot\nabla u)$ belongs to $L^2_tL^2$ on
$(0,T_0)$ because
\[
 \|\rho(u_t+u\cdot\nabla u)\|_2
 \le C\bigl(\|\sqrt\rho\,u_t\|_2
          +\|\nabla u\|_2\|u\|_{H^2}\bigr).
\]
Lemma~\ref{lem2.8} and uniqueness of the variational velocity yield
the normalized pressure $p\in L^2_tH^1$. To check its symmetry, note
that $F_0=-\rho(u_t+u\cdot\nabla u)$ satisfies
$\mathcal T_\theta F_0=F_0$.
The pair $(\mathcal T_\theta u,p\circ S_\theta)$ therefore solves the
same Stokes system with the same pressure normalization, so
$p\circ S_\theta=p$. With this pressure the momentum equation in \eqref{1-1}
holds almost everywhere on $(0,T_0)\times\mathcal D_1$.

Now \eqref{3.4-2} applies to the limiting Stokes system for every
finite $r\ge2$. The bounds inherited from \eqref{4-galerkin-uniform} give
\[
 \int_0^{T_0}\!\bigl(X_2^2+tX_r^2\bigr)\,dt
 \le C_r\int_0^{T_0}\!\bigl(X_2^2+t\|\nabla u_t\|_2^2
              +t\|\nabla u\|_2^2\|u\|_{H^2}^2\bigr)\,dt<\infty .
\]
Interpolation as in \eqref{3.4-4}, with $t$ in place of $\zeta$ and
without the exponential weight, yields $X_r\in L^1(0,T_0)$ and hence
$\nabla u\in L^1_tL^\infty$. In particular, the density is transported
by the volume-preserving flow of $u$, as follows by testing with
functions constant along characteristics. This also proves the exact
upper bound for the density. We have used only $L^2$ contractivity
of the Galerkin projections.

\emph{Strong initial momentum trace.}
The identity \eqref{mom:trace} identifies the trace on solenoidal tests.
We now prove strong convergence of the full momentum. For any sequence
$t_j\downarrow0$, the uniform $H^1$ bound and positive-time $H^1$
continuity give a subsequence such that $u(t_j)\rightharpoonup v$ in
$V$ and $u(t_j)\to v$ in $L^2$. Since $\rho(t_j)\to\rho_0$ in $L^3$,
\[
 \|\rho(t_j)u(t_j)-\rho_0v\|_2
 \le \bar\rho\|u(t_j)-v\|_2
 +\|\rho(t_j)-\rho_0\|_3\|v\|_6\longrightarrow0 .
\]
We take $b=v-u_0$ in \eqref{mom:trace} and pass to the limit to
obtain $\int\rho_0|v-u_0|^2\,dx=0$. Thus every such subsequence has
the same momentum limit $\rho_0u_0$. Replacing $\rho(t_j)$ by
$\sqrt{\rho(t_j)}$ in the convergence argument, we also find that
$\sqrt{\rho(t)}u(t)\to\sqrt{\rho_0}u_0$ in $L^2$.
Together with continuity at positive times this proves
\begin{equation}\label{4.110}
 \rho u\in C([0,T_0];L^2),\qquad (\rho u)(0)=\rho_0u_0 .
\end{equation}
This is the momentum trace required in \eqref{1-2}.

\emph{Positive-time continuity.}
We first prove continuity of $\sqrt\rho\,u_t$ by mollifying in time.
The main point is to control the error from interchanging time
convolution and multiplication by the density.
Fix $I=[\tau,T]\subset(0,T_0)$ and take time convolutions on a
slightly larger compact subinterval of $(0,T_0)$. Put $w=u_t$ and $F=u\cdot\nabla u$.
We have $u\in L^\infty_t H^2$,
$w\in L^2_t V$ and
\[
 \|F\|_{H^1}\le C\|u\|_{H^2}^2,\qquad
 \|F_t\|_2\le C\|u\|_{H^2}\|w\|_{H^1}.
\]
These bounds follow from $H^2\hookrightarrow L^\infty$, the spatial
$L^4$ bound on $\nabla u$ and the identity
$F_t=w\cdot\nabla u+u\cdot\nabla w$.
For $a\in H^1$ and $b\in V$, set
$\langle M(t)a,b\rangle=\int_{\mathcal D_1}\rho(t)a\cdot b\,dx$.
For fixed $a,b$, the transport equation gives, in distributions in time,
\begin{equation}\label{rho:form}
 \begin{aligned}
 \frac{d}{dt}\langle M(t)a,b\rangle
 &=\langle\rho_t,a\cdot b\rangle
 =\int_{\mathcal D_1}\rho u\cdot\nabla(a\cdot b)\,dx
 =:\langle M'(t)a,b\rangle,\\
 |\langle M'(t)a,b\rangle|
 &\le C\|(\rho u)(t)\|_\infty\|a\|_{H^1}\|b\|_{H^1}.
 \end{aligned}
\end{equation}
Indeed, $a\cdot b\in W^{1,1}_0$ and $\rho u$ is bounded on
$I\times\mathcal D_1$, so the identity follows by density.
For fixed $a,b$ the pairing is continuous by the $L^2$ continuity
of $\rho$ and $a\cdot b\in L^2$. Hence for all $s,t\in I$,
\[
 \langle(M(t)-M(s))a,b\rangle
 =\int_s^t\langle M'(\xi)a,b\rangle\,d\xi .
\]
This identity makes $M$ Lipschitz with values in
$\mathcal L(H^1,V^*)$. Throughout the argument $M'$ denotes the
bilinear form in \eqref{rho:form}. No derivative in the operator
norm is needed. Working on $H^1\times V$ allows us to define
$\rho_t F=M'F$ on tests in $V$ even though $F$ need not be
solenoidal. We smooth $F$ in time in $L^2_tH^1\cap H^1_tL^2$
and use \eqref{rho:form} to pass to the limit in the product rule.
Thus $(MF)_t=M'F+\rho F_t$ on tests in $V$. Differentiating the
momentum equation on these tests, we obtain
\[
 (Mw)_t=\mu\Delta w-\rho F_t-M'F\in L^2(I;V^*) .
\]

For a time mollifier $\eta_\varepsilon$ set
$w_\varepsilon=\eta_\varepsilon*w$. In $V^*$ we have
\begin{align*}
 (M w_\varepsilon)_t-[(Mw)_t]_\varepsilon
 &=M' w_\varepsilon
 +\int\eta_\varepsilon'(s)[M(t)-M(t-s)]w(t-s)\,ds .
\end{align*}
Since $\int |s\eta_\varepsilon'(s)|\,ds$ is independent of
$\varepsilon$, the Lipschitz estimate and Young's convolution
inequality bound $(M w_\varepsilon)_t$ uniformly in $L^2_tV^*$.
For $v=w_\varepsilon-w_\delta\to0$ in $L^2_t V$,
\[
 \frac{d}{dt}\int_{\mathcal D_1}\rho|v|^2\,dx
 =2\langle(Mv)_t,v\rangle-\langle M'v,v\rangle
 \longrightarrow0\quad\text{in }L^1_t .
\]
The integral itself tends to zero in $L^1_t$. The embedding
$W^{1,1}_t\hookrightarrow C_t$ therefore ensures uniform convergence.
Since $\rho\in C_tL^2\cap L^\infty_{t,x}$, approximation by bounded
functions shows that multiplication by $\sqrt{\rho(t)}$ is strongly
continuous on $L^2$. Hence $\sqrt\rho\,w_\varepsilon$ is Cauchy in
$C_tL^2$, and both $\sqrt\rho\,u_t$ and $\rho u_t$ belong to $C_tL^2$.
Interpolating between $C_tH^1$ and $L^\infty_tH^2$, we obtain
$u\in C_tH^{7/4}\hookrightarrow C_tL^\infty$. Consequently
$F_0=-\rho(w+F)\in C(I;L^2)$. Let $E\subset I$ be a set of full
measure on which the normalized Stokes system holds. For $s,t\in E$
we apply \eqref{2.8-2} with $q=2$ to the difference of the two
Stokes systems and obtain
\[
 \|u(t)-u(s)\|_{H^2}+\|p(t)-p(s)\|_{H^1}
 \le C\|F_0(t)-F_0(s)\|_2.
\]
Since $F_0$ is uniformly continuous on $I$, the pair $(u,p)$ extends
continuously from $E$ to $I$. Its velocity agrees with the existing
$H^1$-continuous representative. We have thus proved that
\begin{equation}\label{4-3}
 (u,p)\in C([\tau,T];H^2\times H^1),\qquad 0<\tau<T<T_0 .
\end{equation}
Applying \eqref{hel:grad} to $u(t)-u(s)$, we further obtain
$\nabla u\in C([\tau,T];L^r)$ for every $2\le r<\infty$.
Thus we have a local helical strong solution on $[0,T_0]$ in the sense
of Definition~\ref{def:strong}\textup{(i)}. The lifespan in \eqref{local-lifespan} depends only on
$\mathcal D_1,\mu,\bar\rho$ and an upper bound for $\|\nabla u_0\|_2$.

\par\medskip\noindent\textbf{Step 3. Uniqueness.}
Let $(\rho,u,p)$ and $(\tilde\rho,\tilde u,\tilde p)$ be two strong
solutions on a common interval $[0,T]$ with the same initial density
and momentum. We use only the regularity in Definition~\ref{def:strong}\textup{(i)}. On intervals away from zero,
both velocities belong to $H^1_t V\cap L^\infty_t H^2$, and
\eqref{rho:form} applies to each solution.

For use in the backward transport equation, first note that
$u\in L^1(0,T;W^{2,4})$ even without symmetry. Indeed, by
Lemma~\ref{lem2.8}, $H^1\hookrightarrow L^6$ and $H^2\hookrightarrow L^\infty$,
\[
 \|u\|_{W^{2,6}}\le C\bigl(\|\nabla u_t\|_2+\|u\|_{H^2}^2\bigr).
\]
Since $t\|u\|_{H^2}^4\le
\|\sqrt t\,u\|_{L^\infty_tH^2}^2\|u\|_{H^2}^2$ a.e.,
$\sqrt t\,u\in L^2_tW^{2,6}$. Interpolation gives
\[
 \|u\|_{W^{2,4}}\le C t^{-3/8}\|u\|_{H^2}^{1/4}
                   \bigl(\sqrt t\,\|u\|_{W^{2,6}}\bigr)^{3/4}.
\]
The right-hand side is integrable by H\"older's inequality with
exponents $2,8,8/3$.

Set $\varrho=\rho-\tilde\rho$ and $U=u-\tilde u$. Denote the material
derivative of the second velocity by
$A_2=\tilde u_t+\tilde u\cdot\nabla\tilde u$. We write the transport
equations in divergence form and subtract the two systems to obtain
\begin{equation}\label{4.94}
\begin{aligned}
 &\varrho_t+\operatorname{div}(u\varrho)
       =-\operatorname{div}(\tilde\rho U),\qquad \operatorname{div}U=0,\\
 &\rho(U_t+u\cdot\nabla U)-\mu\Delta U+\nabla(p-\tilde p)
 =-\rho U\cdot\nabla\tilde u-\varrho A_2 .
\end{aligned}
\end{equation}
To measure $\varrho$ in $W^{-1,3}$, fix $0<t\le T$ and a smooth
periodic scalar $\phi$ supported away from the lateral wall.
Solve $\psi_s+u\cdot\nabla\psi=0$ backwards with $\psi(t)=\phi$.
The flow of $u\in L^1_t W^{2,4}$ fixes the wall and preserves volume.
Differentiating the flow gives, for $0\le s\le t$,
\[
 \|\nabla\psi(s)\|_{3/2}
 \le \exp\!\left(\int_s^t\|\nabla u(\ell)\|_\infty\,d\ell\right)
       \|\nabla\phi\|_{3/2} .
\]
The test is admissible by smooth approximation since it is spatially
$C^1$, stays supported away from the wall and has time derivative in
$L^1_s C_x$. Using $\varrho(0)=0$ we obtain
\[
 \int_{\mathcal D_1}\varrho(t)\phi\,dx
 =\int_0^t\!\int_{\mathcal D_1}\tilde\rho\,U\cdot\nabla\psi\,dx\,ds .
\]
By duality, density of the tests and $\|U\|_3\le C\|\nabla U\|_2$,
\begin{equation}\label{4.99}
 \|\varrho(t)\|_{W^{-1,3}}\le C f(t),\qquad
 f(t):=\int_0^t\|\nabla U(s)\|_2\,ds .
\end{equation}
The constant may depend on the density bound and $\|\nabla u\|_{L^1_tL^\infty}$.
In particular $f$ is absolutely continuous and
$f(t)^2\le t\int_0^t\|\nabla U\|_2^2\,ds$.

On intervals away from zero test the second equation in \eqref{4.94}
by $U$. The transport equation yields
\[
 \frac12\frac{d}{dt}\int\rho|U|^2\,dx
 =\int\rho(U_t+u\cdot\nabla U)\cdot U\,dx .
\]
This identity follows from \eqref{rho:form} by approximating $U$ in
$H^1_t V$ on such intervals. Since $U$ has zero trace,
$A_2\cdot U\in W^{1,3/2}_0$ by the product rule and $H^1\hookrightarrow L^6$.
In particular,
\begin{align*}
 \left|\int\varrho A_2\cdot U\,dx\right|
 &\le C f(t)\|A_2\cdot U\|_{W^{1,3/2}}\\
 &\le C f(t)\|A_2\|_{H^1}\|\nabla U\|_2,\\
 \|A_2\|_{H^1}
 &\le C\bigl(\|\nabla\tilde u_t\|_2+\|\tilde u\|_{H^2}^2\bigr).
\end{align*}
For the last estimate use
$\|\nabla\tilde u\|_4^2+\|\tilde u\|_\infty
\|\nabla^2\tilde u\|_2\le C\|\tilde u\|_{H^2}^2$.
Setting $g=\|\sqrt\rho\,U\|_2^2$, we bound the remaining integral by
$\|\nabla\tilde u\|_\infty g$. Young's inequality then yields
\begin{equation}\label{4.101}
 g'+\mu\|\nabla U\|_2^2\le\alpha g+\beta f^2,\quad
 \alpha=2\|\nabla\tilde u\|_\infty,\quad
 \beta=C\|A_2\|_{H^1}^2 .
\end{equation}
Here $\alpha,t\beta\in L^1(0,T)$ by Definition~\ref{def:strong}\textup{(i)} and
\[
 \int_0^{T}t\|\tilde u\|_{H^2}^4\,dt
 \le\bigl(\operatorname*{ess\,sup}_{0<s<T}s\|\tilde u(s)\|_{H^2}^2\bigr)
       \int_0^{T}\|\tilde u\|_{H^2}^2\,dt .
\]
The density and momentum traces imply
\[
 \|\rho U\|_2\le
 \|\rho u-\tilde\rho\tilde u\|_2
 +\|\varrho\|_3\|\tilde u\|_6\longrightarrow0
 \quad(t\downarrow0).
\]
Hence $g(t)\le\|\rho U\|_2\|U\|_2\to0$.
Since $\beta f^2$ is integrable by \eqref{4.99}, the absolute bounds
on the two integrals in the tested equation give $g'\in L^1(0,T)$.
Thus $g$ extends absolutely continuously with $g(0)=0$.
Applying Lemma~\ref{lem2.10} with $G=\mu\|\nabla U\|_2^2$ and
$A=\mu^{-1/2}$, we obtain $f=g=0$ and $\nabla U=0$. The lateral
boundary condition forces $U=0$, and \eqref{4.99} implies
$\varrho=0$. The pressure normalization then fixes $p=\tilde p$.
This proves uniqueness on every common interval of existence without
any symmetry assumption on the competing solution.

\medskip\noindent\textbf{Step 4. Global extension and exponential decay.}
Steps~1--3 give a unique local helical strong solution. Let
\begin{equation}\label{4-1}
 T^*=\sup\{T>0:\text{the local strong solution extends to }[0,T]\}.
\end{equation}
Uniqueness makes these extensions consistent on overlaps. We prove that
$T^*=\infty$.

Fix $0<T<T^*$ and construct the helical approximations of Step~1 on
$[0,T]$ from the initial approximations in \eqref{approx:data}. By \eqref{4-galerkin}
and the $L^2$ contractivity of $P_N$,
\[
 \mu\|Au_N\|_2\le\sqrt{\bar\rho}\bigl(
 \|\sqrt{\rho_N}\,\partial_tu_N\|_2
 +\|\sqrt{\rho_N}\,u_N\|_4\|\nabla u_N\|_4\bigr).
\]
This inequality and $\|u_N\|_{H^2}\le C\|Au_N\|_2$ give the
velocity part of \eqref{3.2-4}. The tests $u_N$ and $\partial_tu_N$
belong to $\operatorname{ran}P_N$, and the projection commutes with
time differentiation. Thus the energy identities and the logarithmic
estimate in Lemmas~\ref{lem3.1} and \ref{lem3.2} apply to the
approximate fields. In particular, \eqref{3.2-7}--\eqref{3.2-8} give
a bound on $\|\nabla u_N\|_2$ independent of $N$ and $T$.
Using the two weights in Lemma~\ref{lem3.3} and
$\lambda=\mu/(C_p\bar\rho)$, we obtain
\begin{equation}\label{global:galerkin}
\begin{aligned}
 &\sup_{0<t\le T}e^{\lambda t}\bigl[
    \|\nabla u_N\|_2^2+
    \zeta\bigl(\|\sqrt{\rho_N}\,\partial_tu_N\|_2^2
                  +\|u_N\|_{H^2}^2\bigr)\bigr]\\
 &\quad+\int_0^T e^{\lambda t}\bigl(
   \|\sqrt{\rho_N}\,\partial_tu_N\|_2^2
   +\|u_N\|_{H^2}^2+\zeta\|\nabla\partial_tu_N\|_2^2\bigr)\,dt
 \le C .
\end{aligned}
\end{equation}
The constant is independent of $T$, $N$ and the lower bound on $\rho_N$.
The same argument gives \eqref{3.3-1} with weight $t$.
In particular, $t\le C_\lambda\zeta(t)e^{\lambda t}$ for all $t>0$.

These estimates give \eqref{4-galerkin-uniform} on $[0,T]$ with $T$
in place of $T_0$. Step~2 therefore yields a helical strong solution
on this interval with the prescribed initial density and momentum.
Step~3 identifies this limit with the given solution on $[0,T]$.
The convergence in \eqref{approx:data} implies convergence of the initial
kinetic energies, since $\sqrt{\rho_{0,N}}\to\sqrt{\rho_0}$ in $L^3$
and $u_{0,N}\to u_0$ in $L^6$. As in Step~2, weak lower semicontinuity
on $[\tau,T]$ followed by $\tau\downarrow0$ passes the velocity bounds
of Lemmas~\ref{lem3.1}--\ref{lem3.3} to the limit. For the limiting Stokes system, \eqref{3.2-5} and
$\|\sqrt\rho u\|_4\le C\|\nabla u\|_2\le C$ yield
\[
 \|p\|_{H^1}^2\le C\bigl(\|\sqrt\rho\,u_t\|_2^2
                         +\|\nabla u\|_2^2\bigr).
\]
This supplies the pressure terms in \eqref{3.2-2} and \eqref{3.3-02}. The continuity
proved in Step~2 extends the pointwise estimates for $\sqrt\rho\,u_t$
and $(u,p)$ to every interior positive time. Lemma~\ref{lem3.4} now
gives \eqref{3.4-1} on $[0,T]$ with a constant independent of $T$.

Since $T<T^*$ was arbitrary, the solution is helical throughout
$[0,T^*)$ and satisfies
\begin{equation}\label{4-4}
 \sup_{0<t<T^*}\|\rho(t)\|_\infty\le\|\rho_0\|_\infty,
 \qquad M:=\sup_{0<t<T^*}\|\nabla u(t)\|_2^2<\infty .
\end{equation}
Suppose $T^*<\infty$. At any $s\in(0,T^*)$, the helical data
$(\rho(s),u(s))$ satisfy \eqref{1-10}. By \eqref{4-4} we may use
the same $\bar\rho$ and $C_0$ in Step~1 for every $s$. Hence
Steps~1 and~2, with time measured from $s$, give a strong solution
on $[s,s+\delta]$ with
\[
 \delta=\min\left\{1,\frac{1}{4C_0(1+M)^2}\right\}>0 .
\]
Choose $s$ with $T^*-s<\delta$. The original and restarted solutions
have the same density and momentum at $s$. Applying Step~3 with time
origin $s$ shows that they agree on $[s,T^*)$. To retain the original
time weights, join the two solutions at any $s'\in(s,T^*)$. On
$[s',s+\delta]$ the weight $t-s$ is bounded below by $s'-s>0$,
so the restarted solution satisfies \eqref{1-7.1} there with the
original time variable. The overlap gives a strong solution up to
$s+\delta>T^*$, a contradiction. Thus $T^*=\infty$.

For every $0<\tau<T<\infty$, the argument of Step~2 on a larger
interval gives $(u,p)\in C([\tau,T];H^2\times H^1)$ and continuity
of $\nabla u$ in every finite $L^r$, $r\ge2$.
Since $\rho_t=-\operatorname{div}(\rho u)$,
\[
 \|\rho_t\|_{W^{-1,q}}\le \|\rho u\|_q
 \le C_q\|\rho_0\|_\infty\|\nabla u\|_2,
 \qquad 1<q<\infty .
\]
The local traces and Lemmas~\ref{lem3.1}--\ref{lem3.4} now imply
\eqref{1-11} by letting $T\to\infty$ and using the lateral Poincar\'e
inequality. For $t\ge1$, \eqref{3.1-3} and \eqref{3.3-02} with
$\zeta(t)=1$ yield \eqref{1-12} and \eqref{decay:H1}, respectively.
Applying \eqref{hel:general} to the normalized helical pressure
and \eqref{hel:grad} to the velocity in \eqref{decay:H1} gives \eqref{decay:Lr}.
Uniqueness on every finite interval follows from Step~3.
\end{proof}

\subsubsection{Proof of Corollary \ref{cor:density}}\label{sec:cor-proof}
\begin{proof}
By \eqref{1-11} with $r=4$ and Morrey's inequality,
\[
 u\in L^1(0,\infty;W^{2,4})\hookrightarrow
 L^1(0,\infty;C^{1,1/4}(\overline{\mathcal D_1})).
\]
Let $X(t,y)$ solve $\partial_tX=u(t,X)$, $X(0,y)=y$.
The flow preserves the wall and volume, since $u$ vanishes on the wall
and $\operatorname{div}u=0$. The variational equation gives
\[
 \|D X(t)\|_\infty,\ \|D X(t)^{-1}\|_\infty
 \le \exp\!\left(\int_0^\infty\|\nabla u\|_\infty\,dt\right)
 =:K<\infty .
\]
By transport along this flow, $\rho(t)=\rho_0\circ X(t)^{-1}$.
For smooth $h$, $h\circ X(t)^{-1}$ is continuous in time in $W^{1,p}$
and its gradient has $L^p$ norm at most $K\|\nabla h\|_p$.
Approximation of $\rho_0$ in $W^{1,p}$ and volume preservation give
the same assertions for $\rho$, including $p=1$.

For $2\le s<\infty$, put $a=2s/(s-1)>2$.
By \eqref{l2.5-1}, interpolation and \eqref{hel:grad},
\[
 \|u\|_\infty\le C_s\|\nabla_hu\|_a
 \le C_s\|\nabla u\|_2^{1-2/s}\|\nabla u\|_4^{2/s}
 \le C_s\|\nabla u\|_2^{1-2/s}\|\nabla u\|_{H^1}^{2/s}.
\]
For $s=2$ we omit the factor with exponent zero. Raising both sides
to the power $s$, integrating in time and using \eqref{3.2-2}, we
obtain $\|u\|_{L^s(0,\infty;L^\infty)}\le C_s$.
The identity $\rho_t=-u\cdot\nabla\rho$ proves \eqref{cor:density-est}.
\end{proof}

\begingroup
\setlength{\emergencystretch}{3em}
\section{The unbounded periodic cylinder}\label{sec:unbounded}
All norms below are on $\mathcal D_\infty$ unless otherwise indicated.
We write $\eta=\rho-\rho_*$ and $\bar\rho=\|\rho_0\|_\infty$.
The positive background controls the low
frequencies through Lemma~\ref{inf:coercivity}.

\subsection{A priori estimates}\label{sec:inf-estimates}

\begin{lemma}[Lower-order estimates]
\label{inf:coercivity}
Assume $0\le\rho\in L^\infty$ and $\rho-\rho_*\in L^\gamma$,
where $\rho_*>0$ and $1<\gamma<\infty$. For every $v\in H^1(\mathcal D_\infty)$,
not necessarily helical,
\begin{equation}\label{inf:coercive}
 \|v\|_2^2\le C\bigl(\|\sqrt\rho\,v\|_2^2+\|\nabla v\|_2^2\bigr).
\end{equation}
The constant depends on $\rho_*,\gamma,\|\rho-\rho_*\|_\gamma$,
but not on a strictly positive lower bound for $\rho$.
\end{lemma}
\begin{proof}
Write $\Omega_-=\{\rho<\rho_*/2\}$. Then
$|\Omega_-|\le(2/\rho_*)^\gamma\|\rho-\rho_*\|_\gamma^\gamma$.
Decompose $v=\bar v+v^\perp$ into its axial mean
$\bar v(x')=(2\pi)^{-1}\int_{\mathbb T}v(x',x_3)\,dx_3$
and its oscillatory part.
The periodic Poincar\'e inequality yields
$\|v^\perp\|_2\le C\|\partial_3v\|_2$.
Regarding $\bar v$ as a function independent of $x_3$, we apply the
planar Ladyzhenskaya inequality and use the bounds for axial averages
to obtain $\|\bar v\|_4^2\le C\|v\|_2\|\nabla_hv\|_2$.
On the complement of $\Omega_-$ the density controls $|v|^2$
through $\rho|v|^2$. On $\Omega_-$ we estimate the mean and the
oscillatory part separately. Thus
\begin{align*}
 \|v\|_2^2
 &\le (2/\rho_*)\|\sqrt\rho\,v\|_2^2+
                 2\|v^\perp\|_2^2+2|\Omega_-|^{1/2}\|\bar v\|_4^2\\
 &\le C\|\sqrt\rho\,v\|_2^2+C\|\nabla v\|_2^2
                  +C|\Omega_-|^{1/2}\|v\|_2\|\nabla v\|_2 .
\end{align*}
By Young's inequality the last product is bounded by
$\tfrac12\|v\|_2^2+C|\Omega_-|\|\nabla v\|_2^2$. We absorb the
first term into the left-hand side and use the volume bound on
$\Omega_-$ to conclude.
\end{proof}

For the remaining estimates we consider smooth helical solutions on $[0,T]$ with strictly
positive density and sufficient spatial regularity for the tests below.
The constants $C$ depend only on the energy parameters in
Theorem~\ref{thm:unbounded} and are uniform in $T$ and in the positive
lower bound of $\rho$. Subscripts indicate additional dependence.
We justify the velocity estimates for the Fourier approximations in
Section~\ref{sec:inf-proof}.

\begin{lemma}[Basic energy estimates]\label{inf:lem1}
For $0\le t\le T$ we have $0\le\rho(t)\le\bar\rho$,
$\|\eta(t)\|_\gamma=\|\eta(0)\|_\gamma$ and
\begin{equation}\label{inf:energy}
 \|\sqrt{\rho(t)}u(t)\|_2^2+2\mu\int_0^t\|\nabla u\|_2^2\,ds
 =\|\sqrt{\rho_0}u_0\|_2^2 .
\end{equation}
In particular,
\begin{equation}\label{inf:low}
 \|u(t)\|_{H^1}^2\le C(1+\|\nabla u(t)\|_2^2).
\end{equation}
\end{lemma}
\begin{proof}
The volume-preserving flow transports both $\rho$ and $\eta$.
Test the momentum equation with $u$ as in Lemma~\ref{lem3.1}.
The pressure gradient is orthogonal in $L^2$ to solenoidal fields
by the mixed Fourier representation in Lemma~\ref{inf:stokes-lemma}.
In the transport cancellation a horizontal cutoff at radius $R$
gives an error bounded by $C R^{-1}\|u\|_\infty\|\sqrt\rho u\|_2^2$,
which vanishes as $R\to\infty$. This proves \eqref{inf:energy}.
Applying \eqref{inf:coercive} with $v=u$ now proves \eqref{inf:low}.
\end{proof}

\begin{lemma}[Global $H^1$ estimates]\label{inf:lem2}
We have
\begin{equation}\label{inf:uniform1}
 \sup_{0\le t\le T}\|u(t)\|_{H^1}^2
 +\int_0^T\bigl(\|\nabla u\|_{H^1}^2+
       \|\sqrt\rho\,u_t\|_2^2+\|\nabla p\|_2^2\bigr)\,dt\le C .
\end{equation}
\end{lemma}
\begin{proof}
On $\mathcal D_\infty$ we lack the lateral Poincar\'e inequality used in
Lemma~\ref{lem3.2}. The lower-order estimate \eqref{inf:low} supplies
the missing $L^2$ control for logarithmic interpolation.
Set $D=\|\nabla u\|_2^2$, $B_4=\|\sqrt\rho\,u\|_4$ and
$A=\|\sqrt\rho\,u_t\|_2$. Combining \eqref{inf:energy} and
\eqref{inf:low} with the large-exponent estimate \eqref{inf:largep},
we obtain, for every $\ell>4$,
\[
 B_4^4\le \|\sqrt\rho\,u\|_2^{2(\ell-4)/(\ell-2)}
            \|\sqrt\rho\,u\|_\ell^{2\ell/(\ell-2)}
       \le C[\ell(1+D)]^{\ell/(\ell-2)} .
\]
For $\ell=4+\log(2+D)$ the factor $[\ell(1+D)]^{2/(\ell-2)}$
is uniformly bounded. Thus the analogue of \eqref{2.5-1} is
\begin{equation}\label{inf:log}
 B_4^4\le C(1+D)\log(2+D).
\end{equation}
By \eqref{inf:stokes} and \eqref{inf:grad},
\[
 \|\nabla^2u\|_2+\|\nabla p\|_2
 \le CA+C B_4 D^{1/4}\|\nabla^2u\|_2^{1/2}.
\]
We absorb the factor involving $\|\nabla^2u\|_2^{1/2}$ by Young's
inequality and square the resulting bound to obtain
\begin{equation}\label{inf:H2}
 \|\nabla^2u\|_2^2+\|\nabla p\|_2^2\le C(A^2+B_4^4D).
\end{equation}
Testing the momentum equation with $u_t$ as in Lemma~\ref{lem3.2},
we bound the convection term by $A^2/4+C B_4^2 D^{1/2}\|\nabla^2u\|_2$.
We apply Young's inequality and add a sufficiently small multiple
of \eqref{inf:H2}. The logarithmic bound \eqref{inf:log} then yields
\begin{equation}\label{inf:H1ODE}
 D'+c(A^2+\|\nabla^2u\|_2^2)
 \le C B_4^4D\le C D(1+D)\log(2+D).
\end{equation}
Dividing by $2+D$, we find $(\log(2+D))'\le CD\log(2+D)$.
Since $\int_0^T D\,dt\le C$, the argument in
\eqref{3.2-7}--\eqref{3.2-8} bounds $\sup_{[0,T]}D$.
We apply \eqref{inf:low} pointwise in time to recover the uniform
$H^1$ bound on $u$. In particular, $B_4$ is bounded. Integrating
\eqref{inf:H1ODE} and \eqref{inf:H2} and using the dissipation
bound in \eqref{inf:energy}, we obtain the remaining estimates in
\eqref{inf:uniform1} with constants independent of $T$.
\end{proof}

\begin{lemma}[Time-weighted estimates]\label{inf:lem3}
We have
\begin{equation}\label{inf:uniform2}
\begin{aligned}
 &\sup_{0<t\le T}\zeta(t)
 \bigl(\|\sqrt\rho\,u_t(t)\|_2^2+\|\nabla^2u(t)\|_2^2+
                                     \|\nabla p(t)\|_2^2\bigr)\\
 &\qquad+\int_0^T\zeta(t)\|u_t\|_{H^1}^2\,dt\le C .
\end{aligned}
\end{equation}
\end{lemma}
\begin{proof}
We begin with the energy identity \eqref{3.3-4} for $u_t$, which
remains valid on $\mathcal D_\infty$ with the same decomposition into
$I_1,I_2,I_3$. The change of domain affects the estimate of the
unweighted velocity derivative.
Write $A=\|\sqrt\rho\,u_t\|_2$, $Z=\|\nabla u_t\|_2$ and
$H=\|\nabla u\|_{H^1}$. The embedding $H^1\hookrightarrow L^6$
on the periodic cylinder follows by cutting off the axial periodic
extension. Lemma~\ref{inf:coercivity} and interpolation yield
\begin{equation}\label{inf:utL6}
 \|u_t\|_6\le C(A+Z),\qquad
 \|\sqrt\rho\,u_t\|_3\le C A^{1/2}(A+Z)^{1/2}.
\end{equation}
In the first bounds of \eqref{3.3-5} and \eqref{3.3-7} use
\eqref{inf:utL6} and the uniform $H^1$ bound on $u$. This gives
\[
 |I_1|+|I_3|\le C A^{1/2}(A+Z)^{3/2}
              \le \tfrac{\mu}{3}Z^2+CA^2.
\]
For the three products in \eqref{3.3-6}, use
$\|\nabla u\|_3^2\le\|\nabla u\|_2\|\nabla u\|_6\le C H$
and $\|\nabla u\|_6\le C H$. Thus
\[
 |I_2|\le C(A+Z)H\le\tfrac{\mu}{6} Z^2+C(A^2+H^2).
\]
Horizontal cutoffs justify these integrations by parts since the
products in the cutoff errors are integrable. Consequently
\begin{equation}\label{inf:accODE}
 (A^2)'+\mu Z^2\le C(A^2+H^2).
\end{equation}
We multiply \eqref{inf:accODE} by $\zeta$ and integrate from $0$
to $t$. The initial term vanishes because $\zeta(0)=0$.
Since $0\le\zeta,\zeta'\le1$ almost everywhere, \eqref{inf:uniform1}
controls both $\sup_{[0,T]}\zeta A^2$ and $\int_0^T\zeta Z^2\,dt$.
The remaining terms in \eqref{inf:uniform2} follow from
\eqref{inf:coercive} and \eqref{inf:H2}.
\end{proof}

\begin{lemma}[Higher-order spatial estimates]\label{inf:lem4}
For $2\le r<\infty$ set $Y_r=\|\nabla^2u\|_r+\|\nabla p\|_r$.
Then
\begin{equation}\label{inf:Yr}
 \int_0^T(Y_2^2+\zeta Y_r^2)\,dt\le C_r .
\end{equation}
On every finite interval we also have
\begin{equation}\label{inf:W2r}
\begin{aligned}
 &\int_0^T\bigl(\|u\|_{W^{2,r}}+\|\nabla p\|_r\bigr)\,dt
 +\int_0^T t\bigl(\|u\|_{W^{2,r}}^2+\|\nabla p\|_r^2\bigr)\,dt
 \le C_{r,T},\\
 &\int_0^T\|u\|_{W^{1,\infty}}\,dt\le C_T .
\end{aligned}
\end{equation}
\end{lemma}
\begin{proof}
By \eqref{inf:GN}--\eqref{inf:grad} and \eqref{inf:stokes},
\[
 Y_r\le C_r\bigl(\|u_t\|_{H^1}
                    +\|u\|_{H^1}\|\nabla u\|_{H^1}\bigr),
\]
where we have used H\"older's inequality with exponents $2r$ and
$2r$ for the convection term. Lemmas~\ref{inf:lem2}
and~\ref{inf:lem3} imply \eqref{inf:Yr}. As in
\eqref{3.4-3}--\eqref{3.4-4}, we interpolate with
$\theta=(r-2)/(r-1)$ to obtain
\[
 Y_r\le C_rY_2^{1-\theta}Y_{2r}^\theta,\qquad
 \int_0^T\zeta^\theta Y_r^2\,dt\le C_r .
\]
Since $\theta<1$, Cauchy--Schwarz gives
$\int_0^T Y_r\,dt\le C_r(\int_0^T\zeta^{-\theta}\,dt)^{1/2}$.
For the lower derivatives we use $\|u\|_r\le C_r\|u\|_{H^1}$
and $\|\nabla u\|_r\le C_r\|\nabla u\|_{H^1}$. Together with
$t\le\max\{1,T\}\zeta(t)$, these bounds prove the first line
of \eqref{inf:W2r}. The second follows by setting $r=4$ and using
$W^{2,4}\hookrightarrow W^{1,\infty}$. As Remark~\ref{rem:inf-decay}
illustrates, the constants in \eqref{inf:W2r} may grow with $T$.
\end{proof}

\subsection{Global existence and uniqueness of strong solutions}\label{sec:inf-proof}

\subsubsection{Proof of Theorem \ref{thm:unbounded}}\label{sec:inf-main}
\begin{proof}
Fix $T>0$. We construct a solution on $[0,T]$. Whenever we need
continuity at $T$, we carry out the construction on a slightly
longer interval.

\medskip\noindent\textbf{Step 1. Construction of approximate solutions.}
In the mixed Fourier variables of Lemma~\ref{inf:stokes-lemma} set
\[
 \widehat{P_Nv}(\kappa)
   =\mathbf 1_{\{|\kappa|\le N\}}\Pi(\kappa)\widehat v(\kappa).
\]
Let $\mathcal H_N=P_N L^2(\mathcal D_\infty;\mathbb R^3)$, and let
$\mathcal H_N^{\rm hel}$ be its helical fixed-point subspace.
The operator $P_N$ is an $L^2$ orthogonal projection commuting
with $-\Delta$ and the helical group action. The latter follows
from invariance of the frequency ball and the identity
$\Pi(R_\theta\kappa)=R_\theta\Pi(\kappa)R_\theta^\top$.
Axial translation contributes only a phase factor.

The heat semigroup also commutes with the helical action by horizontal
rotation invariance and axial translation invariance. Set
\begin{equation}\label{inf:data}
 \rho_{0,N}=\rho_*+
 \left(1-\frac1N\right)e^{\Delta/N}(\rho_0-\rho_*),
 \qquad u_{0,N}=P_Nu_0,\qquad N\ge1.
\end{equation}
Equivalently, $\rho_{0,N}=(1-1/N)e^{\Delta/N}\rho_0+\rho_*/N$.
Since $\rho_0-\rho_*\in L^\gamma$ and $|\mathcal D_\infty|=\infty$, we have
$\rho_*\le\bar\rho$. Both $\rho_{0,N}$ and $u_{0,N}$ inherit the
helical symmetry of the initial data. By positivity and contractivity
of the heat semigroup and convergence of the Fourier projections,
\begin{gather*}
 \rho_*/N\le\rho_{0,N}\le\bar\rho,\qquad
 \|\rho_{0,N}-\rho_*\|_\gamma\le\|\rho_0-\rho_*\|_\gamma,\\
 \rho_{0,N}-\rho_*\to\rho_0-\rho_*
       \quad\text{in }L^\gamma,\qquad
 u_{0,N}\to u_0\quad\text{in }H^1.
\end{gather*}
Here $\rho_{0,N}$ is smooth with all its spatial derivatives bounded.
The horizontal frequencies are continuous, so $\mathcal H_N$ remains
infinite-dimensional. We will therefore use a Volterra iteration to
construct a fixed point. The frequency cutoff still ensures spatial
regularity. By Plancherel's identity and the Cauchy--Schwarz inequality
in the Fourier inversion formula, for every integer $m\ge0$,
\[
 \|v\|_{H^m}+\|v\|_{W^{m,\infty}}\le C_{N,m}\|v\|_2
 \qquad(v\in\mathcal H_N).
\]
For $v\in C([0,T];\mathcal H_N^{\rm hel})$, we transport $\rho_{0,N}$
along the flow of $v$ as in Step~1 of Section~\ref{sec:main-proof}.
The density $\rho_v$ remains helical and retains the same pointwise
bounds. The $L^\gamma$ norm of its perturbation is conserved.
We seek $w\in\mathcal H_N$ solving the linear problem
\begin{equation}\label{inf:linear}
 P_N[\rho_v(w_t+v\cdot\nabla w)]-\mu\Delta w=0,\qquad
 w(0)=u_{0,N}.
\end{equation}
The mass operator $M_v(t)w=P_N(\rho_v(t)w)$ is self-adjoint and satisfies
\[
 (\rho_*/N)\|w\|_2^2\le(M_v(t)w,w)\le\bar\rho\|w\|_2^2 .
\]
Coercivity on the Hilbert space implies that $M_v(t)$ is invertible
and $\|M_v(t)^{-1}\|\le N/\rho_*$.
The convection operator $C_v(t)w=P_N(\rho_v v\cdot\nabla w)$
and $A=-\Delta|_{\mathcal H_N}$ are bounded operators,
with the time-dependent coefficients continuous in time. Thus
\[
 w_t=-M_v^{-1}(C_v+\mu A)w
\]
is a linear ODE on a Hilbert space, with a unique $C^1$ solution
on all of $[0,T]$. As in Section~\ref{sec:global-proof}, invariance and uniqueness
imply $w\in\mathcal H_N^{\rm hel}$.
Testing with $w$ as in Lemma~\ref{inf:lem1} shows that
$\mathcal F(v)=w$ maps the closed ball of radius
$R_N=(N/\rho_*)^{1/2}\|\sqrt{\rho_{0,N}}u_{0,N}\|_2$ in
$C([0,T];\mathcal H_N^{\rm hel})$ into itself.
Since $\mathcal H_N$ is infinite dimensional, we use a Volterra iteration.
The inverse flows differ by at most
$C_{N,T}\int_0^t\|v-\widetilde v\|_2\,ds$ in the uniform norm by
the frequency bounds and Gr\"onwall's inequality. The Lipschitz
bound on $\rho_{0,N}$ therefore gives
\[
 \|\rho_v(t)-\rho_{\widetilde v}(t)\|_\infty
 \le C_{N,T}\int_0^t\|v(s)-\widetilde v(s)\|_2\,ds .
\]
Using the inverse mass operator identity
$M_v^{-1}-M_{\widetilde v}^{-1}
 =M_v^{-1}(M_{\widetilde v}-M_v)M_{\widetilde v}^{-1}$
and the difference estimate for the convection operators, we obtain
\begin{align*}
 &\|M_v^{-1}(C_v+\mu A)
     -M_{\widetilde v}^{-1}(C_{\widetilde v}+\mu A)\|\\
 &\qquad\le C_{N,T}\left(
   \|v(t)-\widetilde v(t)\|_2+
   \int_0^t\|v(s)-\widetilde v(s)\|_2\,ds\right).
\end{align*}
We subtract the two linear equations and apply Gr\"onwall's
inequality to obtain the Volterra estimate
\begin{equation}\label{inf:volterra}
 \|\mathcal F(v)(t)-\mathcal F(\widetilde v)(t)\|_2
 \le C_{N,T}\int_0^t\|v(s)-\widetilde v(s)\|_2\,ds.
\end{equation}
Starting with any $v^{(0)}$ in the closed ball, we set
$v^{(j+1)}=\mathcal F(v^{(j)})$. Iterating \eqref{inf:volterra},
we find
\[
 \sup_{0\le s\le t}\|v^{(j+1)}(s)-v^{(j)}(s)\|_2
 \le 2R_N\frac{(C_{N,T}t)^j}{j!}.
\]
Thus the sequence converges uniformly on all of $[0,T]$ to a
fixed point $u_N$. Setting $\rho_N=\rho_{u_N}$ yields the system
\begin{equation}\label{inf:approx}
 \rho_{N,t}+u_N\cdot\nabla\rho_N=0,\qquad
 P_N[\rho_N(u_{N,t}+u_N\cdot\nabla u_N)]
    -\mu\Delta u_N=0 .
\end{equation}
For fixed $N$, the density has a continuous bounded first time
derivative. Differentiability in time of the operator coefficients
then yields $u_N\in C^2([0,T];\mathcal H_N)$, sufficient for the
time differentiations below. The initial bounds and transport give
\begin{equation}\label{inf:defect}
 \rho_*/N\le\rho_N\le\bar\rho,\qquad
 \|\rho_N(t)-\rho_*\|_\gamma
 \le\|\rho_0-\rho_*\|_\gamma .
\end{equation}

We now transfer the velocity bounds of Lemmas~\ref{inf:lem1}--\ref{inf:lem3}
to these approximations. The initial $H^1$ norms are bounded by
$\|u_0\|_{H^1}$, and \eqref{inf:defect} makes the constant in
\eqref{inf:coercive} uniform. The tests $u_N,u_{N,t}$ lie in
$\mathcal H_N$, and $P_N$ commutes with time differentiation.
Plancherel's identity and $L^2$ contractivity give
\[
 \mu\|\nabla^2u_N\|_2=\mu\|\Delta u_N\|_2
 \le C\bigl(\|\sqrt{\rho_N}u_{N,t}\|_2+
                 \|\sqrt{\rho_N}u_N\|_4\|\nabla u_N\|_4\bigr).
\]
This gives the velocity part of \eqref{inf:H2}, which suffices for
\eqref{inf:H1ODE} and \eqref{inf:accODE}. For each fixed $N$ the
weighted initial term vanishes. Thus \eqref{inf:energy} holds for
the approximate fields, and the velocity terms in
\eqref{inf:uniform1} and \eqref{inf:uniform2} are bounded uniformly
in $N,T$. We use the $L^r$ Stokes estimates only after passage to
the limit.

\medskip\noindent\textbf{Step 2. Passage to the limit.}
\par\noindent\emph{Compactness of the velocity.}
For each $0<\tau<T$, the estimates in Step~1 show that $(u_N)$
is bounded in $L^\infty(\tau,T;H^2)\cap H^1(\tau,T;H^1)$.
We apply the compactness argument of Step~2 in
Section~\ref{sec:main-proof} on each $\mathcal D_R=B_R\times\mathbb T$.
A diagonal extraction yields
\begin{align*}
 u_N&\to u\quad\text{in }C([\tau,T];H^1(\mathcal D_R))
                    \cap L^2(0,T;H^1(\mathcal D_R)),\\
 u_{N,t}&\rightharpoonup u_t\quad\text{in }L^2(\tau,T;H^1(\mathcal D_\infty)).
\end{align*}
Here $0<\tau<T$ and $R<\infty$ are arbitrary.
The uniform $L^\infty_tH^1_x$ bound controls the contribution of
$[0,\tau]$ to the first line. This extends the convergence to the
full time interval in $L^2_tH^1(\mathcal D_R)$. The strong convergence is
local in space.

\emph{Weak convergence of the density perturbation.}
Set $\eta_N=\rho_N-\rho_*$. By \eqref{inf:defect} and
$\partial_t\eta_N=-\operatorname{div}(\eta_Nu_N)$,
the sequence $\eta_N$ is uniformly bounded in
$L^\infty(0,T;L^\gamma\cap L^\infty)$, and its time derivative
in $L^\infty(0,T;H^{-1}(\mathcal D_\infty))$.
Local compactness on each $\mathcal D_R$ gives
\[
 \eta_N\to\eta\quad\text{in }C([0,T];H^{-1}(\mathcal D_R)).
\]
To pass from local to global weak convergence, we approximate
$L^{\gamma'}$ test functions, $\gamma'=\gamma/(\gamma-1)$, by smooth
functions with compact horizontal support. The uniform $L^\gamma$
bound controls the approximation error. By reflexivity,
$\eta\in C_w([0,T];L^\gamma)$ and $\eta_N(t)\rightharpoonup\eta(t)$
in $L^\gamma$ at each time. Passing to the limit in the transport
equation, we obtain $\eta_t+\operatorname{div}(\eta u)=0$ and
$\eta(0)=\rho_0-\rho_*$.
Since $\rho_*$ is constant and $\operatorname{div}u=0$, $\rho=\eta+\rho_*$
satisfies the transport equation in \eqref{1-1}. The density bounds pass to the limit.

\emph{Conservation of the perturbation norm.}
To recover strong convergence on the whole cylinder, we first show
that the limit preserves the initial $L^\gamma$ norm.
Let $\eta_\varepsilon=J_\varepsilon\eta$ with the spatial mollifier
of Step~2 in Section~\ref{sec:main-proof}. Since $\operatorname{div}u=0$,
the same cancellation gives
\[
 \begin{aligned}
 R_\varepsilon
 :=&(\partial_t+u\cdot\nabla)\eta_\varepsilon\\
 =&\int\nabla j_\varepsilon(z)\cdot[u(x)-u(x-z)]
                  [\eta(x-z)-\eta(x)]\,dz .
 \end{aligned}
\]
The uniform bounds from Step~1 give $\nabla u\in L^2(0,T;H^1)$
by weak compactness, so $\nabla u\in L^2(0,T;L^6)$. For $0<\varepsilon<1$,
the translation estimate for $u$, H\"older's inequality and
$\int |z||\nabla j_\varepsilon(z)|\,dz\le C$ yield
\[
 \|R_\varepsilon(t)\|_{L^2(\mathcal D_R)}
 \le C\|\nabla u(t)\|_{L^6(\mathcal D_{R+1})}
       \sup_{|z|\le\varepsilon}
       \|\eta(t,\cdot-z)-\eta(t)\|_{L^3(\mathcal D_R)} .
\]
The supremum tends to zero by local $L^3$ translation continuity and
is bounded by $2|\mathcal D_R|^{1/3}\|\eta\|_{L^\infty_{t,x}}$. Dominated
convergence therefore gives $R_\varepsilon\to0$ in
$L^1(0,T;L^2(\mathcal D_R))$ for every $R<\infty$.

For fixed $\varepsilon$, $\partial_t\eta_\varepsilon
=-\operatorname{div}J_\varepsilon(\eta u)\in L^\infty_tL^2_x$.
We may thus apply the chain rule locally with $\beta(s)=|s|^\gamma$
and integrate against $\varphi\in C_c^\infty(\mathcal D_\infty)$ from $0$
to any $t\in[0,T]$. Since $\beta'$ is bounded on the range of
$\eta_\varepsilon$, the integral of
$\varphi\beta'(\eta_\varepsilon)R_\varepsilon$ tends to zero uniformly
in $t$. Spatial mollification of the weakly continuous representative
converges in $L^\gamma_{\rm loc}$ at each endpoint. Dominated convergence
in the flux term then gives, for every $t\in[0,T]$,
\[
 \int\bigl(|\eta(t)|^\gamma-|\eta(0)|^\gamma\bigr)\varphi\,dx
 =\int_0^t\!\int |\eta|^\gamma u\cdot\nabla\varphi\,dx\,ds .
\]
Choose a horizontal cutoff $\chi_R$, equal to one for $|x'|\le R$
and zero for $|x'|\ge2R$, with $|\nabla\chi_R|\le C/R$.
Since $\eta\in L^\infty_t(L^\gamma\cap L^\infty)$,
\[
 \left|\int |\eta(t)|^\gamma\chi_R-
              \int |\eta(0)|^\gamma\chi_R\right|
 \le \frac C R\int_0^t\|u(s)\|_2
                             \||\eta(s)|^\gamma\|_2\,ds
 \le C_T/R.
\]
Letting $R\to\infty$, we obtain
$\|\eta(t)\|_\gamma=\|\rho_0-\rho_*\|_\gamma$ at every time.
Weak continuity and uniform convexity of $L^\gamma$ therefore imply
$\eta\in C([0,T];L^\gamma)$.

\emph{Strong convergence of the density perturbation.}
The approximations also conserve the norm. Thus
$\|\eta_N(t)\|_\gamma=\|\rho_{0,N}-\rho_*\|_\gamma$ converges
to $\|\rho_0-\rho_*\|_\gamma$ uniformly in $t$. If strong convergence
failed to be uniform in time, we could choose, along a subsequence,
$t_N\to t_*$ such that $\|\eta_N(t_N)-\eta(t_N)\|_\gamma$ stays
bounded away from zero. The local $C_tH^{-1}_x$ convergence and the
global bound imply $\eta_N(t_N)\rightharpoonup\eta(t_*)$ in
$L^\gamma$. Since the norms converge, uniform convexity implies
strong convergence to $\eta(t_*)$. This contradicts the strong
continuity of $\eta$ and the choice of $t_N$. We have proved that
\begin{equation}\label{inf:rhoconv}
 \rho_N-\rho_*\longrightarrow\rho-\rho_*
                 \quad\text{in }C([0,T];L^\gamma(\mathcal D_\infty)).
\end{equation}
Interpolation with the uniform $L^\infty$ bound extends this
convergence to every finite $s\ge\gamma$. For $1\le s<\gamma$,
the same conclusion holds on each $\mathcal D_R$ by H\"older's inequality.
The argument requires no assumption of finite total mass.

\emph{Passage to the limit in the momentum equation.}
The projection $P_N$ need not preserve compact support. We first
remove it from the test function and then estimate the contributions
from outside $\mathcal D_R$ uniformly in $N$. Fix $b\in V_\infty$ and set
$m_N=\rho_Nu_N$ and $G_N=\rho_Nu_N\otimes u_N-\mu\nabla u_N$.
Testing \eqref{inf:approx} with $P_Nb$ and using the transport
equation as in \eqref{mom:trace}, we obtain
\[
 \int [m_N(t)-m_N(0)]\cdot P_Nb\,dx
 =\int_0^t\!\int G_N:\nabla P_Nb\,dx\,ds .
\]
By Step~1 and $H^1\hookrightarrow L^4$, both $m_N$ and $G_N$ are
uniformly bounded in $L^\infty(0,T;L^2)$. The error in replacing
$P_Nb$ by $b$ is thus at most $C_T\|P_Nb-b\|_{H^1}$, which tends to
zero by Plancherel's identity.
On each $\mathcal D_R$, \eqref{inf:rhoconv} and boundedness give
$\rho_N\to\rho$ in $C([0,T];L^6(\mathcal D_R))$. Together with local velocity
convergence and $H^1(\mathcal D_R)\hookrightarrow L^6(\mathcal D_R)$, this yields
$m_N(t)\to(\rho u)(t)$ in $L^2(\mathcal D_R)$ for $t>0$ and
$G_N\to\rho u\otimes u-\mu\nabla u$ in $L^1(0,T;L^2(\mathcal D_R))$.
The initial data give $m_N(0)\to\rho_0u_0$ locally in $L^2$ as well.
On $A_R=\{x\in \mathcal D_\infty:|x'|>R\}$ we have, uniformly in $N$ and $t$,
\[
 \left|\int_{A_R}m_N(t)\cdot b\,dx\right|
 +\left|\int_0^t\!\int_{A_R}G_N:\nabla b\,dx\,ds\right|
 \le C_T\|b\|_{H^1(A_R)} .
\]
The right-hand side tends to zero as $R\to\infty$. Passing first
to the limit in $N$ on $\mathcal D_R$ and then letting $R\to\infty$ proves
\eqref{mom:trace} on $\mathcal D_\infty$ for every $b\in V_\infty$ and $t>0$.

By \eqref{inf:rhoconv}, a further subsequence satisfies $\rho_N\to\rho$
almost everywhere. On $[\tau,T]$, the weak convergence of $u_{N,t}$ and the
uniform density bound then give
\[
 \sqrt{\rho_N}u_{N,t}\rightharpoonup\sqrt\rho\,u_t,\qquad
 \rho_Nu_{N,t}\rightharpoonup\rho u_t\quad\text{in }L^2_tL^2_x .
\]
The sequence $\rho_Nu_N\cdot\nabla u_N$ is bounded in the same space,
and local convergence identifies its distributional limit.
We apply weak and weak-star lower semicontinuity on $[\tau,T]$
and let $\tau\downarrow0$. The velocity bounds thus pass to the
limit with essential suprema in time. Local convergence preserves
the helical symmetry of both fields.

\emph{Pressure recovery and higher-order estimates.}
Testing \eqref{inf:approx} on positive-time intervals and passing
to the limit, we obtain
\[
 -\mu\Delta u=\mathbb P F,\qquad
 F=-\rho(u_t+u\cdot\nabla u)\in L^2(0,T;L^2).
\]
Indeed, the $L^2_x$ norm of the convection term is bounded by
$C\|u\|_{H^1}\|\nabla u\|_{H^1}$. Lemma~\ref{inf:stokes-lemma}
identifies $\nabla p=(I-\mathbb P)F$, so $-\mu\Delta u+\nabla p=F$
almost everywhere. The helical action preserves the Stokes equation
and the normalization over $B_1\times\mathbb T$. Uniqueness of the
normalized pressure therefore implies that $p$ is helical.
Equation \eqref{inf:H2} now proves the pressure bounds in
\eqref{inf:uniform1} and \eqref{inf:uniform2}. The proof of
Lemma~\ref{inf:lem4} applies at almost every time, yielding
\eqref{inf:Yr} and \eqref{inf:W2r} for the limit.

\emph{Density regularity.}
By \eqref{inf:W2r} the flow $X$ is volume preserving and bi-Lipschitz
on $[0,T]$. The renormalization and cutoff argument above applied to
the difference of two transported perturbations identifies
$\eta(t)=\eta(0)\circ X(t)^{-1}$. As in Section~\ref{sec:cor-proof},
\[
 \|\nabla\eta(t)\|_\gamma\le\|\nabla\rho_0\|_\gamma
       \exp\!\left(\int_0^t\|\nabla u\|_\infty\,ds\right),\qquad
 \eta\in C([0,T];W^{1,\gamma}).
\]
Indeed $u\in L^1(0,T;C^{1,\alpha})$ for $0<\alpha<1/4$ by
\eqref{inf:W2r}. The flow derivatives are continuous in time in the
uniform norm. For continuity of composition in $L^\gamma$, approximate
by smooth functions of compact horizontal support. The union of the
two transported supports has measure at most twice the original
measure, so uniform convergence of the inverse maps suffices.
For $0<\varepsilon<1$, apply planar $H^{1+\varepsilon}\hookrightarrow
L^\infty$ and interpolation to the profile of $u$. Its first and
second planar derivatives are controlled by the horizontal derivatives
of $u$ by the rotation formula \eqref{inf:profile}. Thus
\[
 \|u\|_\infty\le C_\varepsilon
 \|u\|_{H^1}^{1-\varepsilon}\|u\|_{H^2}^\varepsilon.
\]
For $q>2$ we choose $\varepsilon=2/q$. For $1\le q\le2$ we use
H\"older's inequality on $[0,T]$. Thus $u\in L^q(0,T;L^\infty)$
for every finite $q\ge1$, and consequently
$\rho_t=-u\cdot\nabla\eta\in L^q(0,T;L^\gamma)$.

\emph{Strong initial momentum trace.}
Local compactness alone does not control the spatial tails. We use
the global energy inequality to upgrade the weak initial trace.
By \eqref{inf:uniform2}, $u\in H^1(\tau,T;H^1)$ and hence
$u\in C([\tau,T];H^1)$.
Boundedness of $\rho$ and continuity of its perturbation in
$L^\gamma$ imply strong continuity of multiplication by
$\sqrt{\rho(t)}$ and $\rho(t)$ on each fixed $L^2$ function.
Thus $\sqrt\rho\,u$ and $\rho u$ are continuous in $L^2$
at positive times.

For any $t_j\downarrow0$, the uniform $H^1$ velocity bound
gives a subsequence with $u(t_j)\rightharpoonup v$ in $H^1$
and strong convergence in $L^2_{\rm loc}$.
Local strong continuity and global boundedness of the density imply
\[
 \rho(t_j)u(t_j)\rightharpoonup\rho_0v,\qquad
 \sqrt{\rho(t_j)}u(t_j)\rightharpoonup\sqrt{\rho_0}v
                   \quad\text{in }L^2(\mathcal D_\infty).
\]
The time integral in \eqref{mom:trace} on $\mathcal D_\infty$ tends to zero as
$t\downarrow0$. Hence for every $\varphi\in V_\infty$,
\[
 \int\rho_0(v-u_0)\cdot\varphi\,dx=0.
\]
Taking $\varphi=v-u_0$ yields
$\sqrt{\rho_0}(v-u_0)=0$.
On the other hand, passing to the limit in \eqref{inf:energy}
(first using local strong convergence, and then enlarging the
spatial region by lower semicontinuity) gives
\[
 \|\sqrt{\rho(t)}u(t)\|_2^2
 \le\|\sqrt{\rho_0}u_0\|_2^2,\qquad t>0 .
\]
The approximating weighted initial velocities converge strongly
in $L^2$, by strong $L^2$ convergence of the velocities and
boundedness and local convergence in measure of the densities.
In the Hilbert space $L^2$, weak convergence and this upper bound
on the norm imply
$\sqrt{\rho(t_j)}u(t_j)\to\sqrt{\rho_0}u_0$ strongly.
Since every sequence tending to zero admits such a subsequence,
we conclude that
\begin{equation}\label{inf:trace}
 \sqrt{\rho(t)}u(t)\to\sqrt{\rho_0}u_0,\qquad
 \rho(t)u(t)\to\rho_0u_0\quad\text{in }L^2,\quad t\downarrow0 .
\end{equation}
The final implication again uses strong continuity of the bounded
density multiplication operators. This treats the spatial tails
on the unbounded domain and avoids imposing a strong initial
velocity trace in the vacuum region.

\emph{Positive-time continuity.}
Fix $I=[\tau,T]$ with $0<\tau<T$, using the slightly longer
construction interval for time convolutions. Set $V=V_\infty$
and define $M$ and $M'$ as
in \eqref{rho:form} with $\mathcal D_1$ replaced by $\mathcal D_\infty$.
Indeed, for $a\in H^1$ and $b\in V$, the product $a\cdot b\in W^{1,1}$
can be approximated in that space by smooth functions of compact
horizontal support. Since $\rho u\in L^\infty(I\times \mathcal D_\infty)$
and the density multipliers are strongly continuous, the same
integrated identity gives $M\in\operatorname{Lip}(I;\mathcal L(H^1,V^*))$.
Writing $w=u_t$ and $F_1=u\cdot\nabla u$, we have
$F_1\in L^\infty(I;H^1)$ and $\partial_t F_1\in L^2(I;L^2)$.
The product rule on $H^1\times V$ therefore gives
\[
 (Mw)_t=\mu\Delta w-\rho\partial_t F_1-M'F_1\in L^2(I;V^*) .
\]
We now have the bounds needed for the time commutator in Step~2
of Section~\ref{sec:main-proof}. The same Cauchy argument applies
because the density multipliers are strongly continuous on $L^2$.
It follows that $\sqrt\rho\,u_t,\rho u_t\in C(I;L^2)$.
Interpolation yields $u\in C(I;L^\infty)$, hence $F\in C(I;L^2)$.
Choose a full-measure set $E\subset I$ on which the Stokes system
holds. For $s,t\in E$, we apply \eqref{inf:stokes} with $r=2$ to
the difference of the two systems and obtain
\[
 \mu\|\nabla^2(u(t)-u(s))\|_2+\|\nabla p(t)-\nabla p(s)\|_2
 \le C\|F(t)-F(s)\|_2 .
\]
Since $u\in C(I;H^1)$, the estimate gives uniform continuity of
$(u,\nabla p)$ on $E$ in $H^2\times L^2$. Extending from $E$ to $I$
and applying \eqref{inf:grad} to velocity differences, we obtain
\[
 u\in C(I;H^2),\qquad \nabla p\in C(I;L^2),\qquad
 \nabla u\in C(I;H^1\cap L^r)\quad(2\le r<\infty),
\]
as claimed at every time on $[\tau,T]$.

\medskip\noindent\textbf{Step 3. Uniqueness.}
Let $(\rho,u,p)$ be the helical solution constructed above and let
$(\widetilde\rho,\widetilde u,\widetilde p)$ be any other strong
solution in the class of Definition~\ref{def:strong}\textup{(ii)}
with the same initial density and momentum. We impose no symmetry
on the second solution. As on the bounded cylinder, we set
\[
 \varrho=\rho-\widetilde\rho,\qquad U=u-\widetilde u,\qquad
 A_2=\widetilde u_t+\widetilde u\cdot\nabla\widetilde u,\qquad
 \mathcal X=(W^{1,3/2}(\mathcal D_\infty))^*.
\]
Subtracting the transport equations in divergence form gives
\[
 \varrho_t+\operatorname{div}(u\varrho)
       =-\operatorname{div}(\widetilde\rho U),\qquad \varrho(0)=0.
\]
We use the backward transport equation along the flow of $u$ as
in the proof of \eqref{4.99}. Let $\varphi$ be a smooth terminal test
function with compact horizontal
support. By \eqref{inf:W2r}, the transported test still has bounded
horizontal support on any finite interval, and its $W^{1,3/2}$ norm
is bounded by $C_T\|\varphi\|_{W^{1,3/2}}$. Hence
\begin{equation}\label{inf:negative}
 \|\varrho(t)\|_{\mathcal X}
 \le C_T\int_0^t\|U(s)\|_3\,ds.
\end{equation}
For large values of $\gamma$, membership of $\varrho$ in $L^\gamma$ alone
does not ensure that $\varrho\in\mathcal X$. The estimate on compactly
supported tests extends by density and defines the required bounded
linear functional.

Set $g=\|\sqrt\rho\,U\|_2^2$, $G=\mu\|\nabla U\|_2^2$,
$\widehat G=g+G$ and $f(t)=\int_0^t\sqrt{\widehat G(s)}\,ds$.
The inclusion of $g$ in $\widehat G$ compensates for the absence
of a lateral Poincar\'e inequality. Lemma~\ref{inf:coercivity}
applies to $U$ regardless of its symmetry. Combining this lemma
with $H^1\hookrightarrow L^3$ and \eqref{inf:negative}, we obtain
\begin{equation}\label{inf:negative2}
 \|U\|_{H^1}^2\le C\widehat G,\qquad
 \|\varrho(t)\|_{\mathcal X}\le C_T f(t),\qquad
 f(t)^2\le t\int_0^t\widehat G(s)\,ds .
\end{equation}
On compact subintervals of $(0,T]$, we test the velocity difference
equation with $U$ as in \eqref{4.94} to obtain
\[
 \tfrac12g'+G=-\int\rho(U\cdot\nabla\widetilde u)\cdot U\,dx
                          -\langle \varrho,A_2\cdot U\rangle .
\]
The transport identity of Step~2 applies since
$U\in H^1_tH^1_x\cap L^\infty_tH^2_x$ there. Both pressure gradients
are orthogonal to $U$. The two terms satisfy
\begin{align*}
 \left|\int\rho(U\cdot\nabla\widetilde u)\cdot U\,dx\right|
 &\le C\sqrt g\,\|\nabla\widetilde u\|_3\|U\|_{H^1}\\
 &\le G/4+C(1+\|\nabla\widetilde u\|_3^2)g,\\
 |\langle \varrho,A_2\cdot U\rangle|
 &\le C_T f\|A_2\|_{H^1}\|U\|_{H^1}\\
 &\le G/4+Cg+C_T\|A_2\|_{H^1}^2 f^2 .
\end{align*}
Indeed $\|A_2\cdot U\|_{3/2}\le\|A_2\|_2\|U\|_6$ and the product rule
bounds its gradient in $L^{3/2}$ by $C\|A_2\|_{H^1}\|U\|_{H^1}$.
Cutoffs and mollification approximate the product in both
$W^{1,3/2}$ and $L^1$, so the pairing coincides with the integral
against the bounded function $\varrho$. We obtain
\[
 f'=\sqrt{\widehat G},\qquad
 g'+\widehat G\le\alpha g+\beta f^2,\qquad
 \alpha=C(1+\|\nabla\widetilde u\|_3^2),\quad
 \beta=C_T\|A_2\|_{H^1}^2 .
\]
Here $\alpha,t\beta\in L^1(0,T)$ by the comparison class and the
product estimate $\|A_2\|_{H^1}\le C(\|\widetilde u_t\|_{H^1}
+\|\widetilde u\|_{H^2}^2)$. The time integral of
$t\|\widetilde u\|_{H^2}^4$ is finite as in the argument following
\eqref{4.101}.
To identify the trace of $g$, we choose $s=\max\{3,\gamma\}$.
The initial momentum traces and the strong continuity of both
density perturbations imply
\[
 \|\rho U\|_2
 \le\|\rho u-\widetilde\rho\widetilde u\|_2
           +\|\varrho\|_s\|\widetilde u\|_{2s/(s-2)}
 \longrightarrow0\qquad(t\downarrow0).
\]
Here $2\le 2s/(s-2)\le6$, and $\|\varrho\|_s\to0$ follows from
$L^\gamma$ convergence and uniform boundedness.
Since $\|U\|_2$ is bounded,
$g(t)\le\|\rho U\|_2\|U\|_2\to0$.

By \eqref{inf:negative2}, $\beta f^2$ is integrable. The absolute
bounds in the energy identity therefore give $g'\in L^1(0,T)$,
so $g$ extends absolutely continuously with $g(0)=0$.
Applying Lemma~\ref{lem2.10} with $\widehat G$ in place of $G$
and $A=1$, we obtain $f=g=0$ and $\widehat G=0$ almost everywhere.
It follows from \eqref{inf:negative2} that $U=\varrho=0$. The momentum
equation and the local pressure normalization imply $p=\widetilde p$.

\medskip\noindent\textbf{Step 4. Global existence and large-time behavior.}
Choose $0<T_1<T_2<\cdots$ with $T_m\to\infty$. For each $m$ apply
Steps~1 and~2 on $[0,T_m+1]$ and restrict the resulting solution
$(\rho^{(m)},u^{(m)},p^{(m)})$ to $[0,T_m]$. For $n>m$ both
solutions on $[0,T_m]$ have the same initial density and momentum
and satisfy Definition~\ref{def:strong}\textup{(ii)}. By Step~3 and the common
normalization on $B_1\times\mathbb T$,
\[
 (\rho^{(n)},u^{(n)},p^{(n)})\big|_{[0,T_m]}
       =(\rho^{(m)},u^{(m)},p^{(m)}).
\]
These restrictions define a unique global solution. The constants
in \eqref{inf:uniform1}, \eqref{inf:uniform2} and \eqref{inf:Yr}
are independent of $m$. Passing to the limit as $T_m\to\infty$
gives the global bounds, while \eqref{inf:W2r} holds on each finite
interval.

Step~2 proves conservation of $\|\rho(t)-\rho_*\|_\gamma$ on every
finite interval. To establish \eqref{inf:weakdecay}, we compare
$D(t)=\|\nabla u(t)\|_2^2$ with its average over $[t/2,t]$.
By Step~2, $u\in H^1_tH^1_x\cap L^\infty_tH^2_x$ on compact
subintervals of $(0,\infty)$. Thus $D$ is locally absolutely
continuous, and we may test the momentum equation against $u_t$
as in Lemma~\ref{inf:lem2}. The first inequality in
\eqref{inf:H1ODE} yields
\[
 D'(t)\le C\|\sqrt{\rho}\,u\|_4^4D(t)
 \le C\|u\|_2^2\|\nabla_hu\|_2^2D(t)
 \le C D(t)^2
\]
by \eqref{inf:GN} and \eqref{inf:global}. Since
$D\in L^1(0,\infty)$, Gr\"onwall's inequality gives
\[
 D(t)\le D(s)\exp\!\left(C\int_s^t D(\tau)\,d\tau\right)
 \le C D(s),\qquad t/2\le s\le t .
\]
Averaging over $s\in[t/2,t]$ and using the integrability of $D$,
we find
\[
 tD(t)\le C\int_{t/2}^t D(s)\,ds\longrightarrow0
 \qquad(t\to\infty).
\]
Taking square roots proves the first limit after
\eqref{inf:weakdecay}. For $2<r<\infty$, the helical interpolation
inequality \eqref{inf:GN} yields
\[
 t^{1/2-1/r}\|u(t)\|_r
 \le C_r\|u(t)\|_2^{2/r}\bigl(tD(t)\bigr)^{1/2-1/r}
 \longrightarrow0 .
\]
Finally, $\rho u$ is continuous in $L^r$ for positive times by
interpolation between its $L^2$ continuity and its local-in-time
$L^\infty$ bound. Hence $\rho_t=-\operatorname{div}(\rho u)$
has a continuous $W^{-1,r}$ representative there, with
\[
 \|\rho_t(t)\|_{W^{-1,r}}\le\|\rho(t)u(t)\|_r
 \le\bar\rho\|u(t)\|_r .
\]
This proves the second limit. For a bound valid at every $t>0$, we
combine the estimate on $tD(t)$ with \eqref{inf:global} to obtain
\[
 (1+t)D(t)\le \sup_{s>0}D(s)+C\int_0^\infty D(s)\,ds\le C .
\]
Taking square roots gives the first bound. The second follows from
\eqref{inf:GN}, the uniform $L^2$ bound for $u$, and the estimate
for $\rho_t$ above.
\end{proof}
\endgroup

\section*{Acknowledgments}
This project was initiated in 2021 during the second author's doctoral studies at Beijing University of Technology. Jitao Liu was partially supported by National Natural Science Foundation of China under grant (No.\,12471218). Min Liu was supported by the Natural Science Foundation of Henan Province Project under grant (No.\,262300422660) and the Doctor Scientific Research Fund of Zhengzhou University of Light Industry under grant (No.\,2025BSJJ038).

\setlength{\bibsep}{1.5pt plus .4pt}


\begin{thebibliography}{10}

\bibitem{Abidi2007}
H. Abidi, \'Equation de Navier--Stokes avec densit\'e et viscosit\'e variables dans l'espace critique. Rev. Mat. Iberoam. 23 (2007), no. 2, 537--586.

\bibitem{AGZ2012}
H. Abidi, G. Gui, P. Zhang, On the wellposedness of three-dimensional inhomogeneous Navier--Stokes equations in the critical spaces. Arch. Ration. Mech. Anal. 204 (2012), no. 1, 189--230.

\bibitem{AGZ2013}
H. Abidi, G. Gui, P. Zhang, Well-posedness of 3-D inhomogeneous Navier--Stokes system with highly oscillatory initial velocity field. J. Math. Pures Appl. (9) 100 (2013), no. 2, 166--203.

\bibitem{AS2016}
H. Abidi, S. Sakrani, Global well-posedness of helicoidal
Euler equations. J. Funct. Anal. 271 (2016), no. 8, 2177--2214.

\bibitem{c4}
S. N. Antontsev, A. V. Kazhikhov, V. N. Monakhov, Boundary Value Problems in Mechanics of Nonhomogeneous Fluids. Studies in Mathematics and Its Applications 22, North-Holland, Amsterdam, 1990.

\bibitem{BLNNT2013}
C. Bardos, M. C. Lopes Filho, D. Niu, H. J. Nussenzveig Lopes, E. S. Titi,
Stability of two-dimensional viscous incompressible flows under
three-dimensional perturbations and inviscid symmetry breaking.
SIAM J. Math. Anal. 45 (2013), no. 3, 1871--1885.

\bibitem{your-key}
A. C. Bronzi, M. C. Lopes Filho and H. J. Nussenzveig Lopes, Indiana Univ. Math. J. 64 (2015), no. 1, 309--341

\bibitem{c8}
H. J. Choe, H. Kim, Strong solutions of the Navier--Stokes equations for nonhomogeneous incompressible fluids. Comm. Partial Differential Equations 28 (2003), no. 5--6, 1183--1201.


\bibitem{CSV}
T. Crin-Barat, S. \v{S}kondri\'c, A. Violini, Relative energy method for weak--strong uniqueness of the inhomogeneous Navier--Stokes equations far from vacuum. J. Evol. Equ. 25 (2025), Art. 6.

\bibitem{Danchin2003}
R. Danchin, Density-dependent incompressible viscous fluids in critical spaces. Proc. Roy. Soc. Edinburgh Sect. A 133 (2003), no. 6, 1311--1334.

\bibitem{Danchin2004}
R. Danchin, Local and global well-posedness results for flows of inhomogeneous viscous fluids. Adv. Differential Equations 9 (2004), no. 3--4, 353--386.

\bibitem{DM2019}
R. Danchin, P. B. Mucha, The incompressible Navier--Stokes equations in vacuum. Comm. Pure Appl. Math. 72 (2019), no. 7, 1351--1385.

\bibitem{DMP2024}
R. Danchin, P. B. Mucha, T. Piasecki, Stability of the density patches problem with vacuum for incompressible inhomogeneous viscous flows. Ann. Inst. H. Poincar\'e Anal. Non Lin\'eaire 41 (2024), no. 4, 897--931.

\bibitem{DW}
R. Danchin, S. Wang, Global unique solutions for the inhomogeneous Navier--Stokes equations with only bounded density, in critical regularity spaces. Comm. Math. Phys. 399 (2023), 1647--1688.

\bibitem{deleeuw}
K. de Leeuw, On $L_p$ multipliers.
Ann. of Math. (2) 81 (1965), 364--379.

\bibitem{Des1997}
B. Desjardins, Regularity results for two-dimensional flows of multiphase viscous fluids. Arch. Ration. Mech. Anal. 137 (1997), no. 2, 135--158.

\bibitem{c22}
A. Dutrifoy, Existence globale en temps de solutions h\'{e}lico\"{\i}dales des \'{e}quations d'Euler. C. R. Acad. Sci. Paris S\'{e}r. I Math. 329 (1999), no. 7, 653--656.

\bibitem{Ett-titi}
B. Ettinger, E. S. Titi, Global existence and uniqueness of weak solutions of three-dimensional Euler equations with helical symmetry in the absence of vorticity stretching. SIAM J. Math. Anal. 41 (2009), no. 1, 269--296.



\bibitem{c30}
G. P. Galdi, An Introduction to the Mathematical Theory of the Navier--Stokes Equations: Steady-State Problems. Second edition, Springer, New York, 2011.

\bibitem{GGJ2018}
F. Gancedo, E. Garc\'ia-Ju\'arez, Global regularity of 2D density
patches for inhomogeneous Navier--Stokes.
Arch. Ration. Mech. Anal. 229 (2018), no. 1, 339--360.

\bibitem{GZ2025}
D. Guo, L. Zhao, Global well-posedness of weak solutions to the
incompressible Euler equations with helical symmetry in
$\mathbb{R}^3$. J. Differential Equations 416 (2025),
part 1, 806--868.

\bibitem{GWX-2021}
Z. G. Guo, Y. Wang, C. J. Xie, Global strong solutions to the inhomogeneous incompressible Navier--Stokes system in the exterior of a cylinder. SIAM J. Math. Anal. 53 (2021), no. 6, 6804--6821.


\bibitem{HSWZpatch}
T. Hao, F. Shao, D. Wei, Z. Zhang, On the density patch problem for
the \mbox{2-D} inhomogeneous Navier--Stokes equations.
Sci. China Math. 69 (2026), no. 9, 2373--2394.

\bibitem{c13}
C. He, J. Li, B. Q. L\"{u}, Global well-posedness and exponential stability of 3D Navier--Stokes equations with density-dependent viscosity and vacuum in unbounded domains. Arch. Ration. Mech. Anal. 239 (2021), no. 3, 1809--1835.

\bibitem{c26}
M. Hieber, T. Kashiwabara, Global strong well-posedness of the three dimensional primitive equations in $L^p$-spaces. Arch. Ration. Mech. Anal. 221 (2016), no. 3, 1077--1115.

\bibitem{HW2014}
X. Huang, Y. Wang, Global strong solution with vacuum to the two
dimensional density-dependent Navier--Stokes system.
SIAM J. Math. Anal. 46 (2014), no. 3, 1771--1788.

\bibitem{c10}
X. D. Huang, Y. Wang, Global strong solution of 3D inhomogeneous Navier--Stokes equations with density-dependent viscosity. J. Differential Equations 259 (2015), no. 4, 1606--1627.

\bibitem{JLN2017}
Q. S. Jiu, J. Li, D. J. Niu, Global existence of weak solutions
to the three-dimensional Euler equations with helical symmetry.
J. Differential Equations 262 (2017), no. 10, 5179--5205.

\bibitem{c24}
Q. S. Jiu, M. C. Lopes Filho, D. J. Niu, H. J. Nussenzveig Lopes, The limit of vanishing viscosity for the incompressible 3D Navier--Stokes equations with helical symmetry. Phys. D 376/377 (2018), 238--246.

\bibitem{c5}
A. V. Kazhikov, Resolution of boundary value problems for nonhomogeneous viscous fluids. Dokl. Akad. Nauk 216 (1974), 1008--1010.

\bibitem{c25}
M. Korobkov, W. Lyu, S. K. Weng, On the existence of helical invariant solutions to steady Navier--Stokes equations. SIAM J. Math. Anal. 54 (2022), no. 3, 3974--3996.

\bibitem{c6}
O. A. Lady\v{z}henskaya, V. A. Solonnikov, Unique solvability of an initial and boundary value problem for viscous incompressible nonhomogeneous fluids. J. Soviet Math. 9 (1978), 697--749.

\bibitem{c3}
J. Leray, Sur le mouvement d'un liquide visqueux emplissant l'espace. Acta Math. 63 (1934), 193--248.

\bibitem{Li2017}
J. K. Li, Local existence and uniqueness of strong solutions to the Navier--Stokes equations with nonnegative density. J. Differential Equations 263 (2017), 6512--6536.


\bibitem{LL2019}
X. Liao, Y. Liu, Global regularity of three-dimensional density
patches for inhomogeneous incompressible viscous flow.
Sci. China Math. 62 (2019), no. 9, 1749--1764.

\bibitem{c-Lions}
P.-L. Lions, Mathematical Topics in Fluid Mechanics, Vol.~1: Incompressible Models. Oxford University Press, Oxford, 1996.

\bibitem{LN2017}
J. T. Liu, D. J. Niu, Global well-posedness of three-dimensional Navier--Stokes equations with partial viscosity under helical symmetry. Z. Angew. Math. Phys. 68 (2017), no. 3, Paper No. 69, 12 pp.

\bibitem{Lop-Maz-Niu}
M. C. Lopes Filho, A. L. Mazzucato, D. Niu, H. J. Nussenzveig Lopes, E. S. Titi, Planar limits of three-dimensional incompressible flows with helical symmetry. J. Dynam. Differential Equations 26 (2014), no. 4, 843--869.

\bibitem{c9}
B. Q. L\"{u}, X. D. Shi, X. Zhong, Global existence and large time asymptotic behavior of strong solutions to the Cauchy problem of 2D density-dependent Navier--Stokes equations with vacuum. Nonlinearity 31 (2018), no. 6, 2617--2632.

\bibitem{c20}
A. V. Mahalov, E. S. Titi, S. Leibovich, Invariant helical subspaces for the Navier--Stokes equations. Arch. Ration. Mech. Anal. 112 (1990), no. 3, 193--222.

\bibitem{n19}
L. Nirenberg, On elliptic partial differential equations. Ann. Scuola Norm. Sup. Pisa Cl. Sci. (3) 13 (1959), no. 2, 115--162.

\bibitem{c1}
V. L. Okulov, J. N. Sorensen, Maximum efficiency of wind turbine rotors using Joukowsky and Betz approaches. J. Fluid Mech. 649 (2010), 497--508.

\bibitem{PZZ2013}
M. Paicu, P. Zhang, Z. Zhang, Global unique solvability of inhomogeneous Navier--Stokes equations with bounded density. Comm. Partial Differential Equations 38 (2013), no. 7, 1208--1234.

\bibitem{PrangeTan}
C. Prange, J. Tan, Free boundary regularity of vacuum states for
incompressible viscous flows in unbounded domains.
Amer. J. Math., to appear. \mbox{arXiv:2310.09288}.


\bibitem{Simon1990}
J. Simon, Nonhomogeneous viscous incompressible fluids: existence of velocity, density, and
pressure. SIAM J. Math. Anal. 21 (1990), no. 5, 1093--1117.


\bibitem{c11}
J. W. Zhang, Global well-posedness for the incompressible Navier--Stokes equations with density-dependent viscosity coefficient. J. Differential Equations 259 (2015), no. 5, 1722--1742.

\end{thebibliography}
\end{document}